\documentclass[12pt, reqno, twoside, letterpaper]{amsart}

\usepackage{z-Paperstyle}
\usepackage{booktabs}
\usepackage{tikz}
\usetikzlibrary{positioning,arrows.meta}

\draftfalse

\makeatletter
\g@addto@macro{\UrlBreaks}{\do\_}
\makeatother
\definecolor{leancolor}{RGB}{189, 113, 32}
\newcommand{\leanfont}{\fontencoding{T1}\fontfamily{lmtt}\fontseries{b}\selectfont}
\DeclareRobustCommand{\leanname}[1]{{\let\UrlFont\leanfont
  \textcolor{leancolor}{\nolinkurl{#1}}}}

\makeatletter
\renewcommand{\@captionfont}{\normalfont\footnotesize}
\patchcmd{\@makecaption}{\unvbox\@tempboxa\parskip\z@skip}%
  {\@captionfont\unvbox\@tempboxa\parskip\z@skip}{}{}
\makeatother
\definecolor{defcolor}{RGB}{0, 19, 222}
\newcommand{\defterm}[1]{\textcolor{defcolor}{\textbf{\boldmath #1}}}
\definecolor{slogancolor}{RGB}{200, 0, 50}
\newcommand{\slogan}[1]{{\colorlet{twcolor}{slogancolor}%
  \textcolor{slogancolor}{\textbf{#1}}}}

\newcommand{\snapshotdate}{November~27, 2026}

\DeclareRobustCommand{\ThmA}{\hyperref[thm:A]{Theorem~A}}
\DeclareRobustCommand{\ThmB}{\hyperref[thm:B]{Theorem~B}}
\DeclareRobustCommand{\ThmC}{\hyperref[thm:C]{Theorem~C}}

\DeclareMathOperator{\re}{Re}
\DeclareMathOperator{\Gal}{Gal}
\DeclareMathOperator{\rem}{\mathsf{rem}}        

\newcommand{\qz}{q_0}                  
\newcommand{\dK}{d}                    
\newcommand{\dz}{d_0}                  
\newcommand{\fldK}{\mathbb{K}}                  
\newcommand{\chiK}{\chi_{\dK}}         
\newcommand{\prem}{\mathsf{R}}                  
\newcommand{\cst}{c}                   
\newcommand{\Gfun}{G}                  
\newcommand{\Ffun}{F}                  
\newcommand{\nzer}{n}                  
\newcommand{\nzertw}{\tilde n}               

\newcommand{\lp}{p}                    
\newcommand{\emb}{{\boldsymbol\jmath}}              
\newcommand{\embset}{\cJ}              
\newcommand{\Qlbar}{\overline{\Q}_{\lp}}  
\newcommand{\Olbar}{\overline{\cO}_{\lp}} 
\newcommand{\val}{v}                   
\newcommand{\nf}{\F}                    
\newcommand{\AutC}{\mathrm{Aut}(\C)}
\newcommand{\Hmult}{\mathfrak{H}}              
\newcommand{\hinf}{h_\infty}           
\newcommand{\hfin}{h}                  
\newcommand{\primeset}{\cS}            

\newcommand{\Vsp}{V}                   
\newcommand{\Wsp}{W}                   
\newcommand{\lift}{\Theta}             
\newcommand{\Zdet}{Z}                  
\newcommand{\famx}{\boldsymbol{x}}    
\newcommand{\famy}{\boldsymbol{y}}    
\newcommand{\famz}{\boldsymbol{z}}    
\newcommand{\Ncoord}{N}                
\newcommand{\scal}{\gamma}             
\newcommand{\intmark}{\boldsymbol\circ}
\newcommand{\Cint}[1]{\C^{\intmark}_{#1}}       
\newcommand{\Wint}[2]{\Wsp^{\intmark}_{#1,#2}}  
\newcommand{\Vint}[1]{\Vsp^{\intmark}_{#1}}     
\definecolor{twcolor}{RGB}{0, 0, 0}
\providecommand{\mathcolor}[2]{{\color{#1}#2}}  
\newcommand{\twone}{{\color{twcolor}1}}         
\newcommand{\twset}{\mathcolor{twcolor}{\mathcal{T}}} 
\newcommand{\twsetell}{\mathcolor{twcolor}{\mathcal{T}_{\lp}}} 
\newcommand{\tw}{{\mathcolor{twcolor}{\xi}}}  

\newcommand{\fldE}{\mathbb{E}}                  
\newcommand{\rootu}{\zeta}             
\newcommand{\qo}{q_1}                  
\newcommand{\rdE}{\mathrm{rd}_{\fldE}} 
\newcommand{\PhiE}{\Phi}               
\newcommand{\PhiA}{\PhiE_a}            
\newcommand{\PhiB}{\PhiE_b}            
\newcommand{\npl}{f}                   
\newcommand{\wt}{\kappa}               
\newcommand{\wtbar}{\overline\kappa}   

\newcommand{\LL}{\mathscr{L}}          
\newcommand{\xone}{x_1}                
\newcommand{\mlift}{m}                 
\newcommand{\rkr}{r}                   
\newcommand{\rkk}{k}                   
\newcommand{\rkt}{t}                   
\newcommand{\Tpl}{T}                   
\newcommand{\asc}{a}                   
\newcommand{\bsc}{b}                   
\newcommand{\Msc}{M}                   
\newcommand{\Nlev}{N}                  

\newcommand{\Xsp}{X}                   
\newcommand{\Ysp}{Y}                   
\newcommand{\srcsp}{\cS}               
\newcommand{\dT}{d_T}                  
\newcommand{\Poinc}{\mathcal P}        
\newcommand{\poinc}{\mathfrak p}       
\newcommand{\Gbar}{\overline G}        
\newcommand{\transl}{\cG}              
\newcommand{\cseesaw}{c_0}             

\newcommand{\thF}{F}                   
\newcommand{\per}{\Omega}              
\newcommand{\euler}{C_0}               
\newcommand{\coup}{\Gamma}             
\newcommand{\sinf}{\mathsf{S}_\infty}  
\newcommand{\sfin}{\mathsf{S}_{\mathrm{fin}}}   
\newcommand{\smain}{\mathsf{S}_{\mathrm{main}}} 

\newcommand{\hmain}{\mathsf{H}_{\mathrm{main}}} 
\newcommand{\Lmod}{\Lambda}            
\newcommand{\errE}{\cE}                
\newcommand{\errI}{\cI}                
\newcommand{\clift}{\lift^{\Xsp}}      
\newcommand{\sloc}{\mathsf{S}}         
\newcommand{\gain}{g}                  
\newcommand{\loss}{\ell}               
\newcommand{\cgain}{c_B}                  
\newcommand{\egood}{e_0}               
\newcommand{\srcall}{\widetilde{\cS}}  
\newcommand{\dX}{D_X}                  
\newcommand{\fdeg}{d_\infty}           
\newcommand{\mass}{\mathrm{mass}}      
\newcommand{\hdir}{\mathsf{H}_{\mathrm{dir}}}   
\newcommand{\bud}{\eta}                

\title[The Alp\"oge--Claude proof]{The Alp\"oge--Claude
proof of the Riemann hypothesis}

\author{William D. Banks}
\address{Department of Mathematics\\
University of Missouri\\
Columbia, MO 65211\\
USA}
\email{bankswd@missouri.edu}

\keywords{Riemann hypothesis, Dirichlet $L$-functions, theta
correspondence, complex multiplication, product formula, Lean}
\subjclass[2020]{Primary 11M26; Secondary 11N13, 11F27, 11G15,
68V20}

\date{December 5, 2026}

\dedicatory{To my friends at the Max-Planck-Institut f\"ur Mathematik}

\begin{document}

\begin{abstract}
This paper is an expository account of the Alp\"oge--Claude proof,
formalized in Lean, of the Riemann hypothesis for Dirichlet
$L$-functions.
\end{abstract}

\maketitle

\setcounter{tocdepth}{1}
\tableofcontents


\section{Introduction and statement of results}
\label{sec:intro}

\subsection{Background}

In his 1859 memoir on the number of primes below a given bound,
Riemann~\cite{Riemann} wrote
\begin{quote}
\small\itshape
\hyphenpenalty=10000 \exhyphenpenalty=10000 \emergencystretch=2em
Man findet nun in der That etwa so viel reelle Wurzeln innerhalb dieser
Grenzen, und es ist sehr wahrscheinlich, dass alle Wurzeln reell sind.
Hiervon w\"are allerdings ein strenger Beweis zu w\"unschen; ich habe
indess die Aufsuchung desselben nach einigen fl\"uchtigen vergeblichen
Versuchen vorl\"aufig bei Seite gelassen, da er f\"ur den n\"achsten
Zweck meiner Untersuchung entbehrlich schien.
\end{quote}
which, in translation, says
\begin{quote}
\small\itshape
\hyphenpenalty=10000 \exhyphenpenalty=10000 \emergencystretch=2em
In fact, one finds approximately this number of real roots
within these limits,
and it is highly probable that all the roots are real. A rigorous proof
of this would certainly be desirable; however, after a few brief
and unsuccessful
attempts, I have for the time being set aside the search for such a proof,
as it appeared unnecessary for the immediate purpose of my investigation.
\end{quote}
The roots in question belong to a function of a variable $t$ that
Riemann builds from the zeta function $\zeta(s)$ at the point
$s=\tfrac12+it$. A root $t$ is real exactly when the corresponding
zero of $\zeta(s)$ lies on the line $\re s=\tfrac12$. The
\defterm{Riemann hypothesis} is thus the assertion that every zero
of $\zeta(s)$ in the strip $0<\re s<1$ lies on the critical line
$\re s=\tfrac12$.

The same memoir explains why the location of the zeros matters. In
Riemann's explicit formula, each zero $\rho=\beta+i\gamma$
contributes to the
count of primes up to $x$ an oscillating term of order
$x^{\beta}$, so the zeros farthest to the right cause the largest
irregularities among the primes. The Riemann hypothesis holds if
and only if, for every $\eps>0$ and all sufficiently large $x$, the
number of primes up to $x$ differs from
\[
\int_2^x\frac{\dd u}{\log u}
\]
by at most $x^{1/2+\eps}$. The error is then barely larger than
the square root of $x$, and no exponent smaller than $\tfrac12$ is
possible, since $\zeta(s)$ does have zeros on the critical line.

The \defterm{Riemann hypothesis for Dirichlet $L$-functions} asserts
that, for every Dirichlet character $\chi$, every zero of the
$L$-function $L(s,\chi)$ in the strip $0<\re s<1$ lies on the
critical line. This statement is called the generalized Riemann
hypothesis in~\cite{Alp} and in much of the literature, and the
extended Riemann hypothesis elsewhere; we use neither name. The
hypothesis plays the same role for the primes in an arithmetic
progression that the Riemann hypothesis plays for the primes as a
whole; see~\cite[Ch.~8 and Ch.~12]{Dav}.

\bigskip

On November~20, 2026, Alp\"oge~\cite{Alp} released a library for
the Lean proof assistant, written with the large language model
Claude (Anthropic), in which both statements are derived from
Lean's three standard axioms. The original release comprises
$175{,}187$ files and about $17.4$ million lines~\cite{Ask}. Within
days it was rewritten in a far shorter form by Sernau, with
colleagues at Anthropic and with Claude~\cite{Ser}, and since
November~25 the main branch of the repository~\cite{LeanRH}
maintained by the Lean community has been built on that rewriting.
The statements of the final theorems
are those of the original release. Throughout this paper, the Lean
source, or simply the source, means the main branch
of~\cite{LeanRH}, and the organization
of the proof that we describe is that of the rewriting.

The Lean kernel certifies that the argument is correct. However, it
does not reveal the ideas, which lie buried under a mass of detail.
The aim of the present paper is to describe how the proof is
organized, namely what is compared with what, where the primes
enter, and why the exponent $\tfrac12$ emerges.

\subsection{Results}

This paper is an expository account of the proof of the Riemann
hypothesis for Dirichlet $L$-functions due to Alp\"oge, with
Claude~\cite{Alp}.

Several accounts of the proof already exist. The
rewriting~\cite{Ser} is accompanied by a reading guide. For the zeta
function, Liu~\cite{Liu} gives a complete written proof that follows
the rewriting and is independent of the formalization,
Wang~\cite{Wang} gives another, and the working guide~\cite{Guide}
prepared at the ``behest of Rubinstein''
explains the original release.
Askianakis~\cite{Ask} traces $58$ steps of the original release
to the earlier literature.
Naskr{\fontencoding{T1}\selectfont\k{e}}cki~\cite{Nas}
maps the architecture of the original release, and
Sutherland~\cite{Sut} records independent checks of the original
release and of the rewriting.

These accounts are aimed at completeness or at provenance, and the
written proofs run to several hundred pages each. The aim here is
different. We treat all Dirichlet characters at once, as the formal
proof does, and we ask only how the proof is organized. The argument
rests on three theorems about a lattice of automorphic forms, which
are stated precisely in Section~\ref{sec:ABC}, where their proofs
are outlined. Everything that connects those theorems to
Theorem~\ref{thm:main} is classical or elementary, and we give
these deductions in full (Lemma~\ref{lem:rem} and
Sections~\ref{sec:reduction}, \ref{sec:lattices},
and~\ref{sec:conclusion}), apart from the
one-sided criterion, Proposition~\ref{prop:criterion}, which we
state and only sketch. For everything else we state what is proved
and refer to~\cite{LeanRH}, statement by statement.

The theorem established in~\cite{LeanRH} is the following.

\begin{theorem}[Alp\"oge, with Claude~\cite{Alp,LeanRH}]\label{thm:main}
The Riemann hypothesis for Dirichlet $L$-functions is true.
That is, for every
Dirichlet character $\chi$, every zero of $L(s,\chi)$ in the strip
$0<\re s<1$ lies on the critical line $\re s=\tfrac12$.
\end{theorem}

This is \leanname{LFunction_eq_zero_re}. The case of the trivial
character is the Riemann hypothesis, which the Lean source records
as \leanname{riemannHypothesis}, a theorem whose statement is
Mathlib's own \leanname{RiemannHypothesis}. Both are derived there
from the half-plane form
\leanname{LFunction_ne_zero_of_half_lt_re}, which asserts that
$L(s,\chi)$ has no zeros in the half-plane $\re s>\tfrac12$. The
half-plane form is also what the argument described in this paper
produces; the theorem follows from it by the functional
equation. The formal statements, which must also provide for the
conventional value that a function in Lean has at its pole, are
examined in Section~\ref{sec:lean}.

\bigskip

Theorem~\ref{thm:main} is deduced from an estimate for primes of
a kind that goes back to Mertens. Let $\qz$ be a positive multiple
of $18480=2^4\cdot 3\cdot 5\cdot 7\cdot 11$, and let $\dK$ be a
prime such that $\dK\equiv \qz/2-1\bmod \qz$. Since $16$ divides
$\qz$, we have $-\dK\equiv 1\bmod 8$, and $-\dK\equiv 1\bmod p$ for
every odd prime $p$ dividing $\qz$. Hence $-\dK$ is a square in
$\Q_p$ for every prime $p$ dividing $\qz$, so all of
these primes split in the imaginary quadratic field
$\fldK\defeq\Q(\sqrt{-\dK})$. Let $\chiK$ be the \defterm{Legendre symbol}
$(\cdot/\dK)$. A prime $p\ne\dK$ splits in $\fldK$ if
$\chiK(p)=1$, and it is inert if $\chiK(p)=-1$. For an integer
$q\ge 1$ put
\be\label{eq:lambda}
\lambda_q(n)\defeq
\begin{cases}
\Lambda(n)\bigl(1-\chiK(n)\bigr)&\quad\text{if $n\equiv 1\bmod q$},\\
0&\quad\text{otherwise},
\end{cases}
\ee
where $\Lambda$ is the von Mangoldt function. Thus $\lambda_q\ge 0$.
In the residue class of $1$ modulo $q$, the function $\lambda_q$
equals $2\Lambda(n)$ at the odd powers of the inert primes, it
equals $\log\dK$ at the powers of $\dK$, and it vanishes at every
other integer. In effect, the function $\lambda_q$ counts the
inert primes in one
residue class.

By the theorem of Mertens for arithmetic progressions, the sum of
$\lambda_q(n)/n$ over $n\le x$ is $\log x/\varphi(q)$ plus a
constant, up to a quantity that tends to zero. We work with a
smoothed form of that quantity, namely
\be\label{eq:Rq}
\prem_q(x)\defeq\sum_{n\le x}\lambda_q(n)\Bigl(\frac1n-\frac1x\Bigr)
-\frac{\log x}{\varphi(q)}-\cst_q\qquad(x\ge 1),
\ee
where $\cst_q$ is the constant, depending on $q$ and $\dK$, for
which $\prem_q(x)\to 0$ as $x\to\infty$. How fast it tends to zero
is governed by zeros. A zero $\rho$ of one of the $L$-functions
involved makes $\prem_q(x)$ oscillate with an amplitude of order
$x^{\re\rho-1}$, so the Riemann hypothesis for Dirichlet
$L$-functions predicts a
remainder of size $x^{-1/2+\eps}$.

\begin{theorem}[One-sided bound~\cite{LeanRH}]\label{thm:onesided}
Let $\qz$ and $\dK$ be as above. For every $\eps>0$ and all
sufficiently large $x$, we have
\[
\prem_{\qz}(x)\le\bigl(128\,\varphi(\qz)+32\bigr)\,x^{-1/2+\eps}.
\]
\end{theorem}

This is \leanname{eventually_primeRemainder_le_mul_rpow}. Two
features of the statement deserve comment. First, it is an upper
bound only. No lower bound for $\prem_{\qz}(x)$ is proved, and none
is needed, as we explain in Section~\ref{sec:reduction}. Second,
the exponent $-\tfrac12$ cannot be lowered in any bound for
$|\prem_{\qz}(x)|$, since the twists $L(s,\psi\chiK)$ of the
functions $L(s,\psi)$, $\psi$~modulo~$\qz$, have more zeros on the
critical line than these functions have, and it cannot be lowered
in the upper bound alone unless one of the twists vanishes at
$s=\tfrac12$ (Section~\ref{sec:sqrt}). In the proof, the factor
$x^{-1/2}$ is the reciprocal of the number $\mlift\asymp\sqrt{x}$
of theta lifts in a chain.

The choice of $\mlift$ is the one step that Alp\"oge singles out
in the note that accompanied the release~\cite{Alp}; see
\S\ref{sec:stepanov}.

\subsection{Outline of the proof}\label{sec:outline}

The proof bounds the covolume of one lattice from above and from
below. We organize the outline around three questions, and we add
a word on the passage from primes to zeros.

\subsubsection*{What is compared with what?} A lattice cannot
contain a full set of independent vectors that are shorter than
its covolume allows (\S\ref{sec:model}). The lattice in question
lies in a space of automorphic forms on a unitary group over the
field $\fldE\defeq\fldK(\rootu)$, where $\rootu$ is a root of unity
of large order, and a form is declared to be \emph{integral} if its image
under a chain of $\mlift$ theta lifts is integral
(Section~\ref{sec:data}). \ThmA{} produces target forms whose lifts
are short and bounds their index, \ThmB{} shows that these forms
span almost all of the space, and \ThmC{} bounds the covolume of
any such family from below (Section~\ref{sec:ABC}).
The upper and lower bounds share a main term, which cancels
(Section~\ref{sec:conclusion}). The lower bound is an instance of
the product formula, in a form that allows the auxiliary data to
change from prime to prime (Section~\ref{sec:lattices}).

\subsubsection*{Where do the primes enter?} They enter as
divisibility. The entries of the matrix of a theta lift are
derivatives at the origin of theta functions with complex
multiplication. At a prime $p$ that is inert in $\fldK$, a
derivative of order $j$ is divisible by a power of $p$ whose
exponent is $j(p^{-1}+p^{-3}+\cdots)$ to leading order. Weighted by
$2\log p$ and summed over~$p$, this is
$j\sum_n\Lambda(n)(1-\chiK(n))/n$, suitably truncated. The product
formula says that divisibility cannot exceed size, and this is an
upper bound for a sum over inert primes (\S\ref{sec:rankone},
Section~\ref{sec:theta}).

\subsubsection*{Why is the exponent $\tfrac12$?} After the main
term cancels, what remains is $\mlift$ times the remainder of the
prime sum on one side, and an error that does not depend on
$\mlift$ on the other (Proposition~\ref{prop:star}). Dividing by
$\mlift$ gives Theorem~\ref{thm:onesided}, since
$\mlift\asymp\sqrt{x}$. The step at which a longer chain fails is
located in Section~\ref{sec:sqrt}.

\subsubsection*{From the primes to the zeros} A classical argument
of Landau shows that a one-sided bound of the form
$\prem_{\qz}(x)\le Ax^{\beta-1}$ excludes zeros of the functions
$L(s,\psi)$, $\psi$~modulo~$\qz$, in the half-plane $\re s>\beta$,
provided that certain quadratic twists have no zeros there. The
proviso is removed by varying the prime $\dK$
(Proposition~\ref{prop:criterion})
in Section~\ref{sec:reduction}.

\subsubsection*{Plan of the paper} The complete deductions are in
Sections~\ref{sec:reduction}, \ref{sec:lattices},
and~\ref{sec:conclusion}, together with the proof of
Lemma~\ref{lem:rem} in Section~\ref{sec:theta}, apart from
Proposition~\ref{prop:criterion}, which is only sketched.
Section~\ref{sec:data} fixes the data, and Section~\ref{sec:theta}
describes, in part heuristically, how the prime sum arises. The
three main theorems are stated in Section~\ref{sec:ABC}, where their
proofs are outlined. Section~\ref{sec:shape} and
Sections~\ref{sec:sqrt} and~\ref{sec:lean} are commentary, and
nothing in the deductions depends on them.

\subsection{Conventions}

Throughout, $\qz$ is a positive multiple of $18480$ and $\dK$ is a prime
with $\dK\equiv \qz/2-1\bmod \qz$. We put $\fldK\defeq\Q(\sqrt{-\dK})$, and
$\chiK$ is the Legendre symbol modulo~$\dK$. The functions $\lambda_q$
and $\prem_q$ are defined by \eqref{eq:lambda} and
\eqref{eq:Rq}, respectively.

The letter $p$ always denotes a prime number, $\Lambda$ is
the von Mangoldt function, and $\varphi$ is the Euler function. We
write $|\cA|$ for the cardinality of a finite
set~$\cA$, and
\[
u_+\defeq\max\{u,0\}\qquad(u\in\R).
\]
We use the symbols
$\ll$, $\gg$, $\asymp$, and $O$ with their usual meanings; any implied
constants may depend on $\qz$ and $\dK$ but are otherwise absolute.

Names set in typewriter type, such as \leanname{star_inequality}, are the
names of declarations or files in the Lean source~\cite{LeanRH}. For
the automorphic and Galois-theoretic notions of
Sections~\ref{sec:data}--\ref{sec:ABC} we follow the vocabulary of the
reading guide in~\cite{LeanRH}, which is the authority on all
definitions.

\subsection{Dependency diagram}\label{sec:diagram}

Figure~\ref{fig:dep} shows how the results of the paper depend on one
another. An arrow points from what is used to what uses it. The boxes
with dashed borders stand for bodies of known theory, which the Lean
source proves in the form that it needs, and the three boxes with
double borders stand for the three long arguments of the proof. The
data of Section~\ref{sec:data} enter the three long arguments, the
three theorems, Lemma~\ref{lem:rem}, Proposition~\ref{prop:star},
and Theorem~\ref{thm:onesided}, and those arrows are omitted.

\par\bigskip\medskip\noindent
\begin{minipage}{\textwidth}
\centering
\makeatletter\def\@captype{figure}\makeatother
\begin{tikzpicture}[x=3.95cm,y=0.85cm,>={Stealth[length=2mm]},
  box/.style={draw, rounded corners=2pt, align=center,
    font=\scriptsize, inner sep=3pt, text width=3.3cm,
    execute at begin node={\hyphenpenalty=10000\relax},
    minimum height=9mm},
  known/.style={box, dashed},
  block/.style={box, double},
  main/.style={box, thick}]
\node[known] (K1) at (0,0) {CM theta functions\\ divisibility at
  inert primes, the period $\per$};
\node[known] (K2) at (1,0) {Theta correspondence\\ seesaw pairs,
  Siegel--Weil, Rallis};
\node[known] (K3) at (2,0) {Poincar\'e series\\ unfolding, a simple
  trace formula};
\node[known] (K4) at (3,0) {Galois representations\\ $p$-adic Hodge
  theory, Selmer groups};
\node[block] (U) at (0.25,-2.3) {Upper bound\\ the composite lift\\
  (Section~\ref{sec:theta}, \S\ref{sec:outlineA})};
\node[block] (Sp) at (1.5,-2.3) {Spanning\\ a second moment\\
  (\S\ref{sec:outlineB})};
\node[block] (Lo) at (2.75,-2.3) {Lower bound\\ determinants, one
  lift, congruences (\S\ref{sec:C})};
\node[main] (A) at (0.25,-4.5) {\ThmA\\ short forms,
  small index};
\node[main] (B) at (1.5,-4.5) {\ThmB\\ enough forms};
\node[main] (C) at (2.75,-4.5) {\ThmC\\ integral forms
  are long};
\node[box] (H) at (3,-6.5) {Proposition~\ref{prop:twist}\\ a twist
  for each prime (Section~\ref{sec:lattices})};
\node[box] (T) at (0,-6.5) {Lemma~\ref{lem:rem}\\ remainder
  identity};
\node[main] (S) at (1.5,-6.5) {Proposition~\ref{prop:star}\\ main
  inequality};
\node[known] (P) at (0,-8.5) {Classical theory of primes\\ zero-free
  region, Landau's lemma, character sums};
\node[main] (O) at (1.5,-8.5) {Theorem~\ref{thm:onesided}\\
  one-sided bound};
\node[box] (L0) at (3,-8.5) {Lemma~\ref{lem:polar}\\ polar
  structure};
\node[box] (L) at (3,-10.5) {Proposition~\ref{prop:criterion}\\
  one-sided criterion};
\node[main, very thick] (G) at (1.5,-10.5) {Theorem~\ref{thm:main}\\
  \mbox{$L(s,\chi)\ne 0$}\\ \mbox{for $\re s>\frac12$}};
\draw[->] (K1) -- (U); \draw[->] (K2) -- (U); \draw[->] (K2) -- (Lo);
\draw[->] (K3) -- (Sp); \draw[->] (K4) -- (Lo);
\draw[->] (U) -- (A); \draw[->] (Sp) -- (B); \draw[->] (Lo) -- (C);
\draw[->] (H) -- (C);
\draw[->] (A) -- (S); \draw[->] (B) -- (S); \draw[->] (C) -- (S);
\draw[->] (S) -- (O); \draw[->] (T) -- (O); \draw[->] (P) -- (O);
\draw[->] (L0) -- (L); \draw[->] (O) -- (G); \draw[->] (L) -- (G);
\draw[->] (P.south) -- (0,-11.5) -| (L.south);
\end{tikzpicture}
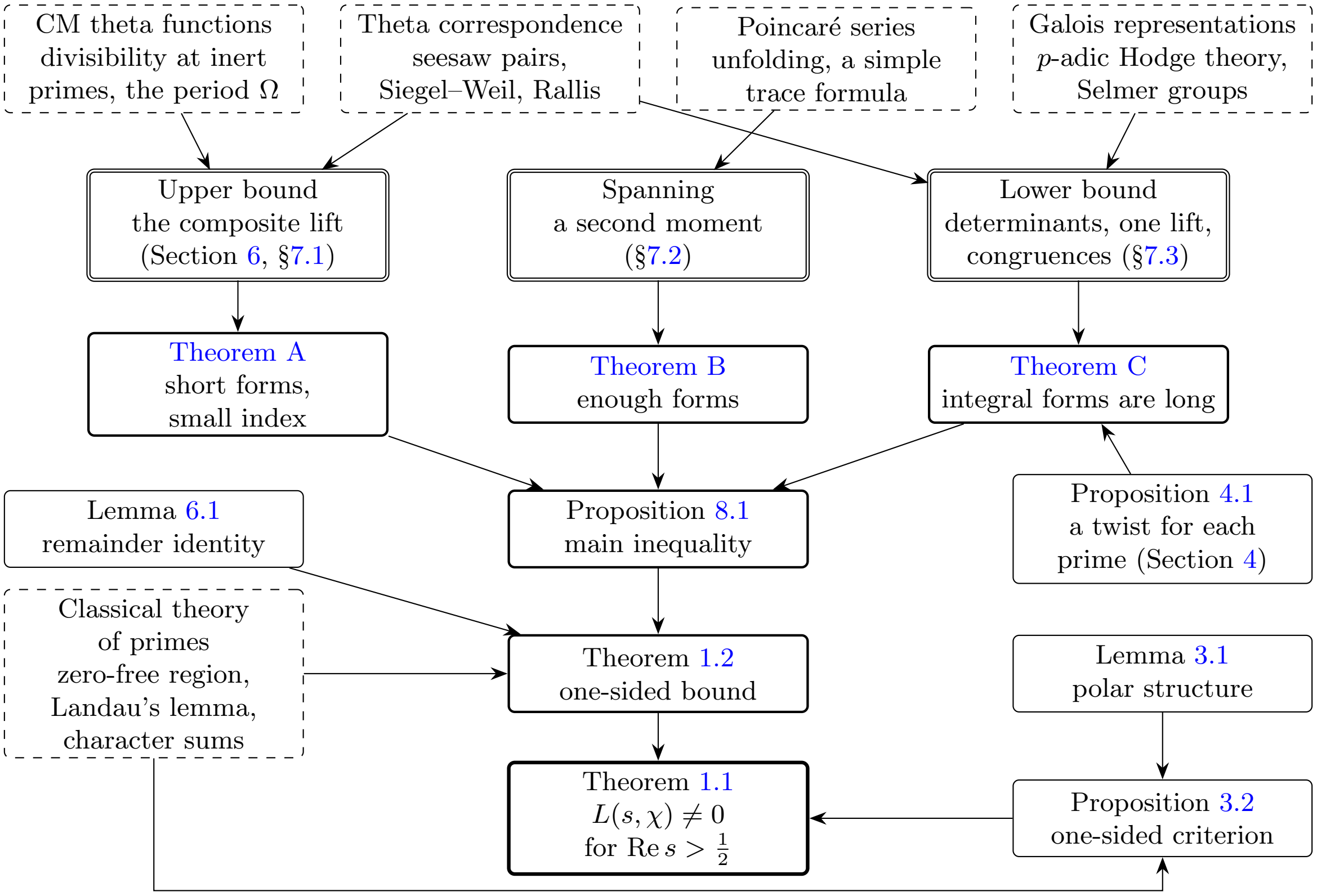
\caption{The dependency diagram of the proof. Dashed borders mark
known theory, double borders the three long arguments, and heavy
borders the main line.}
\label{fig:dep}
\end{minipage}
\medskip

The diagram is best read from the bottom. Theorem~\ref{thm:main} needs
only the one-sided bound and the criterion that converts it into a
statement about zeros (Section~\ref{sec:reduction}). The one-sided
bound has three inputs, namely the main inequality, the remainder
identity, which brings $\prem_{\qz}$ into the main inequality, and the
prime number theorem, which shows that the other terms of the identity
are negligible (Section~\ref{sec:conclusion}). The main inequality is
a comparison of two bounds for one covolume, and nothing enters its
proof except Theorems~A, B, and~C.

The three theorems use arguments that are nearly
independent of one another, and each draws on a different part of
the theory of automorphic forms. The upper bound is explicit. The
problem is moved
to a tower of definite unitary groups, where a form is a
function on a finite set and a theta lift is a matrix of derivatives
of theta functions with complex multiplication, and there the
argument bounds sizes and counts powers of primes. The spanning
argument is analytic,
and it computes a second moment of Poincar\'e series, with a main term
that must be exact to within a factor very close to one
(\S\ref{sec:outlineB}). The lower
bound is arithmetic. Here the determinant of a chain of theta
lifts is computed as a product of critical values of Hecke
$L$-functions and of congruence numbers, and the latter are
controlled by Galois cohomology.
The abstract statement that receives this information is
Proposition~\ref{prop:twist}. The upper bound and the lower bound
are tied together by one number, the main amount $\hmain$ of
\eqref{eq:hmain}. This number is the leading term of the bound in
\ThmA{} and of the bound in \ThmC. In the main inequality the two
occurrences cancel, and what is left is the remainder of the prime
sum on one side and the errors on the other.

\section{The shape of the argument}
\label{sec:shape}

This section contains no proof on which the rest of the paper
depends, and a reader who wants only the deductions may pass
directly to Section~\ref{sec:reduction}. The section offers three aids to
reading. The first is a model, a statement about lattices in a
Euclidean space of which the central comparison is an elaboration;
the second is an analogy with the argument of Stepanov for curves
over finite fields; the third is a \emph{toy}, a single derivative of a
single function on an elliptic curve with complex multiplication,
in which one can watch the primes enter and see what the actual proof
must add.

\subsection{The lattice model}\label{sec:model}

Let $\Lmod$ be a lattice in a Euclidean space of dimension $n$, and
let $y_1,\ldots,y_n$ be linearly independent vectors of $\Lmod$.
The Gram determinant of $\famy$ is at least that of a basis of
$\Lmod$, and by Hadamard's inequality it is at most the product
of the numbers $\|y_j\|^2$. Thus, if the Gram determinant of a
basis of $\Lmod$ is at least $\er^{nh}$, and if
$\|y_j\|^2\le\er^{h-\varrho}$ for every $j$, then
\[
nh\le n(h-\varrho),
\]
and therefore $\varrho\le 0$. \emph{A lattice cannot contain a full set
of independent vectors that are shorter than its covolume allows.}
In rank one, this is the statement that a nonzero integer has
absolute value at least one.

We refer to the argument of the preceding paragraph as
\defterm{the model}. The proof of
Theorem~\ref{thm:onesided} is the model, applied to a particular lattice,
and the following dictionary connects the two. The lattice $\Lmod$
stands for the integral target forms, a lattice in a space of
automorphic forms that is described in Section~\ref{sec:data}.
The dimension $n$ stands for the dimension $\dT$ of that space.
The number $h$ stands for the main amount $\hmain$ of
\eqref{eq:hmain}, which is assembled from sizes and prime sums at
auxiliary scales and which matters only because it occurs on both
sides. The number $\varrho$ stands for $\mlift\cdot\rem$, where $\mlift$
is the number of theta lifts in a chain and $\rem$ is the total
remainder of Lemma~\ref{lem:rem}. By that lemma and the prime
number theorem, $\rem$ is a positive multiple of
$\prem_{\qz}(x)$ up to negligible terms. The conclusion
$\varrho\le 0$ is thus an upper bound for $\prem_{\qz}(x)$.

The three theorems of Section~\ref{sec:ABC} supply the hypotheses
of the model, and three features of those theorems have no
counterpart in it. First, each bound carries an error, a multiple
of $\npl \asc\LL^4$ or of $\npl \asc\LL^3$. The quantities $\npl$,
$\asc$, $\bsc$, and $\LL=\log\bsc$ are scales that are fixed in
Section~\ref{sec:data} (Table~\ref{tab:scales}). For the present
purpose one needs to know only that $\LL$ is about $x^{\eps}$ with
a small $\eps>0$, so that a power of $\LL$ costs a small power
of $x$. Second, the short
vectors are integral only up to a finite index, which
\ThmA\,$(b)$ bounds, and the index enters \ThmC{} twice because a
Gram determinant is quadratic. Third, the vectors of \ThmB{} span
a subspace of dimension at least $(1-4/\bsc^2)\dT$ and not the
whole space, and \ThmC{} is stated for families of that size.

The proof of Proposition~\ref{prop:star} is the model with the
errors and the index restored. The inequality $\varrho\le 0$
becomes $\mlift\cdot\rem\le\npl\asc\LL^5$, in which the right side does
not depend on~$\mlift$, and the exponent $\tfrac12$ comes from
dividing by $\mlift$.

\subsection{Stepanov's argument and a dictionary}
\label{sec:stepanov}

This subsection is heuristic. We set the present proof beside the
elementary proof of the Riemann hypothesis for curves over finite
fields, and every correspondence asserted here is an analogy and
not a statement of the Lean source.

In this subsection only, $q$ denotes the cardinality of a finite
field. Let $\sC$ be a smooth projective curve of genus $g$ over a
field with $q$ elements, where $q$ is a square number and $q>(g+1)^4$.
The argument of Stepanov~\cite{Step}, in the form that
Bombieri~\cite{Bom} gave it, runs as follows. One builds a nonzero
rational function on $\sC$, with a pole at one rational point only,
as a combination of products of a function raised to a power of the
characteristic of the field and a function composed with the Frobenius
map. The
Frobenius map fixes the rational points, and for this reason such a
combination can be made to vanish to high order at every other
rational point while its degree remains small. A nonzero function
has no more zeros than poles, counted with multiplicity, so the
number of rational points times the order of vanishing is at most
the degree. With an order of vanishing of about $\sqrt q$, the
count of rational points is at most $q+1+(2g+1)\sqrt q$. The
argument yields this upper bound and nothing else. The matching
lower bound is deduced afterward, by applying the upper bound to
other curves.

The present proof has the same parts, as the table below
records.

\begin{table}[ht]
\centering
\renewcommand{\arraystretch}{1.15}
\small
\begin{tabular}{@{}>{\raggedright\arraybackslash}p{6.1cm}@{\hspace{9mm}}
  >{\raggedright\arraybackslash}p{8.1cm}@{}}
\toprule
Stepanov and Bombieri & The present proof\\
\midrule
The auxiliary function
& The lattice of target forms, with integrality tested after a
chain of theta lifts (Section~\ref{sec:data})\\
\addlinespace[3pt]
The order of vanishing at a rational point
& The number $\mlift$ of theta lifts in a chain\\
\addlinespace[3pt]
The Frobenius map, which fixes the rational points
& The Frobenius elements at the inert primes, which permute the
infinite places of $\fldE$ (Section~\ref{sec:theta})\\
\addlinespace[3pt]
One auxiliary function for the one Frobenius map
& A twist $\tw_\emb$ for each pair $\emb$
(Proposition~\ref{prop:twist})\\
\addlinespace[3pt]
The degree of a divisor; zeros against poles
& The covolume of a family of forms; size against divisibility, by
the product formula (Section~\ref{sec:lattices})\\
\addlinespace[3pt]
The auxiliary function is not zero
& The lifts of integral forms are long, and the short forms span
(\ThmC{} and \ThmB)\\
\addlinespace[3pt]
An upper bound for the number of points, and no lower bound
& An upper bound for $\prem_{\qz}(x)$, and no lower bound
(Theorem~\ref{thm:onesided})\\
\addlinespace[3pt]
The order of vanishing is about $\sqrt q$
& $\sqrt x\le\mlift\le 2\sqrt x$ (Table~\ref{tab:scales})\\
\bottomrule
\end{tabular}
\end{table}

The analogy is Alp\"oge's own. The note that accompanied
the release~\cite{Alp} calls the argument a descendant of
Stepanov's. According to the note, the integers offer no evident
notion of multiplicity, which would amount to differentiating whole
numbers, and a theta lift between definite unitary groups plays the
part of one order of multiplicity, so that a chain of lifts imitates
vanishing to high order. For a sum over the von Mangoldt function
of length $X$, the suggestion to take a chain of about $\sqrt X$
lifts came from Claude. The note presents that suggestion as the
one line that should astonish fellow mathematicians.

\bigskip

\begin{quote}
\centering\itshape
And yet, what else could it be?\par
\smallskip
\upshape \hskip3in--- Alp\"oge~\cite{Alp}
\end{quote}

\bigskip

The analogy ends at the Frobenius map. A curve over a finite field
has one Frobenius map, and the auxiliary function is built with it
one time. Over $\Q$ every prime has its own Frobenius element. The
present proof meets this difficulty in two ways. First, all of the
Frobenius elements act on one finite set. Since
$\fldE=\Q(\sqrt{-\dK},\rootu)$ is abelian over $\Q$, the odd powers
of the Frobenius element at a prime $p$ that is inert in $\fldK$
and unramified in $\fldE$, composed with complex conjugation,
permute the infinite places of $\fldE$, and these permutations are
the passage from a place to its \emph{partner} in
Section~\ref{sec:theta}. Second, the auxiliary data are allowed to
depend on the prime. In Definition~\ref{def:height} the multiplier
$\Hmult$ is a single number, whereas $y_\emb$ may vary with the
pair $\emb$, and in Proposition~\ref{prop:twist} the twist
$\tw_\emb$ is chosen for each pair $\emb$ separately. The Lean
source supplies its twists in the same way, as a family
$(\tw_\emb)_{\emb\in\embset}$ in which the modulus of $\tw_\emb$ is
prime to the prime of~$\emb$ (\S\ref{sec:C}). \emph{We do not know
whether the twist must vary.}

\subsection{Rank one: a single derivative}\label{sec:rankone}

This subsection is heuristic. The mechanism is shown with one
elliptic curve, one function, and one derivative, and the toy fails
in three ways, each of which accounts for a part of the actual
argument.

Let $\sC$ be an elliptic curve with complex multiplication by the
ring of integers of $\fldK$, given by a Weierstrass equation
$y^2=4x^3-g_2x-g_3$ with integral coefficients in a number field,
and let
\[
u(z)\defeq-\frac{2\wp(z)}{\wp'(z)}=z+\cdots
\]
be the inverse of the formal logarithm of $\sC$, as a function of
the analytic variable $z$. For an integer $j\ge 1$ put
$\alpha_j\defeq u^{(j)}(0)$. This is the derivative and not the
Taylor coefficient. The number $\alpha_j$ is a polynomial in $g_2$
and $g_3$ with rational coefficients, and two things can be said
about it. The first concerns its size. The function $u$ is
meromorphic and has poles, so its Taylor series has a finite radius
of convergence, and Cauchy's inequality gives
\be\label{eq:toy-size}
2\log|\alpha_j|\le 2\log j!+O(j).
\ee
The conjugates of $\alpha_j$ are the corresponding derivatives for
the finitely many conjugate curves, and they satisfy the same
bound.

The second concerns its divisibility. At a prime $p\ge 5$ the
number $\alpha_j$ is integral, and at a prime that splits in
$\fldK$ no more can be said in general. At a prime $p\ge 5$ of good
reduction that is inert in $\fldK$ the curve is supersingular, its
formal group is a Lubin--Tate group of height two, and the
coefficient of $z^j$ in $u$ has valuation at least
$-(j-1)/(p^2-1)$. Multiplication by $j!$ then shows that $\alpha_j$
is divisible by a power of $p$ whose exponent is
\[
j\bigl(p^{-1}+p^{-3}+p^{-5}+\cdots\bigr)-O(\log j/\log p);
\]
see~\cite[\S I.3]{Guide}. Divisibility of this kind was discovered
by Katz~\cite{Katz} for the Bernoulli--Hurwitz numbers, which come
from the expansion of $\wp$.

Suppose that $\alpha_j\ne 0$. The product formula, in the form
proved after Definition~\ref{def:height}, sets the divisibility of
a nonzero algebraic number against its size. If $\alpha_j$ is
divisible by $p^{e_p}$ at every place above $p$, for every prime
$p$, then the sum of the numbers $2e_p\log p$ is at most the
largest of the numbers $2\log|\sigma(\alpha_j)|$ with
$\sigma\in\AutC$. By \eqref{eq:toy-size} the latter is at most
$2\log j!+O(j)$. On the other side, an inert prime $p$ contributes
$2\log p$ times $j(p^{-1}+p^{-3}+\cdots)$ to leading order, which
is $j$ times the sum of $2\log p/n$ over the odd powers $n$ of $p$.
Since $\Lambda(n)(1-\chiK(n))$ equals $2\log p$ at the odd powers
of an inert prime~$p$ and vanishes at its even powers and at powers
of the split primes, the comparison reads
\be\label{eq:toy}
\text{if $\alpha_j\ne 0$, then}\qquad
j\sum_{n\le j}\frac{\Lambda(n)\bigl(1-\chiK(n)\bigr)}{n}
\le 2\log j!+E_j.
\ee
Here, $E_j$ collects what the leading terms omit, namely the term
$O(j)$ of \eqref{eq:toy-size}, the shortfall of each exponent from
its leading term, and the primes $2$, $3$, and $\dK$, at which
neither statement on divisibility applies. The shortfall at each
inert prime $p\le j$ is $O(\log j/\log p)$. Suppose further that
the primes $2$ and $3$ cost at most $O(j)$. Then $E_j=O(j)$, and since
$\log j!=j\log j+O(j)$, division of \eqref{eq:toy} by $j$ gives
\[
\sum_{n\le j}\frac{\Lambda(n)\bigl(1-\chiK(n)\bigr)}{n}
\le 2\log j+O(1).
\]
This is an upper bound for a sum over inert primes, obtained from
two facts about a single number.

The toy fails in three ways. First, the bound is too
large by a
factor of two, since by the theorem of Mertens the sum is in fact
$\log j+O(1)$. The divisibility of $\alpha_j$ accounts for half of
its size. A reduced theta function $\thF$, as
in~\cite[Example~1.9]{BK}, grows like a Gaussian, so that
$|\thF^{(j)}(0)|^2$ has the size of $j!$ and not of $(j!)^2$, but
in one variable such a function loses the divisibility. According
to~\cite[\S4]{BK}, the radius of convergence of its Taylor series
at an inert prime corresponds to the exponent
$j(p^{-2}+p^{-4}+\cdots)$ only. According
to~\cite[\S I.3--I.4]{Guide}, the theta functions of several
variables in the proof have the small size and the full
divisibility at once (Section~\ref{sec:theta}).

Second, nothing is known about the vanishing of $\alpha_j$, and
the product formula says nothing about the number zero. The proof
replaces the number by a lattice and nonvanishing by a covolume
(\S\ref{sec:model}, Section~\ref{sec:lattices}), and the place of
the hypothesis $\alpha_j\ne 0$ is taken by a theorem, namely \ThmC.

Third, even with the two sides matched the bound would save
nothing, since the remainder of the prime sum enters
\eqref{eq:toy} multiplied by $j$ and the error $E_j$ is of the
same order. The proof removes the
loss in the exponents by weights. A derivative of order $j$ is set
against a weight $\wt$ at a partner place, and the exponent $j/p^e$
becomes $(j/p^e-\wt)_+$ (Section~\ref{sec:theta}). A saving then
requires a quantity that multiplies the remainder and not the
errors, and in the proof that quantity is the number $\mlift$ of
theta lifts in a chain (Section~\ref{sec:sqrt}).

\section{The analytic reduction}
\label{sec:reduction}

We begin with the passage from Theorem~\ref{thm:onesided} to
Theorem~\ref{thm:main}. In this section $q$ is a positive integer
and $\dK$ is an odd prime not dividing $q$.

\subsection{The transform of the remainder}

For a Dirichlet character $\psi$~modulo~$q$, let $L_*(s,\psi)$
denote the function $L(s,\psi)$, multiplied by $s-1$ if $\psi$ is
principal, so that $L_*(s,\psi)$ is entire in all cases.
Since $\dK\nmid q$,
no character $\psi\chiK$ is principal. By the
orthogonality of characters, the indicator of the class
$n\equiv 1\bmod q$ is the mean of $\psi(n)$ over the
characters~$\psi$~modulo~$q$, and $-L'/L(s,\psi)$ is the Dirichlet
series attached to
$\Lambda\psi$. Consequently
\be\label{eq:dirichlet-series}
\sum_{n\ge 1}\frac{\lambda_q(n)}{n^s}
=\frac{s}{\varphi(q)(s-1)}+\Gfun_q(s)\qquad(\re s>1),
\ee
where
\[
\Gfun_q(s)\defeq\frac1{\varphi(q)}\biggl(\,\sum_{\psi\bmod q}
\Bigl(\frac{L_*'}{L_*}(s,\psi\chiK)
-\frac{L_*'}{L_*}(s,\psi)\Bigr)-1\biggr).
\]
By Perron's formula, the sum in \eqref{eq:Rq} is obtained by
integrating the series \eqref{eq:dirichlet-series} at $s+1$ against
the kernel $x^s/(s(s+1))$. With the polar term written as
$s/(s-1)$, the residue at $s=0$ is exactly
$\log x/\varphi(q)+\Gfun_q(1)$, and therefore
\[
\cst_q=\Gfun_q(1).
\]

For a complex number~$\rho$, let $\nzer(\rho)$ be the sum over
$\psi$~modulo~$q$ of the orders of vanishing of $L_*(s,\psi)$
at~$\rho$, and let $\nzertw(\rho)$ be the corresponding sum for the
twists $L_*(s,\psi\chiK)$.

\Needspace*{13\baselineskip}
\begin{lemma}\label{lem:polar}
Suppose that $\dK\equiv 7\bmod 8$. Then the function
\[
\Ffun_q(s)\defeq\int_0^\infty \prem_q(\er^v)\,\er^{(1-s)v}\dd v
\]
has a meromorphic continuation to the half-plane $\re s>0$ with at
most simple poles. The continuation is regular at $s=1$, and at
every point $\rho\ne 1$ its residue is
\[
\frac{\nzer(\rho)-\nzertw(\rho)}{\varphi(q)\,\rho\,(1-\rho)}.
\]
\end{lemma}

This is \leanname{isPolar_primeRemainder}. The proof is a partial
summation applied to \eqref{eq:dirichlet-series}, as
in~\cite[Ch.~17--19]{Dav}. At a point $\rho\ne 1$ the function
$\Gfun_q$ has at most a simple pole, with residue
$(\nzertw(\rho)-\nzer(\rho))/\varphi(q)$, and the transform turns
this residue into that of $\Ffun_q$. The point of the lemma is the
sign. \slogan{The zeros of the functions $L(s,\psi)$
contribute to the residues of $\Ffun_q$ with one sign, and the
zeros of the quadratic twists $L(s,\psi\chiK)$ contribute with the
other.}

\subsection{The one-sided criterion}

\begin{proposition}[One-sided criterion]\label{prop:criterion}
Let $\qz$ be a positive multiple of $8$, let $\dz$ be an integer
coprime to $\qz$ and congruent to $7$ modulo $8$, and let
\mbox{$\beta>\tfrac12$}. Suppose that for each prime $\dK\equiv\dz\bmod\qz$
there is a number $A$, which may depend on $\dK$, such that
\[
\prem_{\qz}(x)\le A\,x^{\beta-1}
\qquad\text{for all sufficiently large $x$.}
\]
Then, for every character $\psi$~modulo~$\qz$,
\[
L(\rho,\psi)\ne 0
\qquad\text{whenever $\rho\ne 1$ and $\re\rho>\beta$.}
\]
\end{proposition}

This is \leanname{LFunction_ne_zero_of_primeRemainder_le}.
Statements of this kind go back to Landau~\cite{Lan}; see
also~\cite[\S15.1]{MV} and~\cite{Suz}. In the literature they carry
the hypothesis that the relevant $L$-functions have no real zeros
in $(\beta,1)$. Here there is no such hypothesis, and the bound is
required instead for every prime $\dK$ in a residue class. The
configuration used in the Lean proof is shown in
Figure~\ref{fig:halfplane}.

\begin{figure}[ht]
\centering
\begin{tikzpicture}[x=1cm,y=1cm,>={Stealth[length=2mm]}]
\fill[black!12] (3.3,-1.6) rectangle (7.4,1.6);
\draw (3.3,-1.6) -- (7.4,-1.6);
\draw (3.3,1.6) -- (7.4,1.6);
\draw[->] (-0.9,0) -- (8.1,0) node[right] {\small $\re s$};
\draw[->] (0,-2.5) -- (0,2.6);
\draw[dashed] (2.5,-2.4) -- (2.5,2.4);
\draw (3.3,-2.4) -- (3.3,2.4);
\draw[dashed] (5,-2.4) -- (5,2.4);
\node[below left] at (0,0) {\small $0$};
\node[below left] at (2.6,-2.4) {\small $\re s=\tfrac12$};
\node[below right] at (3.2,-2.4) {\small $\re s=\beta$};
\node[below left] at (5,0) {\small $1$};
\draw[line width=1.4pt] (3.3,0) -- (7.4,0);
\fill (4.1,1.6) circle (1.6pt);
\node[above] at (4.1,1.6) {\small $\rho$};
\node at (6.2,1.05) {\footnotesize no zeros of};
\node at (6.2,0.6) {\footnotesize $L_*(s,\psi\chiK)$};
\node at (6.2,-0.95) {\footnotesize residue $\ge 0$};
\draw[->] (6.2,-0.7) -- (6.2,-0.08);
\end{tikzpicture}
\caption{The configuration in the proof of
Proposition~\ref{prop:criterion}, for a point $\rho$ with
$\re\rho>\beta$. The prime $\dK$ is chosen so that no twist
$L_*(s,\psi\chiK)$ vanishes in the shaded region, in which
$\re s\ge\beta$ and the imaginary part of $s$ is at most that of
$\rho$ in absolute value. In the interior of that region the residue
of $\Ffun_{\qz}$ at $s$ is $\nzer(s)/(\varphi(\qz)s(1-s))$, which is
nonnegative at every real $s>\beta$. Landau's lemma then gives
$\nzer(\rho)=0$.}
\label{fig:halfplane}
\end{figure}

\begin{proof}[Sketch of proof]
Let $\rho\ne 1$ with $\re\rho>\beta$. The zeros of the functions
$L(s,\psi)$ do not depend on $\dK$, but those of the twists
$L(s,\psi\chiK)$ do. The Lean source proves a weak zero-density
estimate for quadratic twists, by means of theta series and the
P\'olya--Vinogradov inequality (compare Jutila~\cite{Jut} and
Heath-Brown~\cite{HB}), and deduces from it and \mbox{Dirichlet's} theorem
a prime $\dK\equiv\dz\bmod\qz$ for which no twist $L(s,\psi\chiK)$
vanishes in the shaded region of Figure~\ref{fig:halfplane}. For
this prime, Lemma~\ref{lem:polar} shows that the residue of
$\Ffun_{\qz}$ at every real $s>\beta$ is
$\nzer(s)/(\varphi(\qz)s(1-s))$, which is nonnegative, since
$\nzer(s)=0$ for $s\ge 1$. Now consider
\[
\frac{A}{s-\beta}-\Ffun_{\qz}(s)=\int_0^\infty
\bigl(A\,\er^{(\beta-1)v}-\prem_{\qz}(\er^v)\bigr)\er^{(1-s)v}\dd v .
\]
The integrand is nonnegative for large $v$, so by Landau's
lemma~\cite[Lemma~15.1]{MV} the abscissa of convergence of the
integral is a singularity of the left side, and a pole of
$\Ffun_{\qz}$ there would have a negative residue. Hence the
integral converges for $\re s>\beta$, the function $\Ffun_{\qz}$ is
regular in that half-plane, and Lemma~\ref{lem:polar} gives
$\nzer(\rho)=\nzertw(\rho)$. Since $\nzertw(\rho)=0$ by the choice
of $\dK$, we conclude that $\nzer(\rho)=0$.
\end{proof}

\begin{proof}[Proof of Theorem~\ref{thm:main} from
Theorem~\ref{thm:onesided}]
Let $\chi$ be a Dirichlet character modulo $N$. We show first that
$L(s,\chi)\ne 0$ whenever $\re s>\tfrac12$ and $s\ne 1$. Let $\qz$
be a common multiple of $N$ and $18480$, and let $\psi$ be the
character modulo $\qz$ induced by $\chi$. Then
\[
L(s,\psi)=L(s,\chi)\prod_{p\,\mid\,\qz}\bigl(1-\chi(p)p^{-s}\bigr),
\]
and the finite product does not vanish for $\re s>0$, so it
suffices to treat $\psi$. Put $\dz\defeq\qz/2-1$. As $16$
divides $\qz$, we have $\gcd(\dz,\qz)=1$ and
$\dz\equiv 7\bmod 8$. For each prime
$\dK\equiv\dz\bmod\qz$, Theorem~\ref{thm:onesided} gives the
hypothesis of Proposition~\ref{prop:criterion} with
$\beta\defeq\tfrac12+\eps$, for fixed $\eps>0$. Hence
$L(s,\psi)\ne 0$ whenever
$\re s>\tfrac12+\eps$ and $s\ne 1$, with $\eps$ arbitrary.

To finish, let $\rho$ be a zero of $L(s,\chi)$ in the strip
$0<\re s<1$, and let $\chi^*$ be the primitive character that
induces $\chi$. Then $\rho$ is a zero of $L(s,\chi^*)$, and
$1-\rho$ is a zero of $L(s,\overline{\chi^*})$ by the functional
equation. By the first step, neither has real part greater
than~$\tfrac12$, and therefore $\re\rho=\tfrac12$.
\end{proof}

\section{Heights and twisted lattices}
\label{sec:lattices}

The comparison at the heart of the proof is an instance of a
familiar principle, namely, \slogan{a nonzero algebraic
number cannot be small at the infinite places and highly divisible
at the finite ones}. The OpenAI proof of the nonexistence of
Landau--Siegel zeros uses a similar idea; see~\cite{Ban}.
Determinants are bounded in this way in transcendence
theory~\cite{Lau} and in Arakelov geometry~\cite{Bost}, and the
argument of Stepanov and Bombieri~\cite{Bom} for curves over finite
fields has the same shape (\S\ref{sec:stepanov}). The Lean source
sets up a small formalism for this purpose, which we now describe.
The one unusual feature of this formalism is that the auxiliary
data may change from prime to prime.

\subsection{Heights}

Fix once and for all, for every prime $\lp$, an algebraic closure
$\Qlbar$ of the field~$\Q_\lp$ of $\lp$-adic numbers. Let $\val_\lp$
be the valuation of $\Qlbar$ normalized by $\val_\lp(\lp)=1$,
and let
\[
\Olbar\defeq\bigl\{x\in\Qlbar\bigm|\val_\lp(x)\ge 0\bigr\}
\]
be the ring of integers of $\Qlbar$. Note that $\val_\lp$ takes its
values in $\Q$ and not in $\Z$.

Let $\embset$ be the set of pairs $\emb=(\lp,\emb_\lp)$ consisting of
a prime $\lp$ and a field isomorphism
\be\label{eq:isom}
\emb_\lp:\C\xrightarrow{\quad\cong\quad}\Qlbar.
\ee
The prime $\lp$ is called the \defterm{prime of $\emb$}, and we write
$\emb\mid\lp$. Isomorphisms \eqref{eq:isom} exist, since $\C$ and
$\Qlbar$ are algebraically closed fields of characteristic zero with
the same cardinality~\cite{Ste}, but their existence relies on the
Axiom of Choice, and none of them is canonical. They serve one
purpose, which is to reach, for every number field at once, all of
the places above~$\lp$.

To make this precise, let $\nf\subset\C$ be a number field, and let
$\emb\mid\lp$. The restriction of $\emb_\lp$ to~$\nf$ is an embedding
of $\nf$ in $\Qlbar$, hence it determines a place of $\nf$ above
$\lp$. The completion of $\nf$ at that place is the subfield
$\nf_\emb$ of $\Qlbar$ generated by $\Q_\lp$ and $\emb_\lp(\nf)$.
Since the restriction of $\val_\lp$ to the finite extension $\nf_\emb$
of $\Q_\lp$ is the unique extension of the valuation of $\Q_\lp$, the
ring of integers $\cO_\emb$ of $\nf_\emb$ is
\be\label{eq:local-integers}
\cO_\emb=\nf_\emb\cap\Olbar .
\ee
Every place of $\nf$ above $\lp$ arises in this manner, since every
embedding of $\nf$ in $\Qlbar$ is the restriction of some $\emb_\lp$.
Similarly, every embedding of $\nf$ in $\C$ is the restriction of an
automorphism of $\C$, hence every archimedean place of $\nf$ is
determined by some $\sigma\in\AutC$. The situation is summarized by
the diagrams
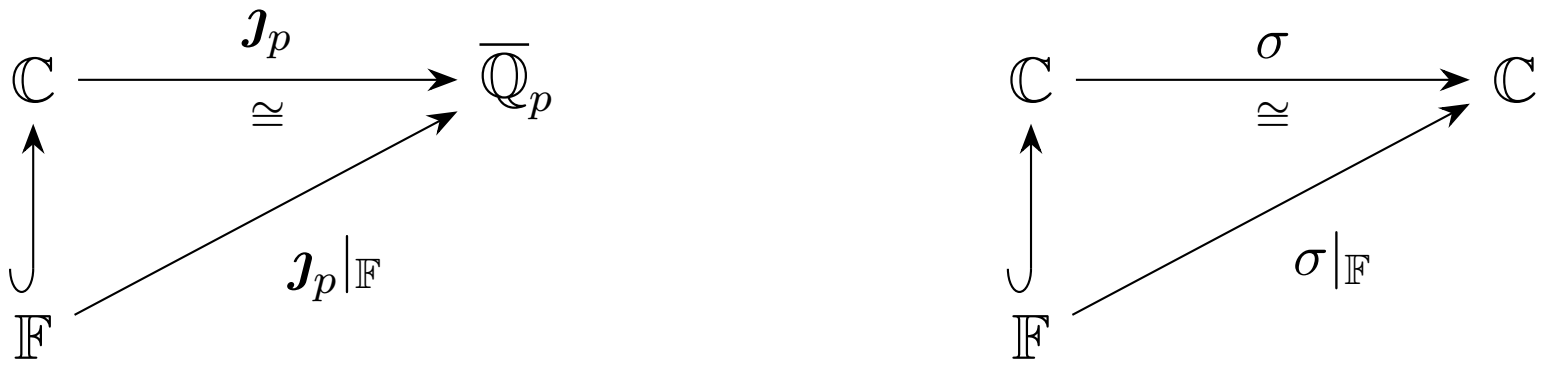
\begin{center}
\begin{tikzpicture}[x=1cm,y=1cm,>={Stealth[length=2mm]},
  incl/.style={{Hooks[right,length=1.6mm,width=3.2mm]}->}]
\node (C1) at (0,1.7) {$\C$};
\node (Q1) at (3.2,1.7) {$\Qlbar$};
\node (F1) at (0,0) {$\nf$};
\draw[incl] (F1) -- (C1);
\draw[->] (C1) -- node[above] {\small $\emb_\lp$}
  node[below] {\tiny $\cong$} (Q1);
\draw[->] (F1) -- node[below right] {\small $\emb_\lp|_{\nf}$} (Q1);
\node (C2) at (6.6,1.7) {$\C$};
\node (C3) at (9.8,1.7) {$\C$};
\node (F2) at (6.6,0) {$\nf$};
\draw[incl] (F2) -- (C2);
\draw[->] (C2) -- node[above] {\small $\sigma$}
  node[below] {\tiny $\cong$} (C3);
\draw[->] (F2) -- node[below right] {\small $\sigma|_{\nf}$} (C3);
\end{tikzpicture}
\end{center}
in which the vertical arrows are inclusions and each diagonal arrow
is the restriction to~$\nf$ of the isomorphism above it. Thus, for
an algebraic number $z$, a condition imposed at every $\emb\mid\lp$
is a condition at every place of $\Q(z)$ above $\lp$, and a
condition imposed at every automorphism of $\C$ is a condition at
every archimedean place of $\Q(z)$.

\Needspace{12\baselineskip}
\begin{definition}\label{def:height}
Let $\famy=(y_\emb)_{\emb\in\embset}$ be a family of complex numbers, and
let $c\in\R$. The family $\famy$ is said to have
\defterm{height at most $c$} if there exist a complex
number $\Hmult\ne 0$, a real number $\hinf$, and a real number
$\hfin_\lp\ge 0$ for each prime $\lp$, such that
\begin{alignat}{2}
\log|\sigma(\Hmult)|&\le \hinf&\qquad&(\sigma\in\AutC),
\label{eq:height-arch}\\
\val_\lp(\emb_\lp(\Hmult y_\emb))&\ge -\hfin_\lp&\qquad&(\emb\mid\lp),
\label{eq:height-nonarch}
\end{alignat}
and for every finite set $\primeset$ of primes, we have
\[
\hinf+\sum_{\lp\in\primeset}\hfin_\lp\log\lp\le c.
\]
\end{definition}

The multiplier $\Hmult$ does not depend on $\emb$, whereas $y_\emb$
might. Heights add under products, and \emph{they may be
negative}. A basic fact is that if the constant family
$(1)_{\emb\in\embset}$ has height at most $c$, then $c\ge 0$. This
is \leanname{HeightLe.nonneg_of_one}. To see why, let $\Hmult$,
$\hinf$, and $\hfin_\lp$ be as in Definition~\ref{def:height}. The
bound \eqref{eq:height-nonarch} at a single prime forces $\Hmult$
to be algebraic, since the images of a transcendental number under
the isomorphisms $\emb_\lp$ are unbounded. Let $D$ be the degree of
$\Hmult$, and let $N$ be the norm of $\Hmult$ from $\Q(\Hmult)$ to
$\Q$. Then $N$ is a nonzero rational number, and it is the product
of the $D$ conjugates of $\Hmult$, each of which is
$\sigma(\Hmult)$ for some $\sigma\in\AutC$. Hence
\eqref{eq:height-arch} gives $\log|N|\le D\hinf$. Moreover, if
$\emb\mid\lp$ and $\sigma\in\AutC$, then the pair
$(\lp,\emb_\lp\circ\sigma)$ again lies in $\embset$, so
\eqref{eq:height-nonarch} (with $y_\emb=1$) applies to
every conjugate of $\Hmult$.
Since $N$ is rational, this gives $\val_\lp(N)\ge -D\hfin_\lp$ for
every prime~$\lp$. Let $\primeset$ be the finite set of primes
$\lp$ for which $\val_\lp(N)\ne 0$. By the product formula,
$\log|N|=\sum_{\lp\in\primeset}\val_\lp(N)\log\lp$, and we obtain
\[
0=\log|N|-\sum_{\lp\in\primeset}\val_\lp(N)\log\lp
\le D\Bigl(\hinf+\sum_{\lp\in\primeset}\hfin_\lp\log\lp\Bigr)
\le Dc,
\]
and therefore $c\ge 0$.

\subsection{Twisted lattices}

A complex number $z$ is said to be \defterm{integral at $\emb$} if
$\emb_\lp(z)\in\Olbar$, that is, if
$\val_\lp(\emb_\lp(z))\ge 0$. We write
\[
\Cint{\emb}\defeq\emb_\lp^{-1}\bigl(\Olbar\bigr)
\]
for the ring of complex numbers that are integral at~$\emb$. Here and
below, the mark $\intmark$ with a subscript $\emb$ denotes a set of
elements that are integral at~$\emb$. By
\eqref{eq:local-integers}, if $z$ lies in a number field
$\nf\subset\C$, then $z$ is integral at~$\emb$ if and only if
$\emb_\lp(z)$ lies in the ring of integers~$\cO_\emb$ of~$\nf_\emb$.
More generally, a matrix over $\C$ is said to be
\defterm{integral at $\emb$} if all of its entries have this property.

Let $\Vsp$ be a finite-dimensional complex vector space. A
\defterm{twisted lattice} on $\Vsp$ consists of the following data:
\begin{itemize}
\item[$(i)$] a set $\twset$, whose elements are called \defterm{twists},
together with a distinguished element $\twone\in\twset$ called the
\defterm{trivial twist};
\item[$(ii)$] for every $\tw\in\twset$, an inner product space $\Wsp_\tw$
and a linear map $\lift_\tw:\Vsp\to \Wsp_\tw$;
\item[$(iii)$] for every $\tw\in\twset$ and $\emb\in\embset$, a
$\Cint{\emb}$-submodule $\Wint{\tw}{\emb}$ of $\Wsp_\tw$, whose
elements are said to be \defterm{integral at $\emb$};
\item[$(iv)$] for every prime $\lp$, a subset $\twsetell\subset\twset$,
whose elements are the twists \defterm{allowed at $\lp$};
\item[$(v)$] a linear map $w\mapsto(w_1,\ldots,w_\Ncoord)$ from
$\Wsp_\twone$ to $\C^\Ncoord$, whose entries are called
\defterm{coordinates}, together with a positive definite matrix
$(g_{ij})$ over $\Q$ such that
\be\label{eq:innerproduct}
\langle w,w'\rangle=\sum_{i,j}\overline{w_i}\,g_{ij}\,w'_j
\qquad(w,w'\in\Wsp_\twone).
\ee
\end{itemize}
These data are subject to one condition. For $\emb=(\lp,\emb_\lp)$,
let the \defterm{conjugate pair} $\overline\emb$ be the pair
consisting of~$\lp$ together with the isomorphism
$z\mapsto\emb_\lp(\overline z)$. If $\tw\in\twsetell$ and
$\emb\mid\lp$, then the condition is
\[
\langle w,w'\rangle\in\Cint{\emb}
\qquad\bigl(w\in\Wint{\tw}{\overline\emb},~w'\in\Wint{\tw}{\emb}\bigr).
\]

For $\emb\mid\lp$, we put
\[
\Vint{\emb}\defeq\bigcap_{\tw\in\twsetell}
\lift_\tw^{-1}\bigl(\Wint{\tw}{\emb}\bigr).
\]
A vector $v\in \Vsp$ is said to be \defterm{integral at $\emb$} if
it lies in $\Vint{\emb}$, that is, if $\lift_\tw(v)$ is integral at
$\emb$ for every twist $\tw\in\twsetell$. \slogan{Thus integrality at
$\emb$ is tested with all of the twists allowed at the prime of
$\emb$. Sizes, by contrast, are always measured with the trivial
twist, that is, by means of the map $\lift_\twone$.}

\bigskip

For vectors $w_1,\ldots,w_n$ in an inner product space, the
\defterm{Gram determinant} is the determinant of the matrix
$(\langle w_i,w_j\rangle)_{i,j}$; it is a nonnegative real number,
the squared volume of the parallelepiped spanned by the $w_i$, and
it vanishes if and only if the $w_i$ are linearly dependent. We
equip $\C^\Ncoord$ with the inner product whose matrix is $(g_{ij})$
as in \eqref{eq:innerproduct}. For
$w\in \Wsp_\twone$ and $\sigma\in\AutC$, the
\defterm{conjugate} of $w$ by $\sigma$ is the vector
$\sigma w\defeq(\sigma(w_1),\ldots,\sigma(w_\Ncoord))$ of $\C^\Ncoord$.

Let $\famy=(y_1,\ldots,y_n)$ be a family of vectors in $\Vsp$.
\begin{itemize}
\item[$(i)$] The family $\famy$ has \defterm{covolume at most $c$} if, for
every $\sigma\in\AutC$, the Gram determinant of the
conjugates $\sigma\lift_\twone(y_1),\ldots,\sigma\lift_\twone(y_n)$
is at most $\er^{c}$.
\item[$(ii)$] The family $\famy$ has \defterm{index at most $\delta$} if
there are real numbers $\delta_\lp\ge 0$ with
$\sum_\lp\delta_\lp\log\lp\le\delta$ such that, for every
$\emb\mid\lp$, some matrix $u$ that is integral at $\emb$ and
satisfies $\val_\lp(\emb_\lp(\det u))\le\delta_\lp$ takes $\famy$ to a
family of vectors integral at $\emb$.
\end{itemize}
From this point on, $\Vsp$ carries an inner product, and we put
\[
\Zdet(\tw)\defeq\det(\lift_\tw^*\lift_\tw).
\]
This is the Gram determinant of the images under $\lift_\tw$ of an
orthonormal basis
of $\Vsp$.

\bigskip

The proposition below is a lower bound for covolumes, and its
content is clearest in a special case. Suppose that $\famy$ is a
basis of $\Vsp$ of covolume at most~$c$ whose members
are integral at every $\emb$, and let $A$ be its matrix in an
orthonormal basis of $\Vsp$. For every twist~$\tw$,
the Gram determinant of $\lift_\tw(\famy)$ is
$\Zdet(\tw)\,|\det A|^2$, in which the second factor belongs to the
family and the first to the map. Every twist allowed at the prime of
$\emb$ is a witness to integrality, since for such a twist the
number $\Zdet(\tw)\,|\det A|^2$ is integral at $\emb$. Sizes,
however, are measured with the trivial twist, and
\[
\Zdet(\twone)\,|\det A|^2
=\frac{\Zdet(\twone)}{\Zdet(\tw)}\cdot\Zdet(\tw)\,|\det A|^2 .
\]
If the trivial twist is allowed at every prime and one takes
$\tw=\twone$ for every $\emb$, then the ratio is one, and the
product formula gives only $c\ge 0$, as in the model of
\S\ref{sec:model}. Suppose instead that
$\log|\sigma(\Zdet(\twone))|\ge\mu$ for every
$\sigma\in\AutC$, and that each $\emb\mid\lp$ has an allowed twist
$\tw_\emb$ with
\[
\val_\lp\bigl(\emb_\lp(\Zdet(\tw_\emb))\bigr)\le\hfin_\lp ,
\]
where the numbers $\hfin_\lp\ge 0$ have a finite sum
$\sum_\lp\hfin_\lp\log\lp$. Taking $\Hmult=\Zdet(\twone)^{-1}$ in
Definition~\ref{def:height}, one sees that the ratios
$\Zdet(\twone)/\Zdet(\tw_\emb)$ form a family of height at most
$b_3=\sum_\lp\hfin_\lp\log\lp-\mu$, and the bound becomes
\[
c\ge\mu-\sum_\lp\hfin_\lp\log\lp .
\]
Figure~\ref{fig:ledger} displays this bound as a ledger.
The inequality is useful when $b_3$ is \emph{negative}, that is, when
the untwisted determinant is larger than the twisted ones are
divisible. \slogan{The covolume is at least the
size of the untwisted determinant minus the divisibility of the
twisted ones.} The ratios vary with $\emb$ and are not the images of
a single number, which is the reason that
Definition~\ref{def:height} admits families. The general statement
of Proposition~\ref{prop:twist} carries two corrections. A family that
is integral only up to index
$\delta$ is charged~$2\delta$, since a Gram determinant is
quadratic, and a family that is not a basis is completed by
auxiliary vectors $z_j$ at a cost of $b_1+b_2$ each.

\medskip

\par\medskip\noindent
\begin{minipage}{\textwidth}
\centering
\makeatletter\def\@captype{figure}\makeatother
\begin{tikzpicture}[x=1cm,y=1cm,>={Stealth[length=2mm]},
  seg/.style={font=\scriptsize,text=white},
  tag/.style={font=\scriptsize},
  badge/.style={circle,inner sep=0pt,minimum size=4.4mm,
    font=\scriptsize\bfseries,text=white}]
\colorlet{ledA}{defcolor}
\colorlet{ledB}{Teal}
\colorlet{ledC}{leancolor}
\colorlet{ledD}{defcolor!45!slogancolor}
\draw[|<->|] (0,2.68) -- node[fill=white,inner sep=3pt,
  font=\footnotesize] {$\mu$, the size of the untwisted determinant
  $\Zdet(\twone)$ at every conjugate} (15,2.68);
\fill[black!20,rounded corners=5pt] (0.08,1.32) rectangle (15.08,2.22);
\begin{scope}
\clip[rounded corners=5pt] (0,1.4) rectangle (15,2.3);
\shade[left color=slogancolor!75!black,right color=slogancolor!70]
  (0,1.4) rectangle (6.4,2.3);
\shade[top color=ledA!60,bottom color=ledA] (6.4,1.4) rectangle (8.5,2.3);
\shade[top color=ledB!60,bottom color=ledB] (8.5,1.4) rectangle (10.3,2.3);
\shade[top color=ledC!60,bottom color=ledC] (10.3,1.4) rectangle (11.9,2.3);
\shade[top color=ledD!60,bottom color=ledD] (11.9,1.4) rectangle (13.4,2.3);
\shade[left color=black!50,right color=black!6]
  (13.4,1.4) rectangle (15,2.3);
\foreach \x in {6.4,8.5,10.3,11.9,13.4}
  \draw[white,line width=0.9pt] (\x,1.4) -- (\x,2.3);
\end{scope}
\node[badge,fill=white,text=slogancolor!75!black,minimum size=5mm,
  font=\footnotesize] at (0.55,1.85) {$\boldsymbol\infty$};
\node[text=white] at (3.55,1.85)
  {$c\,\ge\,\mu-\sum_{\lp}\hfin_\lp\log\lp$};
\node[seg] at (7.45,1.85) {$\hfin_2\log 2$};
\node[seg] at (9.4,1.85) {$\hfin_3\log 3$};
\node[seg] at (11.1,1.85) {$\hfin_5\log 5$};
\node[seg] at (12.65,1.85) {$\hfin_7\log 7$};
\node[seg] at (14.2,1.85) {$\cdots$};
\foreach \x/\p/\c in {7.45/2/ledA,9.4/3/ledB,11.1/5/ledC,12.65/7/ledD}{
  \node[badge,fill=\c] at (\x-0.32,0.98) {\p};
  \node[tag,text=\c,anchor=west] at (\x-0.1,0.98)
    {\colorlet{twcolor}{\c}$\tw_\emb$};}
\node[tag,text=black!55] at (14.2,0.98) {$\cdots$};
\draw[|<->|] (6.4,0.45) -- node[fill=white,inner sep=3pt,
  font=\footnotesize] {divisibility, with a twist $\tw_\emb$ for each
  $\emb\mid\lp$} (15,0.45);
\node[font=\footnotesize,align=left,anchor=west,text width=6.3cm]
  at (0,0.72) {With $\tw_\emb=\twone$ for every $\emb$, the blocks
  cover the whole bar, by the product formula.};
\end{tikzpicture}
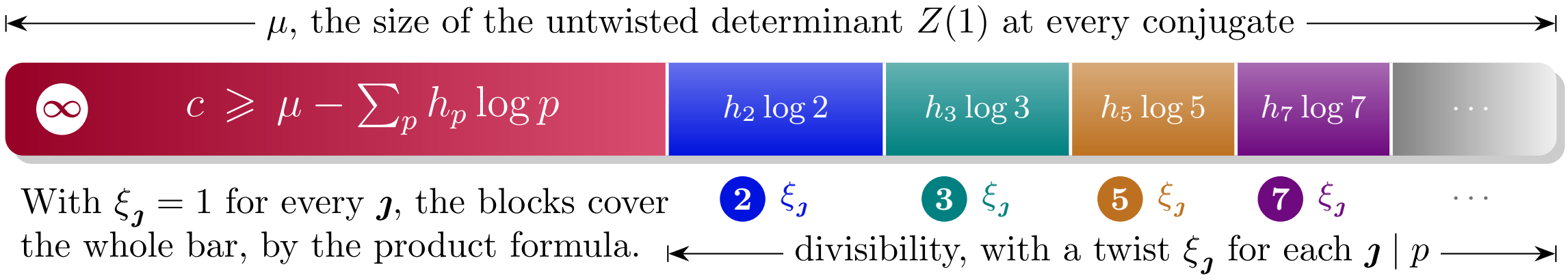
\caption{The bound $c\ge\mu-\sum_\lp\hfin_\lp\log\lp$ as a ledger
(schematic). The infinite places pay in the size of the untwisted
determinant, each prime withdraws the divisibility of a determinant
twisted for that prime, and the covolume is at least what remains.}
\label{fig:ledger}
\end{minipage}

\medskip

\begin{proposition}[A twist for each prime]\label{prop:twist}
Let $y_1,\ldots,y_n,z_1,\ldots,z_{\tilde n}$ be a basis of $\Vsp$, and
suppose that $\lift_\twone$ is injective. For each
$\emb\in\embset$, let $\tw_\emb$ be a twist allowed at the prime of
$\emb$ with $\Zdet(\tw_\emb)\ne 0$, and let $\scal_\emb$ be a
nonzero complex number. Suppose that:
\begin{itemize}
\item[$(i)$] the family $\famy$ has covolume at most $c$ and index at
most $\delta$;
\item[$(ii)$] each vector $\scal_\emb\lift_{\tw_\emb}(z_j)$ is
integral at $\emb$ and at the conjugate pair $\overline\emb$;
\item[$(iii)$] the squared norm of every conjugate of each vector
$\lift_\twone(z_j)$ is at most $\er^{b_1}$;
\item[$(iv)$] the families $(|\scal_\emb|^{-2})_{\emb\in\embset}$
and $(\Zdet(\twone)/\Zdet(\tw_\emb))_{\emb\in\embset}$ have
heights at most $b_2$ and $b_3$, respectively.
\end{itemize}
Then
\[
c+2\delta+\tilde n(b_1+b_2)+b_3\ge 0 .
\]
\end{proposition}

This is \leanname{TwistedLattice.covolume_add_index_nonneg}.

\begin{proof}
Write $\famx=(y_1,\ldots,y_n,z_1,\ldots,z_{\tilde n})$ and
$\famz=(z_1,\ldots,z_{\tilde n})$, and let $G(\tw)$ be the Gram
determinant of the images of $\famx$ under $\lift_\tw$. If
$A$ is the matrix of $\famx$ in an orthonormal basis of $\Vsp$, then
\be\label{eq:gram-ratio}
G(\tw)=\Zdet(\tw)\,|\det A|^2 ,
\qquad\text{hence}\qquad
\frac{\Zdet(\tw_\emb)}{\Zdet(\twone)}
=\frac{G(\tw_\emb)}{G(\twone)}
\ee
for every $\emb$. Here $G(\twone)\ne 0$, since $\lift_\twone$ is
injective.

The rest of the argument is the model of \S\ref{sec:model}, applied
to the number $G(\twone)$. In the model, Hadamard's inequality bounds
a Gram determinant from above, and membership in a lattice bounds it
from below. Here Hadamard's inequality bounds $G(\twone)$ at the
infinite places, integrality bounds the twisted determinants
$G(\tw_\emb)$ at the finite places, and the two are compared through
\eqref{eq:gram-ratio}. The fact that a nonzero integer has absolute
value at least one is replaced by the fact proved after
Definition~\ref{def:height}.

\medskip\noindent\textbf{The infinite places.} By Hadamard's inequality
and hypothesis~$(iii)$, the Gram determinant of every conjugate of
$\lift_\twone(\famz)$ is at most $\er^{\tilde n b_1}$, that is,
the family $\famz$ has covolume at most $\tilde n b_1$.
By Fischer's inequality, the Gram determinant of a union of two
families is at most the product of their Gram determinants, so
$\famx$ has covolume at most $c+\tilde n b_1$.

Let $\sigma\in\AutC$.
An automorphism of $\C$ need not commute with
complex conjugation, so we let $\sigma^\natural$ be the automorphism
$a\mapsto\overline{\sigma(\overline a)}$, for which we also have
$\sigma(\overline a)=\overline{\sigma^\natural(a)}$. Since the numbers
$g_{ij}$ are rational, \eqref{eq:innerproduct} gives
\[
\sigma\bigl(\langle w,w'\rangle\bigr)
=\langle\sigma^\natural w,\sigma w'\rangle
\qquad(w,w'\in\Wsp_\twone).
\]
Thus $\sigma(G(\twone))$ is the determinant of the pairings of the
family $\sigma^\natural \lift_\twone(\famx)$ with the family
$\sigma\lift_\twone(\famx)$. By the Cauchy--Schwarz inequality in the
exterior power, its absolute value is at most the geometric mean
of the Gram determinants of these two families. Hence
\be\label{eq:gram-arch}
\log|\sigma(G(\twone))|\le c+\tilde n b_1
\qquad(\sigma\in\AutC).
\ee

\medskip\noindent\textbf{The finite places.} The vectors of a
lattice have integral inner products, so their Gram determinant is
integral, and a family that is brought into the lattice by a matrix
of determinant $D$ has a Gram determinant with denominator at most
$|D|^2$. The present step is this observation, with three changes.
Integrality is tested at one pair $\emb$ at a time and after the lift
$\lift_{\tw_\emb}$, so the determinant in question is $G(\tw_\emb)$.
The inner product conjugates its first argument, so the vectors in
that argument must be integral at $\overline\emb$, and they are
brought into the lattice by a second matrix. Finally, the vectors
$z_j$ become integral only after multiplication by $\scal_\emb$.

Let $\emb\mid\lp$, and put
$\tw=\tw_\emb$ and $\scal=\scal_\emb$. Since $\overline\emb$ also
lies above $\lp$, hypothesis~$(i)$ supplies real numbers
$\delta_\lp\ge 0$ with $\sum_\lp\delta_\lp\log\lp\le\delta$, a
matrix $u$ integral at~$\emb$, and a matrix $u'$ integral at
$\overline\emb$, such that
\[
\val_\lp\bigl(\emb_\lp(\det u)\bigr)\le\delta_\lp ,
\qquad
\val_\lp\bigl(\emb_\lp(\overline{\det u'})\bigr)\le\delta_\lp ,
\]
and such that $u$ takes $\famy$ into $\Vint{\emb}$ and $u'$ takes $\famy$
into $\Vint{\overline\emb}$. As $\tw$ is allowed at $\lp$, the
map $\lift_\tw$ carries $\Vint{\emb}$ into $\Wint{\tw}{\emb}$ and
$\Vint{\overline\emb}$ into $\Wint{\tw}{\overline\emb}$. Let $U$
and $U'$ be the block diagonal matrices with blocks $u$,
$\scal I_{\tilde n}$ and $u'$, $\scal I_{\tilde n}$, respectively. By
hypothesis~$(ii)$, the matrix $U$ takes $\lift_\tw(\famx)$ to a
family in $\Wint{\tw}{\emb}$, and $U'$ takes it to a family in
$\Wint{\tw}{\overline\emb}$. By the condition imposed on a twisted
lattice, the pairings $\langle w,w'\rangle$ with $w$ in the second
family and $w'$ in the first are integral at $\emb$, and therefore
so is their determinant, which is
\[
\overline{\det U'}\,G(\tw)\det U
=\overline{\det u'}\,\det u\,|\scal|^{2\tilde n}G(\tw) .
\]
Consequently
\be\label{eq:gram-nonarch}
\val_\lp\bigl(\emb_\lp\bigl(|\scal_\emb|^{2\tilde n}G(\tw_\emb)\bigr)\bigr)
\ge -2\delta_\lp
\qquad(\emb\mid\lp).
\ee

\medskip\noindent\textbf{Conclusion.} By \eqref{eq:gram-arch}, the
constant family
$(G(\twone)^{-1})_{\emb\in\embset}$ has height at most
$c+\tilde n b_1$, as one sees by taking $\Hmult=G(\twone)$,
$\hinf=c+\tilde n b_1$, and $\hfin_\lp=0$ in
Definition~\ref{def:height}. By \eqref{eq:gram-nonarch}, the
family $(|\scal_\emb|^{2\tilde n}G(\tw_\emb))_{\emb\in\embset}$ has
height at most $2\delta$, using Definition~\ref{def:height} again
with $\Hmult=1$, $\hinf=0$, and
$\hfin_\lp=2\delta_\lp$. By hypothesis~$(iv)$, the family
$(|\scal_\emb|^{-2\tilde n})_{\emb\in\embset}$ has height at most
$\tilde n b_2$, and the family
$(\Zdet(\twone)/\Zdet(\tw_\emb))_{\emb\in\embset}$ has height
at most $b_3$. By \eqref{eq:gram-ratio}, the product of these four
families is the constant family $1$, since
\[
G(\twone)^{-1}\cdot|\scal_\emb|^{2\tilde n}G(\tw_\emb)\cdot
|\scal_\emb|^{-2\tilde n}\cdot\frac{\Zdet(\twone)}{\Zdet(\tw_\emb)}
=\frac{G(\tw_\emb)}{G(\twone)}\cdot
\frac{\Zdet(\twone)}{\Zdet(\tw_\emb)}=1 .
\]
Heights add under products, since the multipliers multiply and the
bounds at each place add. Hence the constant family
$(1)_{\emb\in\embset}$ has height at most
$c+2\delta+\tilde n(b_1+b_2)+b_3$, and this number is nonnegative by
the fact proved after Definition~\ref{def:height}.
\end{proof}

In \S\ref{sec:C} the proposition is applied to the lattice of target
forms, with a twist $\tw_\emb$ chosen for each pair $\emb$. By
\eqref{eq:b3}, the number $-b_3$ is then the main term of the lower
bound in \ThmC, up to an error, and this main term is what remains
of the bar in Figure~\ref{fig:ledger}.

\section{The data}
\label{sec:data}

We now describe the objects to which Proposition~\ref{prop:twist} is
applied. Everything is built from the parameters $\qz$ and $\dK$
together with a large integer $x$, the point at which $\prem_{\qz}$ is to
be bounded. The scales that occur are collected in
Table~\ref{tab:scales}.

\begin{table}[ht]
\centering
\renewcommand{\arraystretch}{1.04}
\small
\begin{tabular}{lll}
\toprule
Symbol & Role & Size\\
\midrule
$x$ & length of the prime sum & tends to infinity\\
$\LL\defeq\log \bsc$ & unit of the errors & $x^{\eps}\le\LL\le x^{\eps}+1$\\
$\bsc$ & weight at the $b$-places & $\er^{\LL}$\\
$\xone$ & second cut-off & $\lfloor\exp(x^{\eps/6})\rfloor$\\
$\mlift$ & number of lifts, a power of $2$ & $\sqrt x\le \mlift\le 2\sqrt x$\\
$\rkr$, $\rkk$, $\rkt$ & ranks & $x^5\le \rkr\le 3x^5$,\ $\rkk=\rkr+1-\mlift$,\ $\rkt=5\rkr$\\
$\Tpl$ & number of $a$-places & about $x^{11}$\\
$\asc$ & order of the derivative at the $a$-places & $x\bsc$\\
$\Msc$ & product of the level primes $p_0$, $p_1$ & $\bsc^{20}\le \Msc\le \bsc^{22}$\\
$\Nlev$ & level, a prime & $\mlift\LL\le\log \Nlev\le 30\,\mlift\LL$\\
\bottomrule
\end{tabular}
\medskip\caption{The scales. They satisfy $\LL^{100}\le x$,
$x^{10^6}\le \xone$, and $\xone^{10^6}\le \bsc$.}
\label{tab:scales}
\end{table}

\subsection{The field and its places}

Let $\fldE\defeq\fldK(\rootu)$, where $\rootu$ is a primitive root
of unity of order $\qo\defeq\qz\Tpl$, and $\Tpl$ is the integer in
Table~\ref{tab:scales}. This integer is a power of $3$ times a
power of $2$, so that $\qo$ and $\qz$ have the same prime divisors.
In particular $\varphi(\qo)=\Tpl\varphi(\qz)$, and every prime that
divides $\qo$ splits in $\fldK$. The cyclotomic polynomial of
order~$\qo$ is irreducible over $\fldK$, so that
$\Gal(\fldE/\fldK)\cong(\Z/\qo\Z)^\times$, and $\fldE$ is a CM
field that is abelian over~$\Q$. A fixed CM type identifies the set
$\PhiE$ of infinite places of $\fldE$ with the group
$(\Z/\qo\Z)^\times$, and we put
$\npl\defeq|\PhiE|=\Tpl\varphi(\qz)$.

Two subsets of $\PhiE$ are distinguished. The set $\PhiA$ of
\defterm{$a$-places} consists of the $\Tpl$ places that are
congruent to $1$ modulo $\qz$. The set $\PhiB$ of
\defterm{$b$-places} is a certain subset of the places
congruent to $-1$ modulo $\qz$ for which
\be\label{eq:ab}
|\PhiA|\le|\PhiB|\log \bsc .
\ee
Each place $\tau$ carries a \defterm{weight} given by
\[
\wt(\tau)\defeq
\begin{cases}
\bsc&\quad\text{if $\tau\in\PhiB$},\\
\asc/\xone&\quad\text{otherwise},
\end{cases}
\]
where $\asc\defeq x\bsc$, and $\bsc$ and $\xone$ are the scales in
Table~\ref{tab:scales}.

The set $\PhiB$ is required to be sparse in the following sense.
Recall that the places are elements of $(\Z/\qo\Z)^\times$. Let
$p\le\rkk\rkt$ be a prime, let $\tilde\qo$ be the largest divisor of
$\qo$ that is prime to $p$, and let $0<i<j$ be exponents below a
fixed bound. Then $\PhiB$ contains no places $\sigma$, $\tau$,
$\rho$, distinct or not, such that
\[
\tau\equiv\pm p^i\sigma\bmod\tilde\qo\mand
\rho\equiv\pm p^j\sigma\bmod\tilde\qo,
\]
where the two signs are independent. Thus no $b$-place has two
multiples by powers of one prime, with different exponents, among
the $b$-places. This is \leanname{Parameters.IsSparse}.
A sparse set can still be large enough for \eqref{eq:ab} to hold.
According to the source, one is obtained by adapting the
construction of Behrend~\cite{Beh}, which yields large sets
of integers with
no three terms in an arithmetic progression.

\subsection{Spaces, forms, and lifts}

All spaces are hermitian spaces over $\fldE$.
\begin{itemize}
\item[$(i)$] For $0\le j\le \mlift$ there is a definite space
$\Xsp_j$ of rank $\rkk+j(\rkt+1)$. The \defterm{source forms} are
algebraic modular forms, in the sense of Gross~\cite{Gross}, on the
unitary group of~$\Xsp_0$; they have weight $(\asc,0,\ldots,0)$ at
the $a$-places and weight $(0,\ldots,0)$ elsewhere.

We fix an integer $\pi$ of $\fldE$ with $\pi\overline\pi=\Nlev$.
At each prime of $\fldE$ dividing $\pi$, a cyclic group of
$\Nlev-1$ scalings acts on the source forms, and a source form is
\defterm{ramified} if its mean under each of these groups is zero.
This is \leanname{Data.ramifiedSourceForms}.
\item[$(ii)$] For $0\le j\le \mlift$ there is a space $\Ysp_j$ of
rank $\rkr+j\rkt$. For $j<\mlift$ the space $\Ysp_j$ is the sum
of~$\Xsp_j$ and a space of rank $\mlift-1-j$, which consists of
hyperbolic planes and, when $j$ is even, a line of norm $-\Nlev$.
In particular $\Ysp_{\mlift-1}=\Xsp_{\mlift-1}$, whereas
$\Ysp_\mlift$ is definite and lies in $\Xsp_\mlift$. This is
\leanname{Data.gradingY}.

The \defterm{target forms} are the automorphic forms on the unitary
group of $\Ysp_0$, of a prescribed discrete series type, that have
principal level at a set of chosen places and are \emph{good} in the
following sense. The chosen places are half of the primes
of~$\fldE$ above $p_0$ and $p_1$. At a chosen place~$w$ with residue
field $\F_w$, Green's characters of $\mathrm{GL}_\rkr(\F_w)$ are
named by \defterm{labels}, the monic squarefree polynomials of
degree $\rkr$ over $\F_w$ with nonzero constant term, and a family
of labels, one at each chosen place, has an idempotent that acts
on the forms of principal level.
We consider the families in which no label
has a root in its residue field whose order divides~$q_2$
(a fixed power of $\qz\dK$) and in which above each of
$p_0$ and $p_1$ at least one label is irreducible with a root that
generates the multiplicative group of the extension of degree
$\rkr$ of its residue field. A form is \defterm{good} if it lies
in the image of the sum of the idempotents of these families.
This is \leanname{Data.goodForms}. We call the space of target
forms the \defterm{target}, and we write $\dT$ for its dimension.
\end{itemize}

A \defterm{twist} is an automorphic character $\tw$ of the unitary
group of rank one, of weight~$0$, that is tamely ramified at every
place of a finite set, its \defterm{modulus}, and
unramified elsewhere. The modulus is disjoint from its
complex conjugate, its places are prime to $\Msc\Nlev$, and for the
trivial twist it is empty. A twist is thus an anticyclotomic
character of finite order.
A twist is \defterm{$\mlift$-fold} if each of its first~$\mlift$
powers is ramified at every place of its modulus, and it is
\defterm{allowed at $\lp$} if the norm of its modulus is prime
to $\lp$.

\begin{figure}[ht]
\centering
\begin{tikzpicture}[x=1cm,y=1cm,>={Stealth[length=2mm]}]
\node (X0) at (0,1.7) {$\Xsp_0$};
\node (X1) at (2.8,1.7) {$\Xsp_1$};
\node (Xd) at (5.6,1.7) {$\cdots$};
\node (Xm) at (8.4,1.7) {$\Xsp_\mlift$};
\node (Y0) at (0,0) {$\Ysp_0$};
\node (Y1) at (2.8,0) {$\Ysp_1$};
\node (Yd) at (5.6,0) {$\cdots$};
\node (Ym) at (8.4,0) {$\Ysp_\mlift$};
\draw[->] (X0) -- (X1);
\draw[->] (X1) -- (Xd);
\draw[->] (Xd) -- (Xm);
\draw[->] (Y0) -- (Y1);
\draw[->] (Y1) -- (Yd);
\draw[->] (Yd) -- (Ym);
\draw[->] (X0) -- node[left] {\small $\Poinc$} (Y0);
\draw[->] (Xm) -- node[right] {\small restriction} (Ym);
\node[above] at (4.2,1.85) {\small $\mlift$ theta lifts};
\node[below] at (4.2,-0.15) {\small $\lift_\tw$};
\node[above] at (0,2.0) {\footnotesize rank $\rkk$};
\node[above] at (8.4,2.0) {\footnotesize rank $\rkk+\mlift(\rkt+1)$};
\node[below] at (0,-0.3) {\footnotesize rank $\rkr$};
\node[below] at (8.4,-0.3) {\footnotesize rank $\rkr+\mlift \rkt$};
\node[left] at (-0.5,1.7) {\small source forms};
\node[left] at (-0.5,0) {\small target forms};
\end{tikzpicture}
\caption{The two towers. An arrow denotes a map between spaces of
forms on the unitary groups of the hermitian spaces shown. The
upper path, a chain of $\mlift$ theta lifts between definite spaces
followed by restriction, is the composite lift. The lower path is
the chain $\lift_\tw$ of $\mlift$ theta lifts, applied after the
Poincar\'e series map $\Poinc$. By the seesaw identity
\eqref{eq:seesaw}, the two paths agree on ramified source
forms up to a nonzero constant.}
\label{fig:towers}
\end{figure}
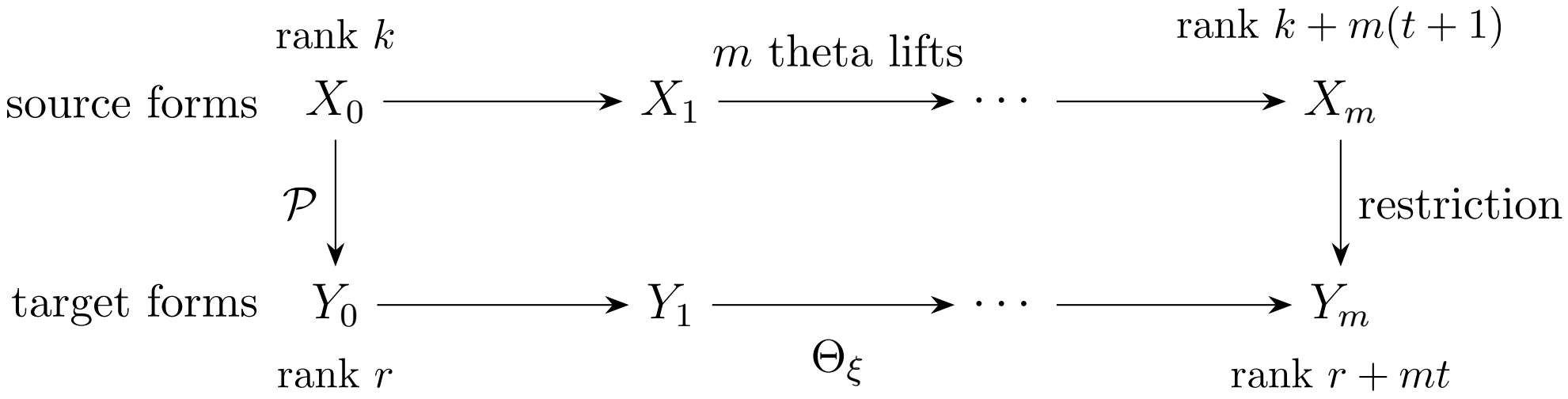

Three maps connect these objects, and Figure~\ref{fig:towers}
displays them.
\begin{itemize}
\item[$(i)$] A Poincar\'e series map carries source forms to forms
on $\Ysp_0$. Composed with the projection onto the good forms and
suitably normalized, it gives a linear map $\poinc$ from the space
of ramified source forms to the space of target forms. We put
$\Gbar\defeq\prod_w\mathrm{GL}_\rkr(\F_w),$
the product over the chosen places~$w$.
This finite group acts on the forms on $\Ysp_0$ of principal
level, and $\poinc$ comes with its translates $s\poinc$ by the
elements $s$ of~$\Gbar$.
\item[$(ii)$] For each $\mlift$-fold twist $\tw$, a chain
$\lift_\tw$ of $\mlift$ theta lifts
$\Ysp_0\to \Ysp_1\to\cdots\to \Ysp_\mlift$ carries target forms to
algebraic modular forms on $\Ysp_\mlift$.
\item[$(iii)$] Independently, a chain
\mbox{$\Xsp_0\to\cdots\to \Xsp_\mlift$} of $\mlift$ theta lifts
between \emph{definite} spaces, followed by restriction to
$\Ysp_\mlift$, carries source forms to forms on $\Ysp_\mlift$. A
\defterm{composite lift} is a combination of such chains, which
\S\ref{sec:outlineA} makes precise.
\end{itemize}

\slogan{For a pair of unitary groups the metaplectic cover
splits, and the source fixes a splitting character as part of its
data, so that every theta lift in this paper is a map between
spaces of forms on the unitary groups themselves.}

The target forms carry no evident integral structure of their own,
and for this reason a target form is declared to be integral if its
lifts are. Precisely, the target forms make up a twisted lattice in
the sense of Section~\ref{sec:lattices}. The space $\Vsp$
is the space of target forms on $\Ysp_0$, and the set~$\twset$
consists of the $\mlift$-fold twists, of which the trivial twist is
one. For a twist~$\tw$, the space $\Wsp_\tw$ is a space of algebraic
modular forms on $\Ysp_\mlift$ whose level and character depend on
$\tw$, and $\lift_\tw$ is the chain of $\mlift$ theta lifts. A form
in $\Wsp_\tw$ is determined by finitely many values, which lie in a
Weyl module with integral coordinates, and $\Wint{\tw}{\emb}$
consists of the forms whose values are integral at $\emb$. The
coordinates of a form in $\Wsp_\twone$ are those of its values, and
$(g_{ij})$ is the Gram matrix of the Weyl module. Thus $\Vint{\emb}$
is the set of target forms $v$ such that $\lift_\tw(v)$ is integral
at $\emb$ for every $\mlift$-fold twist $\tw$ allowed at the prime
of~$\emb$. This is \leanname{Data.targetLattice}.

\section{Where the primes enter}
\label{sec:theta}

This section explains where the function $\lambda_q$ of
\eqref{eq:lambda} comes from. The toy of \S\ref{sec:rankone} had
the right divisibility at the primes that are inert in $\fldK$,
but its derivatives were too large by a factor of two. The theta
functions of the proof have the same divisibility and the right
size. Their size is governed by a period, and it matches the
divisibility down to the constant term.

\subsection{The size of a derivative}\label{sec:onevar}

The size of a derivative of order $j$ is measured in the Lean
source by
\be\label{eq:sinf}
\sinf(j)\defeq\log j!+j\log(\Msc/\per),\qquad
\per\defeq\exp\Bigl(\euler-\re\frac{L'}{L}(1,\chiK)\Bigr)\cdot
\frac{2\pi}{\rdE},
\ee
where $\euler$ is Euler's constant and $\rdE$ is the root
discriminant of $\fldE$. This is \leanname{Data.jetSize}. The
constant $\per$ is a period, evaluated by the formula of Chowla and
Selberg~\cite{SC}. Its shape is explained by a comparison with the
constant $\cst_1$ of \eqref{eq:Rq}. Since $\cst_1=\Gfun_1(1)$
(see Section~\ref{sec:reduction}), we have
\[
\cst_1=\frac{L'}{L}(1,\chiK)-\euler-1,
\]
and Stirling's formula gives
\[
\sinf(j)=j\bigl(\log j+\cst_1\bigr)
+j\log\frac{\Msc\,\rdE}{2\pi}+O(\log j).
\]
On the other side, \eqref{eq:Rq} with $q=1$ and $x=j$, multiplied
by~$j$, reads
\[
\sum_{n\le j}\lambda_1(n)\Bigl(\frac jn-1\Bigr)
=j\bigl(\log j+\cst_1\bigr)+j\,\prem_1(j).
\]
The sum on the left has the shape of the divisibility of a
derivative of order $j$, as the next subsection shows. Size and
divisibility therefore agree in the main term and in the constant,
which is exactly where the toy of \S\ref{sec:rankone} fell short.
What survives of the comparison is a remainder of the shape
\eqref{eq:Rq}, and the product formula bounds that remainder from
one side.

\subsection{Partners and couplings}\label{sec:several}

The toy of \S\ref{sec:rankone} used one function of one variable.
The forms of the proof are built from theta functions of several
variables $z_{(\tau,i)}$, with one block of variables for each
infinite place $\tau$ of $\fldE$, and a theta lift differentiates
such a function to a prescribed extent at each place. In the source
the block at $\tau$ is a matrix, the extent is recorded by a Young
diagram, and the derivative is taken along a product of minors. For
orientation, the reader may think of an order of differentiation at
each place. The statements below are from the source; the
explanations of why they hold are ours, and they are heuristic.

\medskip\noindent\textbf{The partner of a place.} Let $p$ be a prime
that is inert in $\fldK$, and let $e\ge 1$ be odd. Recall that the
places are the elements of $(\Z/\qo\Z)^\times$. The
\defterm{partner} of a place $\tau$ at $p^e$ is the place
$-p^e\tau$. A place and its partner are tied together by a
congruence. For every integer $\alpha$ of $\fldE$, we have
\[
\tau(\alpha)^{p^e}\equiv\overline{(-p^e\tau)(\alpha)}\bmod p .
\]
In words, raising a number to the power $p^e$ at the place $\tau$
has the same effect modulo $p$ as taking its complex conjugate at
the partner. Indeed, both sides are $\rootu^{\,p^e\tau}$ when
$\alpha=\rootu$, and the Frobenius element of an inert prime,
raised to an odd power, acts on $\sqrt{-\dK}$ as complex
conjugation does. The prime $\dK$ is treated in the same way,
with every exponent~$e$ and with $\sqrt{-\dK}$ in the role of $p$,
and we leave it aside.

\medskip\noindent\textbf{The normal form.} Let $\thF$ be one of the
theta functions of the proof, suitably normalized, and read its
Taylor coefficients at the origin in an extension of $\Q_p$. The
source proves that, for a suitable element $\varpi$ of this
extension with $\val_p(\varpi)=1/(p^2-1)$, one has
\be\label{eq:normalform}
\thF(\varpi z)=W(z)\,\exp\biggl(\frac{\varpi^{p+1}}{p}
\sum_{e\ \mathrm{odd}}\,\sum_{\ell\ge 0}
\beta_{e,\ell}\,\coup_e^{\,p^\ell}\biggr),
\ee
where the series $W$ and the numbers $\beta_{e,\ell}$ are integral, and
\[
\coup_e\defeq\sum_{\tau,\,i}z_{(\tau,i)}^{\,p^e}\,z_{(-p^e\tau,\,i)}
\]
is the \defterm{coupling} of the places with their partners at
$p^e$. This is \leanname{Parameters.exists_hasNormalForm_jetSeries}.
The normal form separates a gain from a loss. The factor $W$
carries the gain, which is the full divisibility of the toy, and
the exponential carries the loss. Two computations make this
precise. For the first, suppose that the exponential were absent,
so that $\thF(\varpi z)=W(z)$. A coefficient of $\thF$ of degree
$B$ is then $\varpi^{-B}$ times a coefficient of $W$, which is
integral, and a derivative of order $B$ at the origin is such a
coefficient times a product of factorials. By Legendre's formula,
$\val_p(n!)$ equals $n/(p-1)$ up to a term of logarithmic size, and
up to such a term the valuation of the derivative is therefore at
least
\[
B\Bigl(\frac1{p-1}-\frac1{p^2-1}\Bigr)
=B\bigl(p^{-1}+p^{-3}+p^{-5}+\cdots\bigr).
\]
This is the divisibility of the toy. For the second computation,
which measures the loss, the coefficient of $u^n$ in $\exp(\nu u)$
is $\nu^n/n!$. By Legendre's formula again, its valuation is at
least $n(\val_p(\nu)-\tfrac1{p-1})$, so the series has integral
coefficients when $\val_p(\nu)\ge\tfrac1{p-1}$. The constant
$\nu=\varpi^{p+1}/p$ has valuation $\tfrac1{p-1}-1$, which is one
unit short, and then $\nu^n/n!$ has valuation at least $-n$. Each
occurrence of a coupling in a Taylor coefficient therefore costs at
most one power of~$p$.

\medskip\noindent\textbf{The cap.} Consider a place $\tau$ and its
partner $\tilde\tau=-p^e\tau$, with one variable at each, say~$z$ at
$\tau$ and $w$ at $\tilde\tau$, and take $j$ derivatives in $z$
and $\tilde\jmath$ derivatives in $w$. The coupling contributes
the monomial $z^{p^e}w$, and the monomial $z^jw^{\tilde\jmath}$
contains it at most $\min\{j/p^e,\tilde\jmath\}$ times. In this
sense a coupling ties $p^e$ derivatives at a place to a single
derivative at its partner. Of the amount $j/p^e$ that the exponent
$e$ contributes to the divisibility above, at most
$\min\{j/p^e,\tilde\jmath\}$ is lost, and since
$u-\min\{u,u'\}=(u-u')_+$, what survives is
\be\label{eq:cap}
\Bigl(\frac{j}{p^e}-\tilde\jmath\Bigr)_+ .
\ee
\emph{The loss from $p^e$ at a place is capped by the number of
derivatives at its partner.} If few derivatives are taken at the
partner, then almost all of the gain survives, and if many are
taken, then none does. The same count accounts for the failure of
one variable in \S\ref{sec:rankone}. A place that is its own partner
is coupled to itself through the monomial $z^{p+1}$, which $z^j$
contains $j/(p+1)$ times. The rate that survives is the rate quoted
there from~\cite{BK}, namely
\[
\frac{p}{p^2-1}-\frac1{p+1}=\frac1{p^2-1}=p^{-2}+p^{-4}+\cdots.
\]

To a family of diagrams and a prime $p$, the source attaches a
number, the \defterm{predicted divisibility}. For a series with
the normal form \eqref{eq:normalform}, every derivative along a
product of minors has valuation at least this number, up to an
error that is logarithmic in the order of the derivative. This is
\leanname{Parameters.norm_jet_minorProd_le_of_hasNormalForm}.
A place $\tau$ whose diagram has $j$ columns of height one adds to
this number the sum
\[
\sum_{e\ \mathrm{odd}}\Bigl(\frac{j}{p^e}-\tilde\jmath_e\Bigr)_+ ,
\]
where $\tilde\jmath_e$ is the number of columns at the partner
$-p^e\tau$.
Each term is a number of the form \eqref{eq:cap}.
According to the source, the proof does not count monomials. A
linear change of the directions of differentiation makes every
coupling divisible by $p$; the price is paid at the place or
at its partner, whichever is cheaper, and the minimum arises in
this way.

\subsection{The prime sum and its two cut-offs}\label{sec:cutoffs}

According to the source, the number of columns of height greater
than one at a place $\tau$, in the forms of the proof, is the weight
$\wt(\tau)$ of Section~\ref{sec:data}, up to a small error, and an
$a$-place has $\asc$ further columns of height one. The cap
at a partner is the number of all of its columns. When the partner
$-p^e\tau$ is not an $a$-place, the term that one expects from $p^e$
in a derivative of order~$j$ at the place~$\tau$ is therefore
$(j/p^e-\wt(-p^e\tau))_+$. When the partner is an $a$-place the cap
is larger. If $\tau$ is an $a$-place as well, then the pair
$(\tau,e)$ is a collision in the sense of \S\ref{sec:outlineA}. The
sum below is defined with the weight in every term. Sizes are
logarithms of squared norms, so an exponent of $p$ is weighted by
$2\log p$, as
in~\eqref{eq:toy}. Since $\Lambda(n)(1-\chiK(n))$ equals $2\log p$
at the odd powers of an inert prime $p$ and equals $\log\dK$ at the
powers of $\dK$, the sum over all primes is the
\defterm{prime sum}
\be\label{eq:sfin}
\sfin(j,\tau)\defeq\sum_{n\le \asc}\Lambda(n)\bigl(1-\chiK(n)\bigr)
\Bigl(\frac jn-\wt(-n\tau)\Bigr)_{+}.
\ee
Here $-n\tau$ is the product of $\tau$ with the class of $-n$
modulo $\qo$. Every prime that divides~$\qo$ splits in $\fldK$, so
an integer $n$ that is not prime to $\qo$ has coefficient zero, and
for such $n$ we read $-n\tau$ as $\tau$. The prime sum is a
definition. The divisibility that the source proves for the
composite lift falls short of it by the losses described in
\S\ref{sec:outlineA}.

\begin{figure}[ht]
\centering
\begin{tikzpicture}[x=1cm,y=1cm,>={Stealth[length=2mm]},
  tag/.style={font=\scriptsize},
  lab/.style={font=\footnotesize},
  badge/.style={circle,inner sep=0pt,minimum size=4.4mm,
    font=\scriptsize\bfseries,text=white},
  pl/.style={circle,inner sep=0pt,minimum size=1.5mm,fill=black!35},
  bpl/.style={circle,inner sep=0pt,minimum size=1.8mm,fill=capB!45},
  apl/.style={circle,inner sep=0pt,minimum size=1.9mm,
    draw=capT!70,fill=white,line width=0.7pt}]
\colorlet{capB}{slogancolor}
\colorlet{capO}{Teal}
\colorlet{capT}{defcolor}
\node[badge,fill=black!65] at (0.25,5.8) {1};
\node[lab,anchor=west] at (0.55,5.8) {the partner of a place};
\begin{scope}[shift={(2.9,2.75)}]
\draw[black!25,line width=0.5pt] (0,0) circle (1.85);
\foreach \t in {0,22,45,90,135,157,225,247,270,315,337}
  \node[pl] at (\t:1.85) {};
\foreach \t in {202,285} \node[apl] at (\t:1.85) {};
\foreach \t in {112,350} \node[bpl] at (\t:1.85) {};
\node[bpl,minimum size=2.3mm,fill=capB] (B) at (67:1.85) {};
\node[pl,minimum size=2.3mm,fill=capO] (O) at (300:1.85) {};
\node[circle,inner sep=0pt,minimum size=2.8mm,fill=capT] (T)
  at (180:1.85) {};
\draw[->,capB,line width=0.9pt] (T) -- (B);
\draw[->,capO,line width=0.9pt] (T) -- (O);
\node[tag,text=capB,anchor=north,rotate=33.5,inner sep=2.5pt]
  at (-0.42,0.94) {$n\equiv 1\bmod\qz$};
\node[tag,text=capO,anchor=south,rotate=-30,inner sep=2.5pt]
  at (-0.36,-0.86) {another $n$};
\node[lab,text=capT,anchor=east] at (-2.0,0.2) {$\tau$};
\node[tag,text=capT,anchor=east] at (-2.0,-0.2) {in $\PhiA$};
\node[lab,text=capB,anchor=west,inner sep=1pt] at (0.45,2.42)
  {$-n\tau\in\PhiB$};
\node[tag,text=capB,anchor=west,inner sep=1pt] at (0.45,2.02)
  {weight $\wt=\bsc$};
\node[lab,text=capO,anchor=west,inner sep=1pt] at (0.6,-2.07)
  {$-n\tau\notin\PhiB$};
\node[tag,text=capO,anchor=west,inner sep=1pt] at (0.6,-2.47)
  {weight $\wt=\asc/\xone$};
\node[apl] at (-2.75,-2.27) {};
\node[tag,anchor=west] at (-2.65,-2.27) {$\PhiA$};
\node[bpl] at (-1.75,-2.27) {};
\node[tag,anchor=west] at (-1.65,-2.27) {$\PhiB$};
\end{scope}
\node[badge,fill=black!65] at (6.65,5.8) {2};
\node[lab,anchor=west] at (6.95,5.8)
  {subtracting the cap $\wt(-n\tau)$ truncates the sum};
\begin{scope}[shift={(6.6,0.55)}]
\fill[capO!22] plot[domain=0.862:7.0,samples=90]
  (\x,{5.576/(\x+0.435)}) -- (0.862,0.75) -- cycle;
\fill[capB!38] plot[domain=0.862:2.5,samples=60]
  (\x,{5.576/(\x+0.435)}) -- (0.862,1.9) -- cycle;
\draw[capB,line width=0.9pt] (0,1.9) -- (2.5,1.9);
\draw[capB!70,line width=0.5pt,densely dashed] (2.5,1.9) -- (7.5,1.9);
\draw[capO,line width=0.9pt] (0,0.75) -- (7.0,0.75);
\draw[capO!70,line width=0.5pt,densely dashed] (7.0,0.75)
  -- (7.5,0.75);
\draw[line width=1pt] plot[domain=0.862:7.0,samples=90]
  (\x,{5.576/(\x+0.435)});
\draw[line width=0.6pt,black!45] plot[domain=7.0:7.5,samples=10]
  (\x,{5.576/(\x+0.435)});
\draw (0,0) -- (4.85,0);
\draw[->] (5.0,0) -- (7.7,0) node[right,tag,inner sep=2pt] {$n$};
\draw (4.78,-0.12) -- (4.92,0.12);
\draw (4.93,-0.12) -- (5.07,0.12);
\draw[->] (0,0) -- (0,4.75);
\node[lab,text=capB,anchor=east] at (-0.05,1.9) {$\bsc$};
\node[lab,text=capO,anchor=east] at (-0.05,0.75) {$\asc/\xone$};
\node[lab,anchor=west] at (1.0,4.2) {$\asc/n$};
\draw[capB,densely dotted,line width=0.7pt] (2.5,1.9) -- (2.5,0);
\draw[capO,densely dotted,line width=0.7pt] (7.0,0.75) -- (7.0,0);
\fill[capB] (2.5,1.9) circle (0.075);
\fill[capO] (7.0,0.75) circle (0.075);
\node[lab,text=capB,anchor=north] at (2.5,-0.05) {$x$};
\node[lab,text=capO,anchor=north] at (7.0,-0.05) {$\xone$};
\draw[<->,capB,line width=0.5pt] (1.3,1.93) -- (1.3,3.05);
\node[tag,text=capB,anchor=west,align=left,inner sep=1.5pt] (LB)
  at (2.75,3.55) {partner in $\PhiB$, cut off at $x$\\[1pt]
  $(\asc/n-\bsc)_+=\bsc\,(x/n-1)_+$};
\draw[capB,line width=0.4pt] (LB.west) -- (1.36,2.55);
\node[tag,text=capO,anchor=west,align=left,inner sep=1.5pt] (LO)
  at (3.45,2.45) {any other partner, cut off at $\xone$\\[1pt]
  $(\asc/n-\asc/\xone)_+=\asc\,(1/n-1/\xone)_+$};
\draw[capO,line width=0.4pt] (3.6,2.08) -- (3.75,1.02);
\fill[capO] (3.75,1.02) circle (0.04);
\end{scope}
\end{tikzpicture}
\caption{The two cut-offs of the prime sum \eqref{eq:sfin} with
$j=\asc$ and $\tau\in\PhiA$ (schematic, not to scale). Left, a
place $\tau$ and two of its partners $-n\tau$ with their weights.
Right, the factor $(\asc/n-\wt)_+$ is the height of the curve
$\asc/n$ above the weight $\wt$ of the partner, so that subtracting
the cap truncates the sum. Summed over the $a$-places, the region
above the level $\bsc$ yields $\prem_{\qz}(x)$.}
\label{fig:cap}
\end{figure}
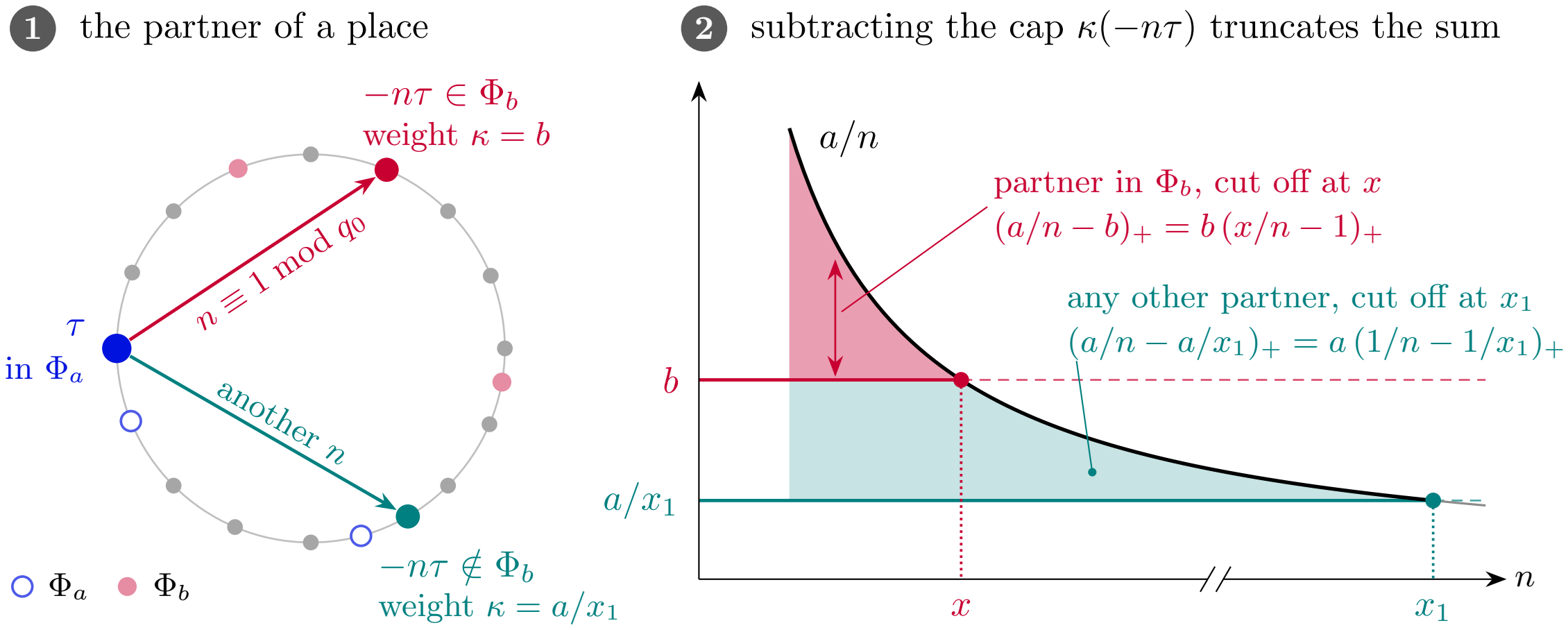

The subtracted weight is the essential feature of \eqref{eq:sfin},
and Figure~\ref{fig:cap} shows its effect.
Take $j=\asc$ and $\tau\in\PhiA$. If $-n\tau$ is a $b$-place, then
$n\equiv 1\bmod\qz$, since the $a$-places are congruent to $1$ and
the $b$-places to $-1$ modulo $\qz$, and the last factor of the
summand is
\[
\Bigl(\frac{\asc}{n}-\bsc\Bigr)_+=\bsc\Bigl(\frac xn-1\Bigr)_+ ,
\]
which vanishes for $n\ge x$. Otherwise that factor is
$\asc(1/n-1/\xone)_+$, which vanishes only for $n\ge\xone$. In the
other direction, for each $n\equiv 1\bmod\qz$ that is prime to
$\qo$, exactly $|\PhiB|$ of the $a$-places $\tau$ have a $b$-place
for partner, since multiplication by $-n$ permutes the places.
\slogan{Thus, the weights are a device for truncating the prime sum at
the point $x$ in the residue class $1$ modulo $\qz$, and the
smoothing factor $1/n-1/x$ in \eqref{eq:Rq} is this cap.}
Lemma~\ref{lem:rem} records the outcome.

\Needspace*{12\baselineskip}
\begin{lemma}[Remainder identity]\label{lem:rem}
Let
\[
\smain\defeq \asc\bigl(\log(\asc/\wtbar)+\cst_1\bigr),
\]
where $\log\wtbar$ is the mean of $\log\wt(\tau)$ over all
$\tau\in\PhiE$ and $\cst_1$ is the constant in \eqref{eq:Rq} for
the parameter $q=1$. Then the \defterm{total remainder}
\[
\rem\defeq\sum_{\tau\in\PhiA}\bigl(\sfin(\asc,\tau)-\smain\bigr)
\]
satisfies
\[
\rem=\asc\Bigl(|\PhiB|\bigl(\prem_{\qz}(x)-\prem_{\qz}(\xone)\bigr)
+|\PhiA|\,\prem_1(\xone)\Bigr).
\]
\end{lemma}

This is \leanname{Data.totalRemainder_eq}.

\begin{proof}
For a cut-off $y$ with $1\le y\le\asc$, and for $n\ge 1$, write
$\Delta_y(n)\defeq(\asc/n-\asc/y)_+$. Since the weight is
$\bsc=\asc/x$ on $\PhiB$ and $\asc/\xone$ elsewhere, every place
$\sigma$ satisfies
\[
\Bigl(\frac{\asc}{n}-\wt(\sigma)\Bigr)_+
=\Delta_{\xone}(n)+\ind{\sigma\in\PhiB}
\bigl(\Delta_x(n)-\Delta_{\xone}(n)\bigr).
\]
We take $\sigma=-n\tau$ and sum over $\tau\in\PhiA$. If $n$ is
prime to $\qo$, then multiplication by $-n$ permutes the places and
carries $\PhiA$ onto the set of places congruent to $-n$ modulo
$\qz$. As the $b$-places are congruent to $-1$, the number of
$\tau\in\PhiA$ with $-n\tau\in\PhiB$ is $|\PhiB|$ if
$n\equiv 1\bmod\qz$, and it is zero otherwise. If $n$ is not prime
to $\qo$, then $\lambda_1(n)=0$. In either case, we have
\[
\sum_{\tau\in\PhiA}\lambda_1(n)
\Bigl(\frac{\asc}{n}-\wt(-n\tau)\Bigr)_+
=|\PhiA|\,\lambda_1(n)\,\Delta_{\xone}(n)
+|\PhiB|\,\lambda_{\qz}(n)\bigl(\Delta_x(n)-\Delta_{\xone}(n)\bigr).
\]
By \eqref{eq:Rq}, for $q\ge 1$ and every cut-off $y$,
\[
\sum_{n\le\asc}\lambda_q(n)\,\Delta_y(n)
=\asc\Bigl(\prem_q(y)+\frac{\log y}{\varphi(q)}+\cst_q\Bigr).
\]
Summing over $n\le\asc$ and applying this relation to the pairs
$(1,\xone)$, $(\qz,x)$, and $(\qz,\xone)$, we find that the sum of
$\sfin(\asc,\tau)$ over $\tau\in\PhiA$ is
\[
\asc\Bigl(|\PhiB|\bigl(\prem_{\qz}(x)-\prem_{\qz}(\xone)\bigr)
+|\PhiA|\,\prem_1(\xone)\Bigr)
+\asc\Bigl(|\PhiA|\bigl(\log\xone+\cst_1\bigr)
+\frac{|\PhiB|}{\varphi(\qz)}\log\frac{x}{\xone}\Bigr).
\]
On the other hand, the definition of the weights gives
\[
\log\wtbar=\log\frac{\asc}{\xone}
-\frac{|\PhiB|}{\npl}\log\frac{x}{\xone},
\]
and since $\npl=\varphi(\qz)|\PhiA|$, the number $|\PhiA|\,\smain$
is the second term of the preceding display. The lemma follows.
\end{proof}

\section{The three theorems}
\label{sec:ABC}

The \defterm{main amount} is the nonnegative real number
\be\label{eq:hmain}
\hmain\defeq \mlift \rkk\sum_{\tau\in\PhiE}
\Bigl(\sinf\bigl(\wt(\tau)\bigr)
-\sfin\bigl(\wt(\tau),\tau\bigr)\Bigr),
\ee
where $\sinf$ and $\sfin$ are given by \eqref{eq:sinf} and
\eqref{eq:sfin}. The summand at a place $\tau$ is the size of a
derivative of order $\wt(\tau)$ of a theta function less the
divisibility of that derivative, as measured in
Section~\ref{sec:theta}. The factor $\mlift$ counts the lifts of a
chain, and the factor $\rkk$ counts the rows of such derivatives
that one lift meets. In the model of \S\ref{sec:model}, the main
amount is the number $h$.

The main amount is the one quantity that \ThmA{} and \ThmC{} share.
The first bounds the lifts of certain target forms from above by
$\hmain$, and the second bounds the Gram determinant of every
integral family from below by $\hmain$ for each dimension. The
agreement is not an identity between two
computations of one number. As we read the proofs, and the reading
is heuristic, both theorems meet the derivatives of order
$\wt(\tau)$ of the theta functions of Section~\ref{sec:theta}, and
they need them from opposite sides. \ThmA{} needs an upper bound
for the size and a lower bound for the divisibility. \ThmC{}
needs the two reverse inequalities, and obtains them for critical
values of Hecke $L$-functions. That both hold expresses that the
bounds of Section~\ref{sec:theta} are sharp in both directions.

\medskip\noindent\textbf{Forms and lifts, concretely.}
The unitary group of a definite hermitian space is compact at every
infinite place, and on such a group an automorphic form requires no
analysis~\cite{Gross}. A source form is a function $\phi$ on the
finite adelic points of the unitary group of $\Xsp_0$, with values
in a Weyl module, that is equivariant on the left under the
rational points and invariant on the right under the level. The
classes are finite in number, and the level is small enough that
$\phi$ may take any value at each class. Thus a source form is a
finite table of vectors. The Weyl module has integral coordinates
and a rational Gram matrix. A source form is integral at $\emb$ if
the entries of its table are integral at~$\emb$, in coordinates that
depend on the class, and its squared norm at a conjugate is a sum
over the table. We say that a form in the space $\srcsp$ of
ramified source forms is \defterm{integral} if it is integral at
every $\emb\in\embset$.

A theta lift between definite spaces is in the same sense a
matrix. Its value at a class is a finite sum, over the classes of
the smaller group, of linear maps between the two Weyl modules
applied to the entries of the table. The entries of these maps are
derivatives at the origin of the theta functions of
Section~\ref{sec:theta}, and the Young diagram of the weight
prescribes which derivatives. At each $a$-place the diagram of
every lift has one long row of length $\asc$, and at every place
$\tau$ it has about $\rkk$ rows of length about $\wt(\tau)$; the
columns of Section~\ref{sec:theta} are the columns of the same
diagram.

A target form has no table. The space $\Ysp_0$ is indefinite, and a
target form is a scalar function on a quotient that is not compact,
cut out at the infinite places by a discrete series. A target form
acquires coordinates, norms, and integrality only through the chain
$\lift_\tw$, which ends on the definite space $\Ysp_\mlift$. The
number $\|\lift_\twone(v)\|_\sigma^2$ of a target form $v$ at
$\sigma\in\AutC$ is the squared norm of the conjugate by $\sigma$
of the lift at the trivial twist, and integrality at $\emb$ is
tested with every allowed twist, as in Section~\ref{sec:data}. The
$j$th lift of the chain is twisted by $\tw^{\,j}$.

Recall that the target forms have principal level at the chosen
places, and that the finite group
\[
\Gbar=\prod_w\mathrm{GL}_\rkr(\F_w)
\]
acts on the forms on
$\Ysp_0$ of that level. The good forms are the image of a central
idempotent $\egood$ of the group algebra of $\Gbar$, which selects
representations of $\Gbar$ by means of Green's
characters. According to the source, the selection is
what makes a simple trace formula available in \ThmB. Finally,
the source defines $\Poinc\phi$ as the form on $\Ysp_0$ whose inner
product with every form is a Bessel period of $\phi$, and proves
that $\Poinc\phi$ is a Poincar\'e series. The map $\poinc$ is
$\egood\Poinc$ times a constant, which \eqref{eq:cB} makes explicit.

Figure~\ref{fig:ABC} sets the three theorems side by side.

\begin{figure}[t]
\centering
\begin{tikzpicture}[x=1cm,y=1cm,>={Stealth[length=2mm]},
  ttl/.style={font=\small\bfseries,anchor=west,inner sep=0pt},
  txt/.style={font=\scriptsize,anchor=north,align=center,
    inner sep=0pt,text width=4.6cm},
  tag/.style={font=\scriptsize,inner sep=1.5pt},
  badge/.style={circle,inner sep=0pt,minimum size=4.6mm,
    font=\scriptsize\bfseries,text=white},
  lat/.style={circle,inner sep=0pt,minimum size=1.1mm,fill=black!30}]
\colorlet{glA}{slogancolor}
\colorlet{glB}{defcolor}
\colorlet{glC}{Teal}
\foreach \x in {0,5.05,10.1}{
  \draw[black!35,rounded corners=3pt] (\x,-0.15) rectangle (\x+4.9,6.85);
  \draw[black!35] (\x+0.2,2.62) -- (\x+4.7,2.62);}
\node[badge,fill=glA] at (0.42,6.43) {A};
\node[ttl] at (0.78,6.43) {short vectors};
\begin{scope}[shift={(1.75,4.35)}]
\foreach \i in {-2,...,2} \foreach \j in {-2,...,2}
  \node[lat] at (0.55*\i,0.55*\j) {};
\draw[black!55,densely dotted,line width=0.6pt] (0,0) circle (1.38);
\draw[glA,dashed,line width=0.7pt] (0,0) circle (0.95);
\draw[->,glA,line width=0.9pt] (0,0) -- (0.78,0.27);
\draw[->,glA,line width=0.9pt] (0,0) -- (-0.27,0.76);
\node[circle,inner sep=0pt,minimum size=1.5mm,draw=glA,fill=white,
  line width=0.6pt] at (0.82,0.285) {};
\node[circle,inner sep=0pt,minimum size=1.5mm,draw=glA,fill=white,
  line width=0.6pt] at (-0.285,0.8) {};
\fill (0,0) circle (0.05);
\node[tag,text=black!65,anchor=west] (L1) at (1.75,0.95)
  {$\er^{h}$};
\draw[black!55,line width=0.4pt] (L1.west) -- (1.2,0.68);
\node[tag,text=glA,anchor=west] (L2) at (1.6,-0.95)
  {$\er^{h-\varrho}$};
\draw[glA,line width=0.4pt] (L2.west) -- (0.72,-0.62);
\end{scope}
\node[txt] at (2.45,2.42) {$(a)$\, integral $\phi$ that span
  $\srcsp$ have\\[2pt]
  \mbox{$\|\lift_\twone(s\poinc\,\phi)\|_\sigma^2$}\\[1pt]
  \mbox{${}\le\exp(\hmain-\mlift\cdot\rem+\npl\asc\LL^4)$}\\[5pt]
  \mbox{$(b)$\, the index of the $s\poinc\,\phi$, $s\in\transl$,}\\[2pt]
  \mbox{is at most $|\transl|\cdot\dim\srcsp\cdot
  2\npl\asc\LL^3$}};
\node[badge,fill=glB] at (5.47,6.43) {B};
\node[ttl] at (5.83,6.43) {enough vectors};
\begin{scope}[shift={(5.5,3.15)}]
\draw[|<->|,black!70] (0,2.72) -- node[fill=white,inner sep=2pt,
  font=\scriptsize] {$\dT$} (4.0,2.72);
\foreach \a/\b/\y in {0/1.7/2.05, 1.25/2.95/1.6,
  2.15/3.5/1.15, 2.8/3.8/0.7}{
  \fill[glB!22] (\a,\y) rectangle (\b,\y+0.3);
  \draw[glB!70,line width=0.4pt] (\a,\y) rectangle (\b,\y+0.3);}
\fill[glB!60] (0,2.05) rectangle (1.7,2.35);
\fill[glB!60] (1.7,1.6) rectangle (2.95,1.9);
\fill[glB!60] (2.95,1.15) rectangle (3.5,1.45);
\fill[glB!60] (3.5,0.7) rectangle (3.8,1.0);
\node[tag,anchor=west,text=glB] at (1.75,2.2) {$s_1\poinc(\srcsp)$};
\node[tag,anchor=east,text=glB] at (1.2,1.75) {$s_2\poinc(\srcsp)$};
\node[tag,anchor=east,text=glB] at (2.1,1.3) {$s_3\poinc(\srcsp)$};
\node[tag,anchor=east,text=glB] at (2.75,0.85) {$\cdots$};
\fill[glB!60] (0,0.12) rectangle (3.8,0.36);
\fill[black!15] (3.8,0.12) rectangle (4.0,0.36);
\draw[black!70,line width=0.4pt] (0,0.12) rectangle (4.0,0.36);
\draw[black!45,densely dotted] (3.8,0.36) -- (3.8,2.6);
\node[tag,anchor=east,text=black!70] at (4.05,-0.12)
  {at most $4\dT/\bsc^2$ missed};
\end{scope}
\node[txt] at (7.5,2.42) {\mbox{for some set $\transl\subset\Gbar$,}\\[2pt]
  \mbox{$\dim\sum_{s\in\transl}s\poinc(\srcsp)
  \ge(1-4/\bsc^2)\,\dT$}\\[5pt]
  and\\[2pt]
  \mbox{$|\transl|\cdot\dim\srcsp\le 5\,\dT\log(1+2\bsc^2)$}};
\node[badge,fill=glC] at (10.52,6.43) {C};
\node[ttl] at (10.88,6.43) {lower bound};
\begin{scope}[shift={(11.85,4.35)}]
\fill[glC!28] (0,0) -- (1.1,0.55) -- (1.1,1.1) -- (0,0.55) -- cycle;
\foreach \i in {-2,...,2} \foreach \j in {-2,...,2}
  \node[lat] at (0.55*\i,0.55*\j) {};
\draw[->,glC,line width=0.9pt] (0,0) -- (1.1,0.55);
\draw[->,glC,line width=0.9pt] (0,0) -- (0,0.55);
\draw[glC,line width=0.4pt] (1.1,0.55) -- (1.1,1.1) -- (0,0.55);
\fill (0,0) circle (0.05);
\node[tag,text=glC,anchor=west,fill=white] (L3) at (1.5,-0.95)
  {$\det\ge\er^{nh}$};
\draw[glC,line width=0.4pt] (L3.west) -- (0.75,0.6);
\end{scope}
\node[txt] at (12.55,2.42) {\mbox{if $n\ge(1-4/\bsc^2)\,\dT$ independent}\\[1pt]
  \mbox{target forms have covolume}\\[1pt]
  \mbox{at most $c$ and index at most $\delta$,}\\[1pt]
  then\\[3pt]
  \mbox{$c+2\delta\ge\dT\bigl(\hmain-3\npl\asc\LL^4\bigr)$}};
\end{tikzpicture}
\caption{The three theorems against the model of
\S\ref{sec:model} (schematic). The dots stand for the lattice
$\Lmod$ of integral target forms, with $n=\dT$, $h=\hmain$, and
$\varrho=\mlift\cdot\rem$. Left, the circles are the vectors of
squared norm $\er^{h}$ and $\er^{h-\varrho}$, with $\rem>0$. The
vectors of \ThmA{} lie inside the smaller one, and their open tips
recall that they belong to $\Lmod$ only up to an index. Middle, a
bar stands for a subspace of the target and its length for a
dimension, and the dark part of a bar is what that translate adds.
Right, the squared area of the shaded cell is a Gram determinant.
The errors are multiples of $\npl\asc\LL^4$ and of
$\npl\asc\LL^3$, and none of them grows with~$\mlift$.}
\label{fig:ABC}
\end{figure}

\Needspace{10\baselineskip}
\begin{theorem}[Theorem~A; short forms]\label{thm:A}
$(a)$ The space $\srcsp$ is spanned by the integral forms $\phi$ such
that
\[
\bigl\|\lift_\twone(s\poinc\,\phi)\bigr\|_\sigma^2
\le\exp\bigl(\hmain-\mlift\cdot\rem+\npl \asc\LL^4\bigr)
\]
for all $s\in\Gbar$ and all $\sigma\in\AutC$.

$(b)$ Let $\transl$ be a subset of $\Gbar$. Every finite family of
target forms of the shape $s\poinc\,\phi$, with $s\in\transl$ and
$\phi\in\srcsp$ integral, has index at most
$|\transl|\cdot\dim\srcsp\cdot 2\npl \asc\LL^3$.
\end{theorem}

{\emergencystretch=3em
Part~$(a)$ is \leanname{Data.span_short_integralRamified_eq_top}, and
part~$(b)$ is \leanname{Data.indexLe_normalizedPoincare}. The
exponent in part~$(a)$ has three terms. The main amount $\hmain$ is
the baseline. The term $\mlift\cdot\rem$, in which $\rem$ is the
total remainder of Lemma~\ref{lem:rem}, measures the excess of the
prime sums over their expected value, and when it is positive the
lifts are shorter than the baseline. The term $\npl \asc\LL^4$, in
which $\LL=\log\bsc$, is an error term. One form $\phi$ serves for every
translate $s$ and every conjugate~$\sigma$. Its image
$s\poinc\,\phi$ need not be an
integral target form, and part~$(b)$ bounds the failure, at a cost
of $2\npl \asc\LL^3$ for each translate and each dimension
of~$\srcsp$.\par}

\begin{theorem}[Theorem~B; enough forms]\label{thm:B}
We have $\dT\ge 1$, and there is a subset $\transl$ of~$\Gbar$ such
that
\[
|\transl|\cdot\dim\srcsp\le 5\,\dT\log(1+2\bsc^2)\mand
\dim\sum_{s\in\transl}s\poinc(\srcsp)\ge\Bigl(1-\frac4{\bsc^2}\Bigr)\dT .
\]
\end{theorem}

This is \leanname{Data.enough_forms}. The two inequalities pull in
opposite directions. The first says that the translates are few,
which keeps the index of \ThmA\,$(b)$ small. The index is counted
twice in the comparison of Section~\ref{sec:conclusion}, so that
with the first inequality its cost for each dimension of the target
is at most $20\log(1+2\bsc^2)\npl\asc\LL^3$. The second says that
the translates are enough. Their images span all of the target but
a proportion $4/\bsc^2$, which is the hypothesis of \ThmC.

\begin{theorem}[Theorem~C; integral forms are long]\label{thm:C}
Let $y_1,\ldots,y_n$ be linearly independent target forms with
$n\ge(1-4/\bsc^2)\dT$. If the family $\famy$ has covolume at most $c$ and
index at most $\delta$, then
\[
c+2\delta\ge\dT\bigl(\hmain-3\npl \asc\LL^4\bigr).
\]
\end{theorem}

This is \leanname{Data.integral_forms_long}. The theorem makes no
reference to source forms or to the map $\poinc$. For an integral
family one may take $\delta=0$, and the theorem then says that
the supremum over the conjugates of the Gram determinant
of the lifts is at least $\exp(\dT(\hmain-3\npl \asc\LL^4))$.
A family that is integral only up to index $\delta$ is charged $2\delta$.

In the remainder of this section we outline how the three theorems
are proved. A statement that is followed by a Lean name is a
statement of the source. The rest of each outline is our reading of
how the proofs go, and it is heuristic.

\subsection{Theorem A}\label{sec:outlineA}

The argument draws on the divisibility of derivatives of theta
functions with complex multiplication at the primes that do not
split in $\fldK$~\cite{Katz,BK} and on the theta correspondence
with its seesaw pairs~\cite{Kud}. There are four moves.

\medskip\noindent\textbf{Short source forms.} The Lean source proves
first that $\srcsp$ is spanned by integral forms that are
\emph{short}, in that every conjugate of each of their values has
squared norm at most $\exp(\npl\asc\LL^3)$. This is
\leanname{Data.span_isShort_ramifiedSourceForms_eq_top}. A source
form is a table, and short integral tables span the space of all
source forms. An operator with integral coefficients, the product
over the primes $w$ of $\fldE$ dividing $\pi$ of the identity minus
a scaling at $w$, carries them onto $\srcsp$ at the cost of a
factor $4^{\npl}$.

\medskip\noindent\textbf{The seesaw.} Neither size nor integrality
can be read on the
tower $\Ysp_0\to\cdots\to\Ysp_\mlift$, whose first members are
indefinite. Both can be read on the definite tower
$\Xsp_0\to\cdots\to\Xsp_\mlift$ of Figure~\ref{fig:towers}, where
every lift is a matrix of derivatives of theta functions. A
\defterm{chain datum} for a twist $\tw$ is a finitely supported
function $\Psi$ on tuples of translations of one fixed integral
Schwartz function. The datum determines a composite lift
$\clift_{\tw,\Psi}$ from source forms to forms on $\Ysp_\mlift$,
namely a combination of chains of lifts on the definite tower
followed by restriction. The source proves that there is a constant
$\cseesaw\ne 0$ such that every twist $\tw$ has a chain datum
$\Psi_\tw$ with
\be\label{eq:seesaw}
\lift_\tw(\Poinc\phi)=\cseesaw\,\clift_{\tw,\Psi_\tw}\phi
\qquad(\phi\in\srcsp).
\ee
This is \leanname{Data.seesaw_identity}. The constant depends on
neither $\tw$ nor $\phi$. The values of a chain datum are integral
away from the modulus of $\tw$, and at the trivial twist their
conjugates are bounded. Part~$(a)$ concerns sizes and needs the
identity at $\twone$ alone, whereas part~$(b)$ concerns integrality
and needs it at every allowed twist.

\medskip\noindent\textbf{One rational number.} By
\eqref{eq:seesaw} the lift of
$\Poinc\phi$ is a composite of matrices of derivatives, and the
difficulty is that such a composite is far too long. For a prime
$p$ that is inert in $\fldK$, a real number $j$, and a place~$\tau$,
let $\sloc_p(j,\tau)$ be the sum of
$(j/p^{e}-\wt(-p^{e}\tau))_+$ over the odd $e\ge 1$. The prime
$\dK$ has a similar term, and $\sloc_p\defeq 0$ if $p$ splits. By
\eqref{eq:sfin} we then have
$\sfin(j,\tau)=\sum_p 2\,\sloc_p(j,\tau)\log p$ for $j\le\asc$.
The \defterm{gain} at $p$ is
\[
\gain_p\defeq\mlift\Bigl(\sum_{\tau\in\PhiA}\sloc_p(\asc,\tau)
+\rkk\sum_{\tau\in\PhiE}\sloc_p\bigl(\wt(\tau),\tau\bigr)\Bigr),
\]
the exponent of $p$ that Section~\ref{sec:theta} leads one to
expect in a chain of $\mlift$ lifts, summed over the rows. A
derivative of order $j$ costs $\sinf(j)$ at every conjugate, and by
\eqref{eq:hmain} and the definition of $\rem$ in
Lemma~\ref{lem:rem}, the cost of the $\mlift$ lifts of a short
source form, summed over the same rows, is identically
\[
\hmain-\mlift\cdot\rem+2\sum_p\gain_p\log p
+\mlift|\PhiA|\bigl(\sinf(\asc)-\smain\bigr).
\]
The composite is thus too long by $2\sum_p\gain_p\log p$, the very
amount by which it is expected to be divisible, and by a last term
that comes from the long rows. The last term is canceled, up to a
factor that the source tracks, by the powers of $\Nlev$ in the
normalization of the restriction from $\Xsp_\mlift$ to
$\Ysp_\mlift$; the level $\Nlev$ is chosen in the window of
Table~\ref{tab:scales} for this purpose. The remedy for the first
is to divide. Let $\loss_p\ge 0$ be the loss allowed at $p$ below,
and put
\be\label{eq:cB}
\cgain\defeq\prod_p p^{-\lfloor\gain_p-\loss_p\rfloor},\qquad
\poinc\defeq\cgain\,\cseesaw^{-1}\,|\Gbar|\,\egood\,\Poinc .
\ee
Since $\cgain$ is a positive rational number, every automorphism of
$\C$ fixes it, and the quantity multiplies the squared
norm at every
conjugate by $\cgain^2$. The gains cancel, what remains is
$\hmain-\mlift\cdot\rem$ and errors, and this is part~$(a)$. That
part uses the gains only as numbers. Whether division by them
leaves the lifts integral is the subject of part~$(b)$.

\medskip\noindent\textbf{Divisibility and the index.} Let $\dX$ be
the dimension of the space of all source forms. The Lean source
proves that, for every $\emb\mid p$, there is a module of source
forms, the same for all twists, of colength at most $\loss_p\dX$ in
the integral source forms, with the following property. For every
twist $\tw$ allowed at $p$, every chain datum $\Psi$ of $\tw$, and
every $\phi$ in the module, the form $\clift_{\tw,\Psi}\phi$ is
divisible by $p^{\gain_p-\loss_p}$ at $\emb$. This is
\leanname{Data.exists_colengthDvd_gaugeLe_compositeLift}.
Here a module has \defterm{colength} at most $c$ in a second one
if every finite family in the second is carried into the first by
a square matrix that is integral at~$\emb$ and whose determinant
has valuation at most $c$. The proof
has cases. At most inert primes $p<\xone$ the count of
Section~\ref{sec:theta} applies to every integral source form, the
valuations of the $\mlift$ lifts being added, and the module is
everything. The loss pays for the \defterm{collisions}, the pairs
$(\tau,e)$ for which $\tau$ and its partner $-p^{e}\tau$ are both
$a$-places, so that the cap at the partner exceeds its weight.
An inert prime $p$ is \defterm{exceptional} if
$p\not\equiv\pm 1\bmod\mlift$ and the order of $-p$ modulo $\qz$ is
odd and at most the least $\nu$ with $\mlift\le p^{\nu}$. According to
the source, at an exceptional prime the divisibility holds on the
image of suitably scaled Hecke operators, and their elementary
divisors bound the colength. The level
$\Nlev$ carries no gain and only a loss,
$\loss_{\Nlev}=2\mlift\npl\bsc$,
and this case is the only one besides \eqref{eq:seesaw} that
requires ramified forms. The losses satisfy
\be\label{eq:losses}
\sum_p\loss_p\log p\le\npl\asc\LL^{3}.
\ee
By \eqref{eq:cB} and \eqref{eq:seesaw}, the map $s\poinc$ carries a
module of small colength into the target forms integral at $\emb$.
By the definition of the colength, and with $\dX\le 2\dim\srcsp$,
which accounts for
the factor $2$, the bound \eqref{eq:losses} gives part~$(b)$.

We single out two devices, and the emphasis is ours.
First, a single
positive rational number, invisible to the automorphisms of $\C$,
converts divisibility at the finite places into shortness at the
infinite places. Second, a prime at which the count fails
costs in
colength what any other prime costs in valuation, which is the
reason that the formalism of Section~\ref{sec:lattices} carries an
index alongside the covolume.

\subsection{Theorem B}\label{sec:outlineB}

Short vectors bound the covolume only if they span, and \ThmB{}
states that the short vectors of \ThmA{} do. The image of $\poinc$
alone cannot suffice, since its dimension is at most that of the
source forms, and the target is larger. The translates by $\Gbar$
make up the difference, and the content of the theorem is that a
few of them suffice. The proof is a second moment argument in the
tradition of Petersson~\cite{Pet}, with a formal move and an
analytic one.

Let $\srcall$ be the space of all source forms, of dimension $\dX$,
and let $P$ be the Poincar\'e series map on $\srcall$, scaled by a
positive constant. The group $\Gbar$ acts unitarily on the forms on
$\Ysp_0$, and the projection $\egood$ onto the target commutes with
it. We write $\|\cdot\|$ for the Hilbert--Schmidt norm and
$\mathrm{pr}_U$ for the orthogonal projection onto a subspace $U$.

\medskip\noindent\textbf{The formal move.} Let $0<\eps<\tfrac1{16}$,
and suppose that
\be\label{eq:B-iso}
\|\egood P\,\mathrm{pr}_U\|^2\ge\dim U-\eps\,\dX
\qquad\text{for every subspace $U$ of $\srcall$}
\ee
and that
\be\label{eq:B-moment}
\dT\sum_{s\in\Gbar}\|P^*sP\|^2\le|\Gbar|\,(1+\eps)\,\dX^2 .
\ee
The first says that $\egood P$ is nearly an isometry. To read the
second, we put
\[
A\defeq\sum_{s\in\Gbar}sPP^*s^{-1},\qquad\text{so that}\qquad
\|A\|^2=|\Gbar|\sum_{s\in\Gbar}\|P^*sP\|^2 .
\]
By the Cauchy--Schwarz inequality, $\|A\|^2$ is
at least the square of the trace of $A$ on the target divided by
$\dT$, and by \eqref{eq:B-iso} that trace is at least
$|\Gbar|(1-\eps)\dX$. Thus \eqref{eq:B-moment} asserts that the
second moment is as small as it can be, to within a factor
$1+O(\eps)$. Equality would make $A$ a scalar on the target, so
that the translates would cover every direction equally and form a
tight frame~\cite{BF}.

Near equality forces the translates to be spread nearly evenly.
Let $W$ be a subspace of the target of dimension $\alpha\dT$.
Pairing $A$ with $\mathrm{pr}_W$, one finds an element $s\in\Gbar$
for which the preimage of $W$ under $\egood sP$ has dimension at
most $(\tfrac12(1+\alpha)+\tfrac32\eps)\dX$. This is
\leanname{isSpread_of_second_moment}. That translate of the image
adds about $\tfrac12(1-\alpha)\dX$ new dimensions to $W$.
Translates are now chosen one at a time. As long as the span of
those already chosen misses more than $16\eps\,\dT$ dimensions,
there is a translate that multiplies its codimension by at most
$1-2\dX/(5\dT)$, and the process stops after a number of steps of
order $(\dT/\dX)\log(1/\eps)$. This is
\leanname{IsSpread.exists_few_le_finrank_iSup_range}. With
$\eps=1/(8\bsc^2)$ we obtain a set $\transl$ with
$|\transl|\cdot\dX\le 5\,\dT\log(1+2\bsc^2)$ whose translates span
at least $(1-2/\bsc^2)\dT$ dimensions. The ramified forms have
codimension at most $\bsc^{-8}\dX$ in $\srcall$, so the passage
from $\srcall$ to $\srcsp$ loses at most $2\dT/\bsc^2$ dimensions
more. Finally, $\dT\ge 1$, since $\dX\ge 1$ and \eqref{eq:B-iso}
shows that $\egood P\ne 0$.

\medskip\noindent\textbf{The analytic move.} What remains is to establish
\eqref{eq:B-iso} and \eqref{eq:B-moment} with a tolerance below
$1/(8\bsc^2)$. Let $\fdeg$ be the product of the formal degrees of
the discrete series at the infinite places, and let $\mass$ be the
mass of the genus of the standard lattice of rank $\rkr$. The
source proves that
\begin{gather*}
\sum_{s\in\Gbar}\|P^*sP\|^2
\le\bigl(1+9\bsc^{-4}\bigr)\frac{\dX^2}{\fdeg\,\mass},\\[3pt]
\|P^*P-1\|^2\le\bsc^{-12}\dX,\qquad
\|(1-\egood)P\|^2\le 4\bsc^{-4}\dX,\\[6pt]
\dT\le|\Gbar|\,\fdeg\,\mass .
\end{gather*}
{\emergencystretch=4em
The first bound is
\leanname{Filling.HasAmplitudeBlocks.sum_hilbertSchmidtNorm_sq_le},
and the last is
\leanname{Data.targetDim_le_card_mul_besselDegree_mul_mass}. The
two bounds in the middle give \eqref{eq:B-iso} with $5\bsc^{-4}$ in
place of $\eps$. The product of the first and the last is
\eqref{eq:B-moment} with $9\bsc^{-4}$ in place of $\eps$, and the
factors $\fdeg\,\mass$ cancel.\par}

The last bound is a dimension formula read as an inequality. On a
definite space the forms of a given weight and level are counted by
classes, and their number is the dimension of the weight, times the
mass, times the index of the level. According to the source, a
comparison of trace formulas carries the good forms on $\Ysp_0$ to
such a space, with $\fdeg$ in the place of the dimension of the
weight and $|\Gbar|$ as the index. The other bounds come from
unfolding. A Poincar\'e series is a sum over rational points, and
its inner product with a second one unfolds to a sum, over the
integral rational points $\gamma$ of the unitary group of $\Ysp_0$
that reduce to $s$, of the integral of a Bessel function of the
discrete series against its translate by $\gamma$. In our reading,
this sum is the geometric side of a relative trace formula, as in
Petersson's formula for the Fourier coefficients of Poincar\'e
series, with the finite group $\Gbar$ in the role of the Hecke
operators. According to the source, the terms are sorted by the
position of $\gamma$, and the main term comes from the open cell,
where the sums are Kloosterman sums. In the same account, the terms
that are not open are handled by positivity, which is the origin of
the constant $9$, and Green's characters enter through the bound
for $\|(1-\egood)P\|^2$.

We single out one feature, and the emphasis is ours. The second
moment must be bounded from above with the exact constant, to
within a factor $1+O(\bsc^{-4})$, by the same product
$\fdeg\,\mass$ that bounds the dimension of the target. An upper
bound of the right order of magnitude would yield nothing, since
the whole argument sits at the case of equality in the
Cauchy--Schwarz inequality.

\subsection{Theorem C}\label{sec:C}

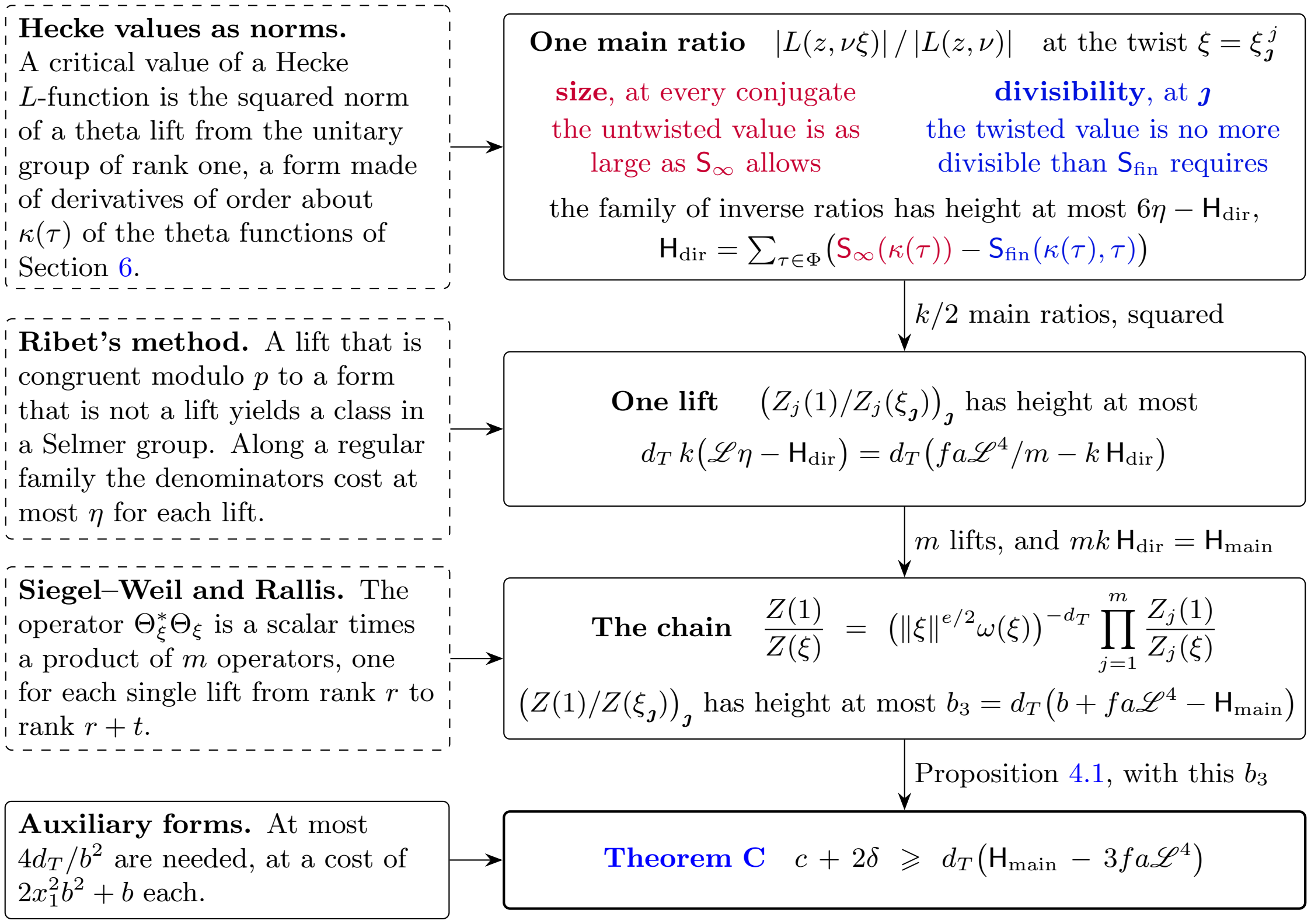
\begin{figure}[ht]
\centering
\begin{tikzpicture}[x=1cm,y=1cm,>={Stealth[length=2mm]},
  node distance=8mm and 6mm,
  box/.style={draw,rounded corners=2pt,align=center,
    font=\scriptsize,inner sep=4pt,text width=8.8cm},
  main/.style={box,thick},
  side/.style={box,text width=4.75cm,align=left},
  known/.style={side,dashed},
  lab/.style={font=\scriptsize,inner sep=3pt}]
\colorlet{flI}{slogancolor}
\colorlet{flF}{defcolor}
\node[box] (R) at (0,0) {\mbox{\textbf{One main ratio}\quad
  $|L(z,\nu\tw)|\,/\,|L(z,\nu)|$\quad at the twist
  $\tw=\tw_\emb^{\,j}$}\\[4pt]
  \begin{tabular}{@{}p{4.1cm}@{\hspace{4mm}}p{4.1cm}@{}}
  \centering\textcolor{flI}{\textbf{size}, at every conjugate}
  & \centering\arraybackslash
    \textcolor{flF}{\textbf{divisibility}, at $\emb$}\\[1pt]
  \centering\textcolor{flI}{the untwisted value is as large as
  $\sinf$ allows}
  & \centering\arraybackslash\textcolor{flF}{the twisted value is no more
  divisible than $\sfin$ requires}
  \end{tabular}\\[4pt]
  \mbox{the family of inverse ratios has height at most
  $6\bud-\hdir$,}\\[2pt]
  \mbox{$\hdir=\sum_{\tau\in\PhiE}\bigl(
  \textcolor{flI}{\sinf(\wt(\tau))}
  -\textcolor{flF}{\sfin(\wt(\tau),\tau)}\bigr)$}};
\node[box,below=of R,minimum height=1.75cm] (L) {\textbf{One lift}
  \quad
  \mbox{$\bigl(\Zdet_j(\twone)/\Zdet_j(\tw_\emb)\bigr)_{\emb}$
  has height at most}\\[3pt]
  \mbox{$\dT\,\rkk\bigl(\LL\bud-\hdir\bigr)
  =\dT\bigl(\npl\asc\LL^4/\mlift-\rkk\,\hdir\bigr)$}};
\node[box,below=of L] (Z) {\textbf{The chain}\quad
  $\displaystyle\frac{\Zdet(\twone)}{\Zdet(\tw)}
  =\bigl(\|\tw\|^{e/2}\omega(\tw)\bigr)^{-\dT}
  \prod_{j=1}^{\mlift}\frac{\Zdet_j(\twone)}{\Zdet_j(\tw)}$\\[3pt]
  \mbox{$\bigl(\Zdet(\twone)/\Zdet(\tw_\emb)\bigr)_{\emb}$ has height
  at most $b_3=\dT\bigl(\bsc+\npl\asc\LL^4-\hmain\bigr)$}};
\node[main,below=of Z,minimum height=1.1cm] (C) {\textbf{\ThmC}\quad
  $c+2\delta\ge\dT\bigl(\hmain-3\npl\asc\LL^4\bigr)$};
\draw[->] (R) -- node[lab,right] {$\rkk/2$ main ratios, squared}
  (L);
\draw[->] (L) -- node[lab,right] {$\mlift$ lifts, and
  $\mlift\rkk\,\hdir=\hmain$} (Z);
\draw[->] (Z) -- node[lab,right]
  {Proposition~\ref{prop:twist}, with this $b_3$} (C);
\node[known,left=of R] (K1) {\textbf{Hecke values as norms.}
  A critical value of a Hecke $L$-function is the squared norm of a
  theta lift from the unitary group of rank one, a form made of
  derivatives of order about $\wt(\tau)$ of the theta functions of
  Section~\ref{sec:theta}.};
\node[known,left=of L] (K2) {\textbf{Ribet's method.}
  A lift that is congruent modulo $\lp$ to a form that is not a lift
  yields a class in a Selmer group. Along a regular family the denominators
  cost at most $\bud$ for each lift.};
\node[known,left=of Z] (K3) {\textbf{Siegel--Weil and Rallis.}
  The operator $\lift_\tw^*\lift_\tw$ is a scalar times a product of
  $\mlift$ operators, one for each single lift from rank $\rkr$ to
  rank $\rkr+\rkt$.};
\node[side,left=of C] (K4)
  {\textbf{Auxiliary forms.} At most $4\dT/\bsc^2$ are needed, at a
  cost of $2\xone^2\bsc^2+\bsc$ each.};
\draw[->] (K1) -- (R); \draw[->] (K2) -- (L);
\draw[->] (K3) -- (Z); \draw[->] (K4) -- (C);
\end{tikzpicture}
\caption{The proof of \ThmC{} as a flow (schematic). An arrow points
from what is used to what uses it, and dashed borders mark known
theory, as in Figure~\ref{fig:dep}. The amount $\hdir$ of
\eqref{eq:hdir} is produced in a single ratio of $L$-values, from a
size read at the trivial twist and a divisibility read at a twist
chosen for the prime. The factor $\rkk$ comes from the main ratios
of one lift and the factor $\mlift$ from the lifts of the chain.}
\label{fig:flowC}
\end{figure}

\ThmC{} is the lower bound for the Gram determinant in the model,
and its proof has the shape of Figure~\ref{fig:flowC}. The proof
rests on the Siegel--Weil formula and the inner product formula of
Rallis~\cite{Ral,Li,GQT}, on the expression of a critical value of
a Hecke $L$-function as the squared norm of a theta lift from the
unitary group of rank one, and on the method of
Ribet~\cite{Rib}, in the quantitative form of~\cite{Pra}, with
Selmer groups and integral $p$-adic Hodge theory~\cite{Kis}.

\medskip\noindent\textbf{From the covolume to a determinant.}
Proposition~\ref{prop:twist}, applied to the twisted lattice of
target forms, turns bounds for the covolume and the index of a
basis into a lower bound, provided that for some choice of a twist
$\tw_\emb$ for each pair $\emb$, the family
$(\Zdet(\twone)/\Zdet(\tw_\emb))_{\emb\in\embset}$ has height at
most a number $b_3$. Here $\Zdet(\tw)$ is the Gram determinant of
the chain $\lift_\tw$ on the target. The theorem is the bound
\eqref{eq:b3} for $b_3$ below.

\medskip\noindent\textbf{The chain.} The inner product formula of
Rallis computes the
norm of a theta lift as the norm of the form times a special value
of an $L$-function, by means of the Siegel--Weil formula, in a
range of ranks. The single steps of the chain, which raise the rank
by $\rkt$, lie mostly outside that range. According to the
source, an exchange identity of Siegel--Weil type nevertheless
shows that every chain $\lift_\tw$ is injective on the target forms
and that $\lift_\tw^*\lift_\tw$ is a scalar times a product of
$\mlift$ operators, each of which belongs to a lift from rank
$\rkr$ to rank $\rkr+\rkt$, where the formula applies. Let
$\Zdet_j(\tw)$ be the Gram determinant of the $j$th of these single
lifts on the good forms, in the chain with twist $\tw$. There is an
integer
$e$ such that, for every $\mlift$-fold twist $\tw$,
\[
\frac{\Zdet(\twone)}{\Zdet(\tw)}
=\bigl(\|\tw\|^{e/2}\,\omega(\tw)\bigr)^{-\dT}
\prod_{j=1}^{\mlift}\frac{\Zdet_j(\twone)}{\Zdet_j(\tw)},
\]
where $\|\tw\|$ is the norm of the modulus of $\tw$ and
$\omega(\tw)$ is a product of fewer than $\mlift^2\rkt$ ratios of
twisted to untwisted Hecke $L$-values. This is
\leanname{Data.exists_chainDeterminant_one_div_eq}. The characters
of the successive lifts form a geometric progression, so the $j$th
lift sees the power $\tw^{\,j}$, and for this reason a twist must be
$\mlift$-fold.

\medskip\noindent\textbf{Denominators and twists.} We put
\be\label{eq:hdir}
\hdir\defeq\sum_{\tau\in\PhiE}\Bigl(\sinf\bigl(\wt(\tau)\bigr)
-\sfin\bigl(\wt(\tau),\tau\bigr)\Bigr),
\qquad
\bud\defeq\frac{\npl\asc\LL^3}{\mlift\rkk},
\ee
so that $\hmain=\mlift\rkk\,\hdir$ by \eqref{eq:hmain}. The number
$\bud$ is a budget for denominators. An orthogonal projection onto
the lifts enters the next move, and its denominators must be
bounded.
The method is Ribet's. If the projection has $\lp$ in its
denominator, then a lift is congruent modulo $\lp$ to a form that
is not a lift. The Galois representation of a lift is reducible,
and according to the source the congruence yields a class in a
Selmer group, so that a bound for the Selmer group is a bound for
the denominator. That bound contains, besides the length of the
Selmer group, a local loss above $\lp$ from integral $p$-adic
Hodge theory, and the local losses, summed with the weights
$\log\lp$, amount to a constant times
$\npl(\mlift/\rkk)\bsc\LL$. The source proves no bound for the
Selmer group at the trivial twist. Its twisting theorem supplies,
for each $\emb\mid\lp$, an anticyclotomic character whose
first~$\mlift$ powers have short Selmer groups at $\lp$ and ratios
of $L$-values of small valuation at~$\emb$, in the spirit
of~\cite{MR}. A \defterm{regular family} is a family
$(\tw_\emb)_{\emb\in\embset}$ of $\mlift$-fold twists, with
$\tw_\emb$ allowed at the prime of $\emb$, for which the
denominators have logarithms that sum over the primes to at most
$\bud$ for each $j$,
and for which the inverses of the ratios of $L$-values that occur
form families of height at most $\xone$. Regular families exist.
This is \leanname{exists_isRegularFamily}. The comparison of the
local losses with the budget $\bud$ is the principal place where
the upper bound $\mlift\le 2\sqrt x$ is used, as Section~\ref{sec:sqrt}
explains.

\medskip\noindent\textbf{One lift.} The lifts for different twists have
different images, and the source compares them through an operator
$U_\tw$ built for each twist, for which
$\lift_{j,\tw}^*U_\tw\lift_{j,\tw}$ is a fixed positive operator
times a number $\rho_\tw$, a product of ratios of critical values
$|L(z,\nu\tw^{\,j})|/|L(z,\nu)|$. Here $\lift_{j,\tw}$ is the
$j$th single lift. Consequently
$\Zdet_j(\tw)\det(\mathrm{pr}\,U_\tw)=C\rho_\tw^{\dT}$ with
$\mathrm{pr}$ the projection onto the lifts and $C\ne 0$ independent
of $\tw$, and according to the source the determinant of the
compression is controlled by the denominators of the last move. Of
the ratios, $\rkk/2$ are \emph{main}, a condition of the source on
the point $z$ and on the weight of $\nu$ that we do not reproduce.
For a main ratio the source
uses the identity
\[
\|\vartheta\|^2=\frac{\langle\Xi,\vartheta\rangle
\langle\vartheta,\Xi'\rangle}
{\langle\mathrm{pr}_\vartheta\Xi,\mathrm{pr}_\vartheta\Xi'\rangle},
\]
valid for a vector $\vartheta$ and two test vectors $\Xi$, $\Xi'$
not orthogonal to it, where $\mathrm{pr}_\vartheta$ is the
projection onto the line of $\vartheta$. Here $\vartheta$ is a theta
lift from the unitary group of rank one, a form made of derivatives
of order about $\wt(\tau)$ of the theta functions of
Section~\ref{sec:theta}, and its squared norm is the critical
value up to explicit factors. In the inverse of a ratio the
numerator is read at the trivial twist, where every conjugate of
the norm is at least as large as the sizes $\sinf(\wt(\tau))$
allow, up to the budget $\bud$. The denominator is read at the
twist. According to the source, at each prime that does not divide
the modulus of the twist some integral test vector has a pairing
with $\vartheta$ that is no more divisible than the prime sum $\sfin$
requires. Accordingly, along a regular family, the inverses of each main
ratio of the $j$th lift form a family of height at most
$6\bud-\hdir$. This is \leanname{Data.heightLe_inv_ratio}. The norm
at the trivial twist contributes $\bud$ less the sizes, the pairing
of the projections~$\bud$, the square of an auxiliary ratio of
$L$-values at most $2\xone$, and the pairings at the twist $2\bud$
plus the prime sums. Squaring the product of the
$\rkk/2$ main ratios gives $\rkk$ copies of $-\hdir$, and for
each~$j$ we have
\[
\Bigl(\frac{\Zdet_j(\twone)}{\Zdet_j(\tw_\emb)}
\Bigr)_{\emb\in\embset}
\ \text{has height at most}\
\dT\,\rkk\bigl(\LL\bud-\hdir\bigr)
=\dT\Bigl(\frac{\npl\asc\LL^4}{\mlift}-\rkk\,\hdir\Bigr).
\]
This is \leanname{Data.heightLe_liftDeterminant_ratio}. Here the error
term $\rkk\LL\bud$ covers the comparison operator, the denominators, and
the remaining ratios.

\medskip\noindent\textbf{Assembly.} For a regular family the scalar in the
factorization of the chain costs at most $\dT\bsc$, and the bounds
for the $\mlift$ single lifts add up to
\be\label{eq:b3}
\Bigl(\frac{\Zdet(\twone)}{\Zdet(\tw_\emb)}\Bigr)_{\emb\in\embset}
\ \text{has height at most}\
\dT\bigl(\bsc+\npl\asc\LL^4-\hmain\bigr).
\ee
This is \leanname{Data.heightLe_chainDeterminant_one_div}. The
given family is completed to a basis by at most $4\dT/\bsc^2$
auxiliary forms, which the source constructs at a cost of at most
$2\xone^2\bsc^2+\bsc$ each, hence at most $\dT\bsc$ in all.
Proposition~\ref{prop:twist} then gives \ThmC{}, since
$\bsc\le\npl\asc\LL^4$.

We single out one feature, and the emphasis is ours. Sizes are under
control at the trivial twist only, and divisibility at a prime only
after a twist chosen for it. Definition~\ref{def:height} is built
for this, since its multiplier is read without a twist whereas the
family may vary with $\emb$.

\section{Conclusion of the proof}
\label{sec:conclusion}

In this section we deduce Theorem~\ref{thm:onesided} from
Theorems~A, B, and~C. The arguments are those of the Lean files
\leanname{New/Reduction/MainInequality} and
\leanname{New/Reduction/OneSidedBound}, and we follow them step for
step.

\begin{proposition}[Main inequality]\label{prop:star}
For data as in Section~\ref{sec:data}, we have
\[
\mlift\cdot\rem\le \npl \asc\LL^5 .
\]
\end{proposition}

This is \leanname{star_inequality}.

\begin{proof}
Put $\errE\defeq \npl \asc\LL^4$ and
$\errI\defeq 10\log(1+2\bsc^2)\,\npl \asc\LL^3$. Let $\transl$ be
the set of translates provided by \ThmB. By \ThmA\,$(a)$, the space
$\sum_{s\in\transl}s\poinc(\srcsp)$ is spanned by vectors
$s\poinc\,\phi$ with $s\in\transl$ and $\phi$ integral, for which
\be\label{eq:shortvec}
\bigl\|\lift_\twone(s\poinc\,\phi)\bigr\|_\sigma^2
\le\exp\bigl(\hmain-\mlift\cdot\rem+\errE\bigr)
\qquad(\sigma\in\AutC).
\ee
Among these vectors we choose a basis $y_1,\ldots,y_n$ of that
space. Then
\be\label{eq:nrange}
\Bigl(1-\frac4{\bsc^2}\Bigr)\dT\le n\le\dT ,
\ee
where the lower bound is the second inequality of \ThmB{} and the
upper bound holds since the $y_j$ are independent target forms. By
Hadamard's inequality and \eqref{eq:shortvec}, the family $\famy$
has covolume at most $n(\hmain-\mlift\cdot\rem+\errE)$. By
\ThmA\,$(b)$ and the first inequality of \ThmB, it has index at
most
\[
|\transl|\cdot\dim\srcsp\cdot 2\npl \asc\LL^3\le\dT\errI .
\]
Applying \ThmC, we get
\[
\dT\bigl(\hmain-3\errE\bigr)
\le n\bigl(\hmain-\mlift\cdot\rem+\errE\bigr)+2\dT\errI .
\]
Since $\hmain\ge 0$ and $n\le\dT$, we have
$n(\hmain+\errE)\le\dT(\hmain+\errE)$. Hence the main amount
cancels, and
\[
n\,\mlift\cdot\rem\le\dT\bigl(4\errE+2\errI\bigr).
\]
The scales of Table~\ref{tab:scales} give $\bsc^2\ge 8$, so the
lower bound in \eqref{eq:nrange} gives $\dT\le 2n$, and $n\ge 1$
since $\dT\ge 1$ by \ThmB. The right side of the last display is
nonnegative, and therefore
\[
\mlift\cdot\rem\le 8\errE+4\errI
=8\npl \asc\LL^4+40\log(1+2\bsc^2)\,\npl \asc\LL^3 .
\]
Since $\log(1+2\bsc^2)\le 3\LL$ and $\LL\ge 128$, again by the
scales, the right side does not exceed $\npl \asc\LL^5$, and the
proposition is proved.
\end{proof}

The proof has three error terms, namely $\errE$ from
\ThmA, $\errI$
(counted twice) from the index, and $3\errE$ from \ThmC, and
\slogan{none of them grows with the number $\mlift$ of lifts,
whereas the remainder is multiplied by $\mlift$}.
Figure~\ref{fig:window} displays the comparison.

\begin{figure}[ht]
\centering
\begin{tikzpicture}[x=1cm,y=1cm,>={Stealth[length=2mm]},
  tag/.style={font=\scriptsize,inner sep=1.5pt},
  lab/.style={font=\footnotesize,inner sep=1.5pt}]
\colorlet{wC}{Teal}
\colorlet{wA}{slogancolor}
\draw[->] (0.3,0) -- (13.2,0);
\shade[left color=wC!35,right color=wA!30] (2.2,-0.17) rectangle
  (6.6,0.17);
\draw[wC,line width=1.4pt] (2.2,-0.3) -- (2.2,0.3);
\draw[wA,line width=1.4pt] (6.6,-0.3) -- (6.6,0.3);
\draw (4.6,-0.1) -- (4.6,0.1);
\draw (11,-0.1) -- (11,0.1);
\node[lab,below] at (2.2,-0.32) {$\hmain-3\errE$};
\node[lab,below] at (4.6,-0.32) {$\hmain$};
\node[lab,below] at (11,-0.32) {$\hmain+\errE+2\errI$};
\node[lab,text=wC,anchor=south] at (2.2,0.34) {Theorem~C};
\node[lab,text=wA,anchor=south east] at (6.42,0.34) {Theorems~A and~B};
\draw[->,wA,line width=0.9pt] (11,0.62) -- (6.68,0.62);
\draw[wA,densely dashed,line width=0.4pt] (11,0.1) -- (11,0.62)
  (6.6,0.3) -- (6.6,0.62);
\node[lab,text=wA,anchor=south] at (8.85,0.66)
  {$\tfrac{n}{\dT}\,\mlift\cdot\rem$};
\draw[|<->|] (2.2,-1.25) -- node[fill=white,inner sep=3pt,
  font=\footnotesize] {room $4\errE+2\errI$, free of $\mlift$}
  (11,-1.25);
\end{tikzpicture}
\caption{The comparison in the proof of
Proposition~\ref{prop:star}, per dimension of the target (schematic,
for $\rem>0$). With $c$ and $\delta$ the bounds for the covolume and
the index of $\famy$, the number $(c+2\delta)/\dT$ lies in the shaded
window. \ThmC{} fixes its left end, and Theorems~A and~B put its
right end $\tfrac{n}{\dT}\mlift\cdot\rem$ to the left of
$\hmain+\errE+2\errI$. The window is not empty, and $\hmain$ drops
out.}
\label{fig:window}
\end{figure}

\subsection{Proof of Theorem~\ref{thm:onesided}}\label{sec:closing}

Let $\eps\in(0,\tfrac1{100})$. For every large integer $x$ there
are data as in Section~\ref{sec:data}, built on $x$, such that
\[
\mlift\ge\sqrt x,\qquad\LL\le 2x^{\eps},\qquad
\log\xone\ge x^{\eps/12}.
\]
This is \leanname{eventually_exists_data_scales}. For such data,
Lemma~\ref{lem:rem} together with
Proposition~\ref{prop:star} gives
\[
|\PhiB|\bigl(\prem_{\qz}(x)-\prem_{\qz}(\xone)\bigr)
+|\PhiA|\,\prem_1(\xone)\le\frac{\npl\LL^5}{\mlift} .
\]
We divide by $|\PhiB|$ and use the relation
$\npl=\varphi(\qz)|\PhiA|$ together with \eqref{eq:ab}. This yields
\be\label{eq:final}
\prem_{\qz}(x)\le\frac{\varphi(\qz)\LL^6}{\mlift}
+|\prem_{\qz}(\xone)|+\LL\,|\prem_1(\xone)| ,
\ee
which is \leanname{Data.primeRemainder_le}. The first term on the
right side is at most $64\,\varphi(\qz)\,x^{-1/2+6\eps}$. For the
other two terms we appeal to the prime number theorem for
arithmetic progressions with the classical error
term~\cite[Cor.~11.19]{MV}, in the form
\[
|\prem_q(y)|\le(\log y)^{-B}\qquad(q\in\{1,\qz\})
\]
for every fixed $B$ and all large $y$. This is
\leanname{eventually_abs_primeRemainder_le}. With $y=\xone$ and
$B\ge 24/\eps$ we get $|\prem_q(\xone)|\le x^{-2}$, so the last two
terms of \eqref{eq:final} are together at most
$x^{-2}+2x^{\eps-2}\le 3x^{-1/2+6\eps}$. Consequently
\[
\prem_{\qz}(x)\le\bigl(64\,\varphi(\qz)+3\bigr)\,x^{-1/2+6\eps}
\]
for all large integers $x$.

What remains is the passage to real arguments. The remainder
varies slowly, in that $|\prem_q(z)-\prem_q(y)|\le 13(z-y)/y$ for
$1\le y\le z$, and therefore
$\prem_{\qz}(y)\le\prem_{\qz}(\lfloor y\rfloor)+26/y$ for
real $y\ge 2$.
Moreover $\lfloor y\rfloor^{\theta}\le 2y^{\theta}$ for
$-1\le\theta\le 0$. With
$\theta=-\tfrac12+6\eps$, the bound at the integer
$\lfloor y\rfloor$ gives
\[
\prem_{\qz}(y)\le 2\bigl(64\,\varphi(\qz)+3\bigr)y^{\theta}+26y^{-1}
\le\bigl(128\,\varphi(\qz)+32\bigr)\,y^{-1/2+6\eps}
\]
for all large real $y$. Since $\eps\in(0,\tfrac1{100})$ is
arbitrary, this is Theorem~\ref{thm:onesided}.

\begin{remark}[Unconditional input]
Every input from the theory of prime numbers is classical, and
none is a hypothesis. The prime number theorem for arithmetic
progressions is used at the very large cut-off $\xone$, and
according to the source it is used once more to find the primes
$p_0$, $p_1$, and $\Nlev$ of the data in short windows. The
estimates for character sums underlie the choice of $\dK$ in
Proposition~\ref{prop:criterion}. The weights $\asc/\xone$ are what
anchor the argument, since they make every prime sum, apart from
the one of interest, long enough to be evaluated by the prime
number theorem.
\end{remark}

\section{Why $\sqrt{x}$\,?}
\label{sec:sqrt}

The exponent in Theorem~\ref{thm:onesided} is decided by one
parameter, the number $\mlift$ of theta lifts in a chain. The
leading term of \eqref{eq:final} is $\varphi(\qz)\LL^6/\mlift$, so
every factor gained in $\mlift$ is gained in the bound. This
section records where the proof stops $\mlift$ at $\sqrt x$, and
what an exponent below $-\tfrac12$ would require. The first
subsection rests on statements and definitions of the Lean source
that were read. The second is a classical argument, given in full.

\subsection{Where a longer chain fails}

The data of Section~\ref{sec:data} require
$\sqrt x\le\mlift\le 2\sqrt x$. The upper bound is used through the
automatic comparison of orders of magnitude in the source, so its
uses do not appear by name. The source invokes that comparison
about $350$ times. Among the inequalities proved there, we found
four that require $\mlift^2$ to be at most $x$ times a power of
$\LL$ or of $\log\xone$. Three are described below, and the fourth,
in the bound for the main ratios of \S\ref{sec:C}, has the same
shape. Several more, in \ThmB, bound a fixed power of $\mlift$ by
$\rkk$, the ninth power at most. In every other one that we read,
the two sides differ by at least a power of $x$ or of $\bsc$.

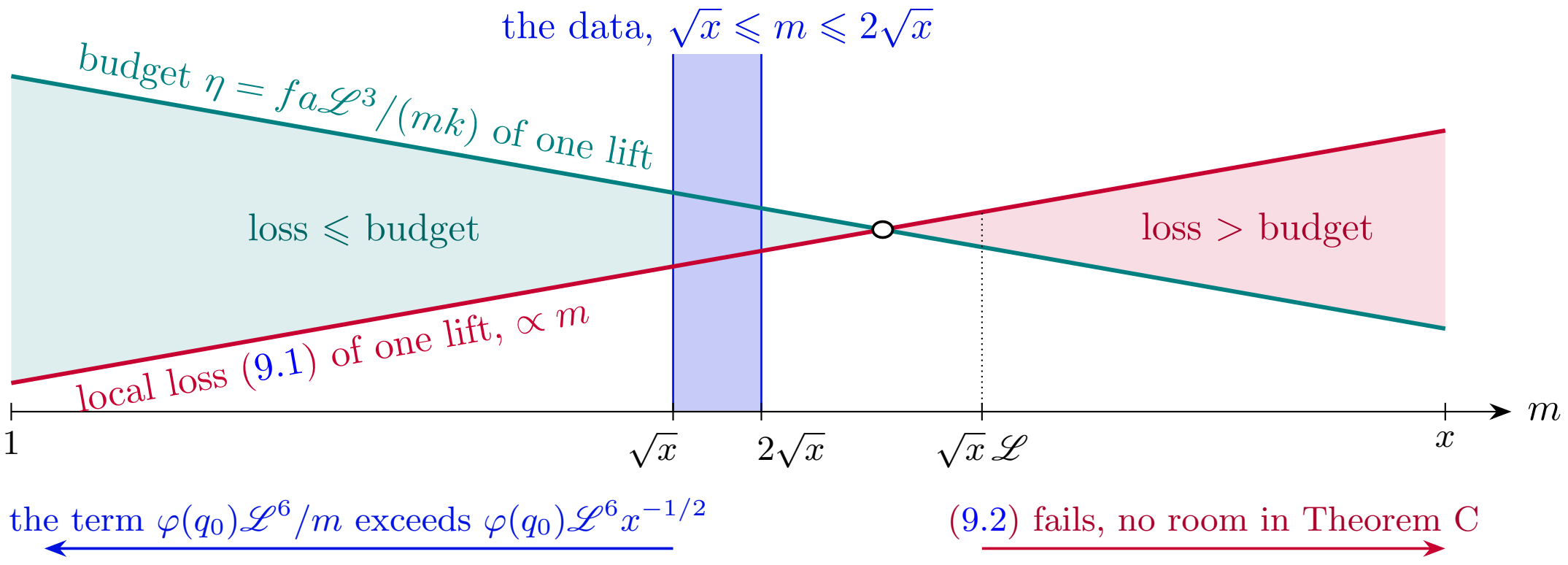
\begin{figure}[ht]
\centering
\begin{tikzpicture}[x=1cm,y=0.8cm,>={Stealth[length=2mm]},
  tag/.style={font=\scriptsize,inner sep=1.5pt},
  lab/.style={font=\footnotesize,inner sep=1.5pt}]
\colorlet{mB}{Teal}
\colorlet{mL}{slogancolor}
\colorlet{mW}{defcolor}
\fill[mB!13] (0,3.5) -- (7.9,1.762) -- (0,0.024) -- cycle;
\fill[mL!13] (7.9,1.762) -- (13,2.884) -- (13,0.64) -- cycle;
\fill[mW!22] (6,-0.3) rectangle (6.8,3.75);
\draw[mW,line width=0.5pt] (6,-0.3) -- (6,3.75)
  (6.8,-0.3) -- (6.8,3.75);
\node[lab,text=mW,anchor=south] at (6.4,3.75)
  {the data, $\sqrt x\le\mlift\le 2\sqrt x$};
\draw[->] (0,-0.3) -- (13.6,-0.3) node[right,font=\footnotesize]
  {$\mlift$};
\foreach \x in {0,6,6.8,8.8,13} \draw (\x,-0.4) -- (\x,-0.2);
\node[tag,anchor=north] at (0,-0.45) {$1$};
\node[tag,anchor=north east] at (6.1,-0.45) {$\sqrt x$};
\node[tag,anchor=north west] at (6.7,-0.45) {$2\sqrt x$};
\node[tag,anchor=north] at (8.8,-0.45) {$\sqrt x\,\LL$};
\node[tag,anchor=north] at (13,-0.45) {$x$};
\draw[mB,line width=1.1pt] (0,3.5) -- (13,0.64);
\draw[mL,line width=1.1pt] (0,0.024) -- (13,2.884);
\fill[white] (7.9,1.762) circle (0.09);
\draw[line width=0.7pt] (7.9,1.762) circle (0.09);
\draw[densely dotted] (8.8,-0.22) -- (8.8,1.96);
\node[lab,text=mB,anchor=south west,rotate=-10] at (0.5,3.42)
  {budget $\bud=\npl\asc\LL^3/(\mlift\rkk)$ of one lift};
\node[lab,text=mL,anchor=north west,rotate=10] at (0.5,0.08)
  {local loss \eqref{eq:localloss} of one lift,
   $\propto\mlift$};
\node[lab,text=mB!80!black] at (3.2,1.75) {loss $\le$ budget};
\node[lab,text=mL!85!black] at (11.3,1.76) {loss $>$ budget};
\draw[<-,mW,line width=0.7pt] (0.3,-1.85) -- (6,-1.85);
\node[tag,text=mW,anchor=south] at (3.15,-1.82)
  {the term $\varphi(\qz)\LL^6/\mlift$ exceeds
   $\varphi(\qz)\LL^6x^{-1/2}$};
\draw[->,mL,line width=0.7pt] (8.8,-1.85) -- (13,-1.85);
\node[tag,text=mL!85!black,anchor=south] at (10.9,-1.82)
  {\eqref{eq:msquared} fails, no room in Theorem~C};
\end{tikzpicture}
\caption{Why $\mlift$ is about $\sqrt x$ (schematic, logarithmic
axes). In \ThmC{} the budget $\bud$ of one lift falls like
$1/\mlift$, and the local loss \eqref{eq:localloss} set against
that budget rises like $\mlift$. The two lines cross where
\eqref{eq:msquared} is an equality, which is to the right of
$2\sqrt x$ and to the left of $\sqrt x\,\LL$. To the left of
$\sqrt x$ the first term of \eqref{eq:final} exceeds
$\varphi(\qz)\LL^6x^{-1/2}$.}
\label{fig:msquared}
\end{figure}

The principal one occurs in \ThmC, in the cost of one lift. Each
single lift has, for each unit of rank, the budget
$\bud=\npl\asc\LL^3/(\mlift\rkk)$ of \eqref{eq:hdir} for the
denominators of the projection onto the lifts. The divisor $\mlift$
is forced, since $\mlift$ single lifts must fit under one error
$\npl\asc\LL^4$ in \eqref{eq:b3}. Against this budget the source
sets the local loss above the residue characteristic, the term from
integral $p$-adic Hodge theory in \S\ref{sec:C}. Summed over the
primes with the weights $\log\lp$, that loss is at most
\be\label{eq:localloss}
4\cdot 10^{6}\,\er^{180}\,\npl\,\frac{\mlift}{\rkk}\,\bsc\,\LL .
\ee
This is \leanname{Selmer.sum_localDefectBound_mul_log_le}. The
lemma \leanname{Selmer.sum_clearingBound_add_padicValNat_le} then
places \eqref{eq:localloss}, together with terms that are powers
of $x$, under~$\bud$. Since $\asc=x\bsc$, the inequality between
\eqref{eq:localloss} and $\bud$ is
\be\label{eq:msquared}
4\cdot 10^{6}\,\er^{180}\,\mlift^{2}\le x\,\LL^{2}.
\ee
This inequality holds for $\mlift\le 2\sqrt x$ and large $x$,
because $\LL\ge x^{\eps}$, and it fails once
$\mlift\ge\sqrt x\,\LL$. Figure~\ref{fig:msquared} sets the budget
against the loss.

The factor $\mlift$ in \eqref{eq:localloss} has a plain origin. In
the source the loss at a prime $\lp$, for each unit of rank, is
$\npl\mlift/\rkk$ times a constant times the exponent of $\lp$ in
$(2\bsc)!$, up to smaller terms, and that exponent is about
$2\bsc/\lp$. The Galois representation attached to a single lift
has rank at most $\rkr$. In the source, each of its Hodge--Tate weights at
an embedding is large or small, and at most $\rkr\mlift/\rkk$ of
them are small. The integer part of that number is $\mlift$, since
$\mlift^2<\rkk$. The bound from integral $p$-adic Hodge theory
charges for the small weights. At a place above $\lp$,
one of its two terms is $33\mu v$,
where $\mu$ bounds the number of small weights and
$2\bsc<\lp(v+1)$, and the source applies it with $\mu=\mlift$.

The other two comparisons have the same shape. In the cost of one
lift, the comparison operator of \S\ref{sec:C} has a size of order
$\npl\mlift\bsc\LL^2$ for each dimension, which is placed under
$\rkk\LL\bud=\npl\asc\LL^4/\mlift$, and this requires
$3\mlift^2\le x\LL^2$ up to terms of lower order. In \ThmA, the
loss $\loss_{\Nlev}=2\mlift\npl\bsc$ at the level enters
\eqref{eq:losses} with the weight $\log\Nlev\ge\mlift\LL$ of
Table~\ref{tab:scales}, and the source places it under
$4\npl\asc\LL^2\log\xone$, which requires
$\mlift^2\le 2x\LL\log\xone$. Elsewhere in \ThmA{} the chain costs
far less. The archimedean cost of the $\mlift\npl$ pairs of a lift
and a place (\leanname{Data.sum_rowSizeSum_le}) needs only that
$\mlift$ be smaller than $x$, up to a power of $\LL$, and the
factor $\mlift$ that the loss carries at a prime
$p\equiv\pm 1\bmod\mlift$ is absorbed, since such a prime is at
least $\mlift-1$.

Thus a loss that is proportional to $\mlift$ is paid in each of
$\mlift$ lifts. The total is of order~$\mlift^{2}$,
and the proof
has room for it only while $\mlift^{2}$ does not exceed $x$ by more
than a power of $\LL$. These are bounds that the source proves and
uses. We do not know whether the losses are in fact that large.

\begin{remark}[Heuristic]\label{rem:balance}
If the loss \eqref{eq:localloss} were carried as an error and not
absorbed into~$\bud$, the bound of \S\ref{sec:closing} would take
the shape $\varphi(\qz)\LL^{2}(\LL^{4}/\mlift+C\mlift/x)$ with a
constant $C$. The first term is a cost paid once and divided by
$\mlift$, and the second is a cost paid in every lift. The two
balance when $\mlift$ is $\sqrt x$ up to a power of $\LL$. This is
the account given for the zeta function
in~\cite[\S I.8]{Guide}. We have not verified that the argument of
the source survives with $\mlift$ free, and the expression above
is not a statement of the source.
\end{remark}

\subsection{What an exponent below $-\tfrac12$ would require}

For a point $\rho$ of the critical line, we put
\[
r_\rho\defeq\frac{\nzer(\rho)-\nzertw(\rho)}{\varphi(\qz)\,|\rho|^2} ,
\]
which is the residue of $\Ffun_{\qz}$ at $\rho$ by
Lemma~\ref{lem:polar}, since $\rho(1-\rho)=|\rho|^2$ on
the line. By Theorem~\ref{thm:main} and the classical nonvanishing
for $\re s\ge 1$, the function $\Ffun_{\qz}$ has
no other poles in the half-plane $\re s>0$. Infinitely many of the
numbers $r_\rho$ are nonzero, since the conductor of $\psi\chiK$ is
$\dK$ times that of $\psi$, so that the twists have about
$\varphi(\qz)(T/\pi)\log\dK$ more zeros $\tfrac12+i\gamma$ with
$|\gamma|\le T$ than the functions
$L(s,\psi)$~\cite[Ch.~16]{Dav}. We put
\[
S\defeq\sup_{\rho\ne 1/2}|r_\rho|>0 .
\]
Suppose that $\prem_{\qz}(x)\le Ax^{-1/2}$ for all large $x$, with
a real number $A$. The function
\[
\frac{A}{s-\frac12}-\Ffun_{\qz}(s)=\int_0^\infty
\bigl(A\,\er^{-v/2}-\prem_{\qz}(\er^v)\bigr)\er^{(1-s)v}\dd v
\]
is regular at every real $s>\tfrac12$, and the integrand is
nonnegative for large $v$. By Landau's
lemma~\cite[Lemma~15.1]{MV}, the integral converges for
$\re s>\tfrac12$, and its modulus at $\sigma+it$ is at most its
value at $\sigma$ plus a constant that depends on neither
$\sigma\in(\tfrac12,1]$ nor $t$. Multiplying by
$\sigma-\tfrac12$ and letting $\sigma\to\tfrac12$, we find that
$|r_\rho|\le A-r_{1/2}$ for every $\rho\ne\tfrac12$ on the line.
Hence $A\ge r_{1/2}+S$, and therefore
\be\label{eq:omega}
\limsup_{x\to\infty}\,x^{1/2}\,\prem_{\qz}(x)\ge r_{1/2}+S .
\ee
In the same way, the lower limit of $x^{1/2}\prem_{\qz}(x)$ is at
most $r_{1/2}-S$. Thus $x^{1/2}\prem_{\qz}(x)$ does not tend to
zero, and no bound for $|\prem_{\qz}(x)|$ has an exponent below
$-\tfrac12$.

For the upper bound alone the conclusion is weaker. If the right
side of \eqref{eq:omega} is positive, then the exponent of
Theorem~\ref{thm:onesided} cannot be lowered. The right side is
positive unless $r_{1/2}\le -S$, that is, unless some twist
$L(s,\psi\chiK)$ vanishes at $s=\tfrac12$ and
\[
|\nzer(\rho)-\nzertw(\rho)|\le
4|\rho|^2\bigl(\nzertw(\tfrac12)-\nzer(\tfrac12)\bigr)
\]
for every $\rho\ne\tfrac12$ on the line. No such central zero is
expected, but we do not know how to exclude one for all
$\psi$~modulo~$\qz$ at once. Apart from that possibility, the chain of
$\sqrt x$ lifts gives the best exponent that any argument can give.

\section{What the formal proof certifies}
\label{sec:lean}

A reader who does not use Lean is entitled to ask what, exactly,
has been checked. This section answers from the
repository~\cite{LeanRH} in the snapshot of \snapshotdate. None of
it is a description of how a proof proceeds.

\subsection{The statements}

The file \leanname{src/Statements.lean} has twenty lines, imports
Mathlib and nothing else, and defines four propositions. The file
\leanname{src/Main.lean} proves five theorems, namely those four
together with Mathlib's own proposition
\leanname{RiemannHypothesis}. Table~\ref{tab:five} gives the five
theorems in the notation of this paper. Statement $(iii)$ is
Theorem~\ref{thm:main}.

\begin{table}[ht]
\centering
\footnotesize
\begin{tabular}{@{}llll@{}}
\toprule
 & Theorem of \leanname{src/Main.lean} & Hypotheses & Conclusion\\
\midrule
$(i)$ & \leanname{riemannHypothesis} &
  $\zeta(s)=0$,\ \ $s\ne 1$,\ \ $s\notin\{-2,-4,\ldots\}$ &
  $\re s=\tfrac12$\\[2pt]
 & \leanname{riemannZeta_eq_zero_re} & the same, spelled out &
  $\re s=\tfrac12$\\[2pt]
$(ii)$ & \leanname{LFunction_ne_zero_of_half_lt_re} &
  $\re s>\tfrac12$,\ \ $\chi$ not principal or $s\ne 1$ &
  $L(s,\chi)\ne 0$\\[2pt]
$(iii)$ & \leanname{LFunction_eq_zero_re} &
  $L(s,\chi)=0$,\ \ $0<\re s<1$ & $\re s=\tfrac12$\\[2pt]
$(iv)$ & \leanname{LFunction_eq_zero_re_of_isPrimitive} &
  the same,\ \ $\chi$ primitive & $\re s=\tfrac12$\\
\bottomrule
\end{tabular}
\medskip\caption{The five theorems of \leanname{src/Main.lean}. Here $s$ is
any complex number and $\chi$ is any Dirichlet character modulo
any $N\ge 1$. The first statement of $(i)$ uses the definition of
Mathlib. The source obtains $(i)$ and $(iii)$ from $(ii)$, the
second statement of $(i)$ from the first, and $(iv)$ from $(iii)$.}
\label{tab:five}
\end{table}

Two features separate these statements from their counterparts in
a textbook. First, a function in Lean is defined everywhere, so
Mathlib's $\zeta$ and its $L(s,\chi)$ for principal $\chi$ have
values at the pole $s=1$. The value of $\zeta$ there is not zero,
and the source uses this fact. Thus the hypothesis $s\ne 1$ in
$(i)$ is inherited from Mathlib's definition and excludes nothing,
whereas the alternative in $(ii)$ is needed, and $(ii)$ asserts
nothing at the pole of a principal character. Second, the
characters in $(ii)$ and $(iii)$ are arbitrary, and the modulus $N$
is a level, not a conductor. The zeros that an imprimitive
character has on the line $\re s=0$ lie outside the strip.

\subsection{The axioms and the check}

Lean's kernel accepts a proof only if every step reduces to its
primitive rules together with the axioms that the proof invokes.
The five theorems depend on exactly three axioms, which are
\leanname{propext} (equivalent propositions are equal),
\leanname{Quot.sound} (the defining property of quotients), and
\leanname{Classical.choice} (the axiom of choice). The continuous
integration of the repository builds every file, fails if any
declaration is reported as incomplete, prints the axioms of the
five theorems with the script \leanname{scripts/PrintAxioms.lean},
and fails unless the output is exactly this list. For an
independent check, the file \leanname{Challenge.lean} restates the
five theorems without proofs, importing only
\leanname{src/Statements.lean}. The file \leanname{comparator.json}
configures the tool Comparator to confirm that
\leanname{src/Main.lean} proves those very statements from the
three axioms, and that a second kernel, nanoda, also accepts the
proof. The workflows of the snapshot do not run Comparator, and we
ran neither the build nor Comparator ourselves.
Sutherland~\cite{Sut} records independent checks, with Comparator
and with several kernels, of the original release and of the
rewriting~\cite{Ser} at the commit on which the main branch is
based. We know of no such record for the main branch itself. We
found no \texttt{sorry}, no declared axiom, and no
\texttt{native\_decide} in the $802$ files under \leanname{src}.

Such a check establishes that the propositions $(i)$ to $(iv)$
follow from the three axioms. That those propositions are the
intended ones is a judgment that belongs to the reader, and the
reading guide in the repository says where it is exercised. One
reads the twenty lines of \leanname{src/Statements.lean}, the five
statements of \leanname{src/Main.lean}, and the list of axioms.
Every other definition of the development occurs only inside the
proof. The definitions on which the statements do depend, namely
the complex numbers, \leanname{riemannZeta},
\leanname{DirichletCharacter}, its predicate
\leanname{IsPrimitive}, and
\leanname{DirichletCharacter.LFunction}, belong to Mathlib. The
proof, but none of the statements, also draws on a second library,
Tau Ceti. Both libraries are pinned at fixed commits.

\subsection{The editions}

The original release~\cite{Alp} is preserved on the branch
\leanname{original}. The main branch, which this paper describes,
is by its own account based on a copy of the readable edition of the
rewriting~\cite{Ser}, and \leanname{src/Statements.lean} and the
names and types of the five theorems are those of the original
release. By our count the snapshot has $802$ files under
\leanname{src} and about $479{,}000$ lines, with $495$ files in
\leanname{Lib} (known results that Mathlib lacks) and $305$ in
\leanname{New} (the argument).

\subsection{What this paper adds}

Nothing in the present paper is certified by Lean. The checks
described above cover the five final theorems and no others.
Theorem~\ref{thm:onesided}, Proposition~\ref{prop:star}, and
Theorems~A, B, and~C are declarations inside the proof, and for a
statement of that kind our transcription is the only warrant that
the statement printed here is the statement formalized. Where we
say why a step works, the explanation is ours unless the text says
otherwise. A reader who wishes to go further should begin with
\leanname{GUIDE.md}, which gives a reading order and a glossary,
and with \leanname{INDEX.md}, which lists the results with their
files and their relation to the literature.

\section*{Acknowledgments}

The author thanks the Max Planck Institute for Mathematics in Bonn
for its support and excellent working conditions in the fall of
2026. This paper was prepared after the author's visit ended, and it is
dedicated to his friends and colleagues there.

The argument presented in this paper is due to Alp\"oge, with
Claude~\cite{Alp}, and the statements quoted here are taken from
the Lean source maintained by the Lean community~\cite{LeanRH}.
The large language model Claude (Anthropic) was used extensively
in the preparation of this paper. The model read the Lean source,
drafted and revised most of the text, prepared the figures and
tables, and supplied the last argument of Section~\ref{sec:sqrt}.
The author directed the model with questions, checked and improved
the exposition, and pressed each point as far as his background
allowed. In contrast with~\cite{Ban}, where the author understood
every part of the argument completely, there are points in the
present paper at which the argument goes beyond that
background. The author is confident in the deductions that are given
in full
(Lemma~\ref{lem:rem} and Sections~\ref{sec:reduction},
\ref{sec:lattices}, and~\ref{sec:conclusion}, apart from the
sketch of Proposition~\ref{prop:criterion}), which he has studied
line by line. For the three theorems of Section~\ref{sec:ABC} and
the outlines of their proofs, he relies on the Lean source and on
the model's reading of that source. The model is not an author, and
the author takes
full responsibility for the content of the paper.

\bigskip\bigskip

The aim throughout has been to make the approach to the Riemann
hypothesis for Dirichlet $L$-functions as transparent as possible,
while leaving aside the mass of detail that a rigorous proof
requires. The author hopes that this account may serve as
a path
to a better understanding of the proof, which in turn may lead to
simpler approaches.

\end{document}